\documentclass[10pt,leqno, final]{amsart}
\usepackage[colorlinks,linkcolor=blue,citecolor=blue,urlcolor=blue]{hyperref}
\usepackage{amsfonts,amssymb}
\usepackage{color}
\usepackage{graphicx}
\usepackage[notcite]{showkeys}
\usepackage{mathtools}

\DeclarePairedDelimiter\norm{\lVert}{\rVert}
\DeclarePairedDelimiter\abs{\lvert}{\rvert}
\providecommand\given{}
\DeclarePairedDelimiterX\set[1]\{\}{%
  \renewcommand\given{\nonscript\;\delimsize|\nonscript\;\mathopen{}}#1}

\usepackage{extarrows}
\usepackage{algorithmic}   
\usepackage{caption}
\usepackage{subcaption}
\usepackage{tikz}
\usepackage{amsmath}
\usepackage{mathrsfs}
\usepackage{float}
\usepackage{booktabs}

\allowdisplaybreaks

\usepackage{todonotes}
\usepackage[noabbrev,nameinlink,capitalize]{cleveref}

\newtheorem{theorem}{Theorem}[section]
\newtheorem{lemma}[theorem]{Lemma}
\newtheorem{corollary}[theorem]{Corollary}

\newtheorem*{assumption*}{Assumption}

\theoremstyle{definition}

\newtheorem{example}[theorem]{Example}
\newtheorem*{example*}{Example}
\newtheorem{remark}[theorem]{Remark}

\numberwithin{equation}{section}

\usepackage{my_latex_commands}

\DeclareMathAlphabet{\mathpzc}{OT1}{pzc}{m}{it}

\providecommand\given{\nonscript\;\delimsize|\nonscript\;\mathopen{}}
\DeclarePairedDelimiterX\seq[1](){#1}

\newcommand{\lip}{\mathrm{Lip}}

\newcommand{\mres}{\mathbin{\vrule height 1.6ex depth 0pt width
		0.13ex\vrule height 0.13ex depth 0pt width 1.3ex}}

\newcommand{\dobj}{\mathscr{F}}

\usepackage{enumerate}
\usepackage{enumitem}
\setenumerate{label=(\roman*)}

\def\itemrefintern#1:#2:#3MYENDING{\cref{#1:#2}\ref{#1:#2:#3}}

\def\Itemrefintern#1:#2:#3MYENDING{\Cref{#1:#2}\ref{#1:#2:#3}}
\title[Regularization and Penalization of the Kantorovich Problem]
{Quadratic Regularization and Penalization of the Kantorovich Problem}\thanks{
		The authors acknowledge funding by Deutsche
		Forschungsgemeinschaft (DFG) under grant no.\ LO 1436/15-1.}

\author{Christian Meyer} \address{Technische Universit\"at Dortmund, Fakult\"at f\"ur
  Mathematik, Lehrstuhl LSX, Vogelpothsweg 87, 44227 Dortmund, Germany}
\email{christian2.meyer@tu-dortmund.de}

\author{Nicolas Borchard} \address{BTU Cottbus-Senftenberg, Fakult\"at 1, 
Fachgebiet Optimale Steuerung, Platz der Deutschen Einheit 1, 03046 Cottbus, Germany}
\email{borchnic@b-tu.de}

\author{Jacob Beyer} \address{Technische Universit\"at Dortmund, Fakult\"at f\"ur
  Mathematik, Lehrstuhl LSX, Vogelpothsweg 87, 44227 Dortmund, Germany}
\email{jacob.beyer@tu-dortmund.de}

\begin{document}

\date{\today} 

\begin{abstract}
    We consider the quadratic regularization of the Kantorovich problem of optimal transport 
    w.r.t.\ to the product measure of the marginals. Additionally, the marginal constraints 
    are penalized by quadratic penalty terms. It turns out that the combination of 
    quadratic regularization and quadratic penalization is well suited for numerical computations 
    as the corresponding optimality system is a nonsmooth system in Hilbert space that can be 
    solved by a semismooth Newton method. 
    We analyze the convergence properties of the combined regularization and penalization 
    and show that weak-$\ast$ accumulation points for vanishing regularization parameters 
    are solutions of the original Kantorovich problem. Moreover, we establish 
    a convergence rate for the optimal transportation costs. 
    Furthermore, we show that the mapping of the regularization parameters to the 
    optimal transportation cost is Bouligand differentiable, which allows 
    us to improve the approximation of the original costs by means of extrapolation.
    Numerical experiments confirm the correctness of our  theoretical results. 
    Lastly, the approach is applied to the Wasserstein-barycenter problem.
\end{abstract}

\makeatletter
\def\andify{%
  \nxandlist{\unskip, }{\unskip{} \@@and~}{\unskip{} \@@and~}}

\def\author@andify{%
  \nxandlist
    {\unskip, \penalty-1 \space\ignorespaces}%
    {\unskip{} \@@and~}%
    {\unskip \penalty-2 \space \@@and~}%
}
\makeatother

\maketitle

\section{Introduction}

This paper deals with the well-known Kantorovich problem of optimal transportation on compact domains. 
From a numerical perspective, this is a challenging problem due to the curse of dimensionality that arises even in case of 
moderate problems sizes.
One way to avoid this issue is by means of regularization. The most prominent approach is the entropic regularization, 
where one adds the entropy of the transport plan to the objective. 
The associated optimality conditions involving only dual variables of substantially smaller problem size 
can be formulated as a fixed point equation that can for instance be solved by the famous Sinkhorn algorithm. 
Entropic regularization of optimal transport problems has already been studied extensively in finite and infinite dimensions, 
concerning its approximation properties, see, e.g. \cite{CDPS17,CLMW21, BGN22, CPT23}, as well as with regard to 
numerical algorithms and their efficiency, cf., e.g., \cite{Cut13, PC19}.

An alternative regularization procedure that is slightly less well investigated is the quadratic regularization. 
Herein, the transport plans are restricted to measures that are absolutely continuous w.r.t.\ some 
given ground measure and the squared $L^2$-norm of the associated density is added as regularization term to the objective. 
This type of regularization has been considered by multiple authors in various respects, we only refer to \cite{N25} 
and the references therein. Compared to the entropic regularization, the quadratic regularization has the advantage 
of producing sparse optimal transport plans, see, e.g., \cite{BSR18, N25, WX25, GN26}.
A general type of regularization covering the quadratic as well as the entropic regularization is investigated 
in \cite{LM22}.
Similarly, a general regularization using a general convex function instead of the entropy or the squared $L^2$-norm 
is considered in \cite{DMG20}. The authors provide a generalization of the Sinkhorn algorithm to this class of regularizations. 
In \cite{Tsu22} the same general class of regularization is considered for finite dimensional optimal transport problems 
along with a generalization of the Sinkhorn algorithm, which is also applied to the Wasserstein-barycenter problem.

In this paper, we apply the quadratic regularization using the product measure of the marginals as ground measure. 
The essential feature of our approach is that, in addition to the quadratic regularization, we also add a 
\emph{quadratic penalization} of the marginal constraints to the objective. 
The idea of penalizing equality constraints is of course not new and entirely classical, we only mention \cite[Section~17]{NW06}, 
where the concept is analyzed for finite-dimensional nonlinear programs. 
In context of optimal transport problems, however, it has the appealing advantage that the optimality 
condition associated with the regularized and penalized problem can be formulated as a non-smooth system 
of equations for the (lower dimensional) dual variables that can be solved by a semismooth Newton method. 
This was first observed in \cite{LMM21}, where penalization is applied as quadratic regularization of the dual problem. 
In \cite{ES18}, the quadratic regularization of an optimal transport problem on graphs is analyzed and the authors 
apply a Newton-type method for the associated dual problem, but also observe that the Newton matrix is not invertible
in case of the quadratic regularization only.
In the recent paper \cite{PT26}, the authors apply a quadratic regularization with the Lebesgue measure as ground measure
along with so-called Pearson marginal penalties and a lower bound on the plan. They prove that, if the 
marginals are absolutely continuous w.r.t.\ the Lebesgue measure with essentially bounded densities, then the 
semismooth Newton method converges locally superlinearly in function space. 

We underline that the quadratic regularization alone does not lead to an optimality system, which can be solved 
by a semismooth Newton method, since the associated Newton matrices are singular. By means of the penalization, 
the Newton matrices become regular with a uniform bound on the inverse, which in turn implies 
fast local convergence of the semismooth Newton method, at least in finite dimensions.

To the best of our knowledge, the convergence behavior of the combined quadratic regularization and penalization 
of the Kantorovich problem has not been investigated so far. With the present paper, we aim to close this gap. 
We show that the sequence of optimal solutions of the regularized and penalized problems admits a weak-$\ast$ 
converging subsequence for regularization and penalization parameters tending to zero and every 
weak-$\ast$ accumulation point is a solution of the original Kantorovich problem. 
Moreover, and more importantly, we provide an error estimate for the difference in optimal objective value 
in terms of the regularization and penalization parameter, which leads to a coupling rule for 
these parameters. 
Furthermore, we investigate the smoothness properties of the mapping of the regularization and penalization 
parameters to the optimal objective value. It turns out that this mapping is Bouligand differentiable. This is used 
to extrapolate the value of the objective for vanishing parameters and in this way to obtain a more accurate 
approximation of the optimal value of the unregularized Kantorovich problem. 
Moreover, we present a globalized semismooth Newton method and illustrate its efficiency by means of 
various numerical examples. 
At last, we extend our regularization and penalization approach to the Wasserstein-barycenter problem and show that it 
yields promising numerical results for this problem, too.

Let us put our work into perspective. To keep the discussion concise, we mainly restrict our literature review to papers 
dealing with the quadratic regularization.
Convergence rates for the difference in the optimal transportation costs for the quadratic regularization w.r.t.\ the regularization parameter
are provided in \cite{EN23, GMGSM24, CPGSN26}. In Remark~\ref{rem:litrate}, we will compare these results in detail with our findings. 
The finite dimensional case is analyzed in \cite{GSN25}.
We again emphasize that all these contributions do not include the penalization of the marginal constraints, but keep 
them as equality constraints in the regularized problem.
Penalization approaches were analyzed in \cite{CPS18, NPT25}, but in combination with the entropic regularization only. 
The pure quadratic penalization without any regularization is investigated in the finite dimensional case in \cite{CFWFG21}. 
We again underline that, for the application of the semismooth Newton method to the dual problem, both, regularization and 
penalization, are essential as we will see in Section~\ref{sec:numerics} below.
The semismooth Newton method for the (finite dimensional) regularized and penalized problems in context of optimal transport
has been investigated in \cite{LMM21, PT26}. In our work, we additionally introduce an Armijo-type globalization. Moreover, 
we show that the extrapolation procedure based on the Bouligand derivative can also be efficiently performed by 
a semismooth Newton method. The same also holds for the regularized and penalized barycenter problem 
as we will demonstrate in Section~\ref{sec:bary}. 
In context of quadratic regularization, the barycenter problem is also investigated in \cite{Tsu22}, where 
a Sinkhorn-type fixed point algorithm is developed to solve the barycenter problem.

The paper is organized as follows:
After introducing our standing assumptions and some preliminary results in Section~\ref{sec:prelim}, 
we focus on the convergence analysis in Section~\ref{sec:conv}.
This is the main theoretical part of the paper, which is divided into three parts. 
In the first Section~\ref{sec:recovery}, we construct a recovery sequence for the regularized 
and penalized problems following an idea of \cite{CPT23}, where a similar construction is used 
for the entropic regularization.
Section~\ref{sec:weakast} then deals with the weak-$\ast$ convergence of the optimal transport plans, 
while Section~\ref{sec:rate} addresses the convergence rate for the optimal objective value.
Afterwards in Section~\ref{sec:rabl}, we show the Bouligand differentiability of the 
mapping of the regularization and penalization parameters to the optimal objective value, which 
is used in Section~\ref{sec:numerics} to compute an extrapolation of the objective in order to 
improve the approximation of the unregularized transportation distance of the marginals.
Section~\ref{sec:numerics} first introduces the semismooth Newton method and its globalization in 
case of finite sums of Diracs as marginals. Then we report on several numerical experiments validating 
our theoretical findings. In Section~\ref{sec:bary}, the Wasserstein-barycenter problem is 
investigated and we illustrate by means of numerical examples that our regularization and 
penalization approach also works for this problem. 
The paper ends with an appendix containing various technical proofs for the barycenter problem.

\subsection*{AI declaration.} The author(s) used AI tools (Claude and ChatGPT) to assist with coding, 
the derivation of a matrix identity in the proof of Lemma~\ref{lem:Hsymposdef} in 
Appendix \ref{lem:posdefH}, reviewing the final manuscript, and the drafting of this statement. 
All output was reviewed by the author(s), who take full responsibility for the content. 

\section{Standing Assumptions and Preliminaries}\label{sec:prelim}

\subsection{Notation}

Given a compact set $\Omega \subset \R^d$, $d\in \N$, we denote the space of 
regular Borel measures on $\Omega$ equipped with the total variation as norm by $\MM(\Omega)$. 
The support of a non-negative measure $\mu \in \MM(\Omega)$ is denoted by $\supp(\mu)$.
For the Borel $\sigma$-algebra on $\Omega$ we write $\BB(\Omega)$. 
The Lebesgue measure on $\R^d$ is denoted by $\lambda^d$ and, if there is no risk of confusion, 
we use the same notation for its restriction to $\Omega$.
The set of Borel measurable functions, whose $p$-th power is $\mu$-integrable, is denoted by 
$L^p(\mu)$, $p \in [1, \infty]$.
By $\R^d_+$, we mean the open orthant $\R^d_+ = \{ x\in \R^d : x > 0\}$
and, similarly, $L^p(\mu)_+$ is set to $L^p(\mu)_+ := \{ v\in L^p(\mu) : v \geq 0 \text{ $\mu$-a.e.\ in }\Omega\}$.
Moreover, the diameter of a set $A\subset \R^d$ is denoted by $\diam(A)$ and the 
for the conic hull of a set we write $\cone(A)$.
Given a Lipschitz continuous function $v$ on $\Omega$, we denote its Lipschitz constant by $\| v \|_{\textup{Lip}}$.
The supremum norm of a continuous function $v : \Omega \to \R$ is denoted by $\|v\|_\infty$.
Given a linear normed space $X$, we denote its topological dual by $X^*$.
and for a sequence $\{x_n^*\} \subset X^*$ converging weak-$\ast$ to some $x^* \in X^*$
we write $x_n^* \overset{\ast}{\rightharpoonup} x^*$.
By $\mathbf{1}$ we denote the function, which is constant equal to one everywhere in $\Omega$, 
and, given a subset $A \subset \Omega$, its characteristic function is denoted by $\chi_M$.
If $\mu \in \MM(\Omega)$ is a regular Borel measure and $g\in L^1(\mu)$, then we define up to 
sets of $\mu$-measure zero
\begin{equation*}
    \{ g \geq 0\} := \{ x\in \Omega \colon g(x) \geq 0 \}.
\end{equation*}
Analogously $\{g > 0\}$ and $\{g = 0\}$ are defined.
Given two compact sets $\Omega_1\subset \R^{d_1}$ and $\Omega_2 \subset \R^{d_2}$,
and two measures $\mu \in \MM(\Omega_1)$ and $\nu \in \MM(\Omega_2)$, and two functions 
$\alpha \in L^1(\mu)$ and $\beta \in L^1(\nu)$, we define
\begin{equation*}
    \alpha \oplus \beta \in L^2(\mu \otimes \nu), \quad
    (\alpha \oplus \beta)(x_1, x_2) := 
    \alpha(x_1) + \beta(x_2) \quad \text{$\mu \otimes \nu$-a.e.\ in } \Omega_1 \times \Omega_2.
\end{equation*}
Finally, throughout the paper, $C>0$ denotes a generic positive constant.

\subsection{Standing Assumptions}

The following assumptions are supposed to hold throughout the whole paper. 
We will tacitly assume them to be fulfilled without mentioning them every time.

\subsubsection*{Domains}
We consider two compact sets $\Omega_1\subset \R^{d}$ and $\Omega_2 \subset \R^{d}$, $d\in \N$.
To ease notation, we set $\Omega := \Omega_1 \times \Omega_2$.
		
\subsubsection*{Transportation Costs}	
The transportation costs $c \colon \Omega \to \R$ are Lipschitz continuous on $\Omega$ and satisfy $c \ge 0$.

For some of the upcoming results, the above assumptions on $c$ can be relaxed by requiring that $c$ 
is just continuous on $\Omega$. This, for instance, applies to the 
weak-$\ast$ convergence of the transport plans in Theorem~\ref{thm:weakconvnew}, 
see Remark~\ref{rem:contcosts} below.
However, to keep the discussion concise, we restrict our 
considerations to Lipschitz continuous transport costs, since this is also satisfied in many relevant cases
such as, e.g., Wasserstein-$p$-distances with $p\in [1, \infty)$.

\subsubsection*{Marginals}
The marginals $\mu \in \MM(\Omega_1)$ and $\nu \in \MM(\Omega_2)$ 
are non-negative regular Borel measures satisfying
\begin{equation}\label{eq:unimass}
    \mu(\Omega_1) = \nu(\Omega_2) = 1.
\end{equation}
We moreover abbreviate $\omega := \mu \otimes \nu$.

The total mass is set to one in \eqref{eq:unimass} just for simplicity. If this is not the case, then 
we can simply re-scale the Kantorovich problem to fulfill this assumption.

\begin{remark}\label{rem:support}
    W.l.o.g.\ one can assume that $\supp(\mu) = \Omega_1$ and $\supp(\nu) = \Omega_2$. 
    Otherwise, we can simply replace $\Omega_1$ by $\supp(\mu)$ and $\Omega_2$ by $\supp(\nu)$.
\end{remark}

\subsection{The Kantorovich Problem and its Regularization}

We are now in the position to give a mathematically rigorous formulation of the Kantorovich problem.
We will moreover define its quadratic regularization and penalization, respectively, that forms the basis of 
our algorithmic approach.

\subsubsection*{The Kantorovich Problem}
We consider the well-known \emph{Kantorovich problem of optimal transportation} given by 
\begin{equation}
	\tag{P}
	\label{P}
    \left\{\quad 	
	\begin{aligned}
        	\min \quad & 	\int_\Omega c\, \d\pi \\
        \text{s.t.}\quad &
        	\pi \in \Pi(\mu,\nu) :=
        \set{
	 	    \pi \in \MM(\Omega)
	 	    \given
	 	    \pi \ge 0, \;
	 	    P_1 \# \pi = \mu, \;
	 	    P_2 \# \pi = \nu
	     	},
	\end{aligned}
	\right.
\end{equation}
where $P_k: \Omega \to \Omega_k$, $k = 1,2$, denotes the projection on the $k$-th coordinate.
Moreover, $\#$ denotes the measure pushforward such that $P_1\# \pi = \mu$ is short for 
$\pi(A \times \Omega_2) = \mu(A)$ for all $A \in \BB(\Omega_1)$.

\begin{lemma}\cite[Theorem~4.1]{Vil09}\label{lem:kantexist}
    There exists a solution $\pi^* \in \MM(\Omega)$ of \eqref{P}.
\end{lemma}

\subsubsection*{Quadratic Regularization and Penalization}

Consider a regular non-negative Borel measure $\pi \in \MM(\Omega)$, which is absolutely continuous w.r.t. $\omega = \mu \otimes \nu$. We denote the density of $\pi$ w.r.t. $\omega$ by $\pi_\omega$ and assume that
\begin{equation*}
\pi_\omega = \frac{\d\pi}{\d\omega} \in L^2(\omega).
\end{equation*}

Then, according to the Fubini-Tonelli theorem, 
\begin{equation}\label{eq:projL2omega}
    (P_1 \# \pi)(A) 
    = \pi(A\times \Omega_2)
    = \int_A \int_{\Omega_2} \pi_\omega(x_1,x_2) \d\nu(x_2) \d\mu(x_1)
    \quad \forall\, A\in \BB(\Omega_1)
\end{equation}
and thus $P_1 \# \pi \ll \mu$ and, analogously, $P_2\# \pi \ll \nu$ is obtained.
The associated density functions satisfy 
\begin{equation*}
\begin{aligned}
    \frac{\d (P_1 \# \pi)}{\d \mu} 
    =  \int_{\Omega_2} \pi_\omega(\cdot ,x_2) \d\nu(x_2) \in L^2(\mu), \;\;
    \frac{\d (P_2 \# \pi)}{\d \nu} 
    =  \int_{\Omega_1} \pi_\omega(x_1, \cdot) \d\mu(x_1)  \in L^2(\nu).
\end{aligned}
\end{equation*}
With a slight abuse of notation, we introduce the operators $P_1$ 
and $P_2$ in view of the above identities: 
\begin{equation}\label{eq:defP}
\begin{aligned}
    & P_1 : L^2(\omega) \to L^2(\mu), \quad P_2 : L^2(\omega) \to L^2(\nu),\\
    & P_1 \pi_\omega := 
    \int_{\Omega_2} \pi_\omega(\cdot , x_2) \d\nu(x_2), 
    \quad P_2 \pi_\omega := \int_{\Omega_1} \pi_\omega(x_1, \cdot) \d\mu(x_1).
\end{aligned}
\end{equation}
With these mappings at hand, we define the regularized and penalized objective by
\begin{equation}\label{eq:defregobj}
\begin{aligned}
    & f_{\varepsilon,\gamma} : L^2(\omega) \to \R,\\
    &  f_{\varepsilon,\gamma}(\pi_\omega) := 
        \begin{aligned}[t]
    	        & \int_{\Omega} c\,\pi_\omega \,\d\omega  + \frac{\varepsilon}{2}\, \norm{\pi_\omega}_{L^2(\omega)}^2 \\
            & \quad + \frac 1 {2\gamma_1} \norm{P_1\pi_\omega - \mathbf{1}}^2_{L^2(\mu)} 
            + \frac 1 {2\gamma_2}\norm{P_2\pi_\omega - \mathbf{1}}^2_{L^2(\nu)},
        \end{aligned}
\end{aligned}
\end{equation}
where $\mathbf{1}$ denotes the function, which is set constant to one everywhere.
Given this functional, the regularized and penalized counterpart to \eqref{P} reads 
\begin{equation}
    \tag{P$_{\varepsilon, \gamma}$}
	\label{P_epsilon_gamma}
	\left\{ 
	\begin{aligned}
	    \min \quad &  f_{\varepsilon,\gamma}(\pi_\omega) \\
        \text{s.t.} \quad & \pi_\omega \in L^2(\omega), \quad \pi_\omega \geq 0 \; \text{ $\omega$-a.e.\ in }\Omega,
	\end{aligned}
	\right.
\end{equation}
where $\varepsilon, \gamma_1, \gamma_2 > 0$ are given positive regularization resp.\ penalization parameters.
In view of \eqref{eq:projL2omega} and \eqref{eq:defP}, the addends involving the parameters $\gamma_1$ and $\gamma_2$ 
are just quadratic penalizations of the marginal constraints.
Since \eqref{P_epsilon_gamma} is a coercive quadratic program in the Hilbert space $L^2(\omega)$, 
the direct method of the calculus of variations immediately implies the following:

\begin{lemma}\label{lem:regsolution}
    For every $\varepsilon > 0$ and every $\gamma_1, \gamma_2 > 0$, there exists a unique solution 
    $\bar\pi_\omega^{\varepsilon, \gamma}\in L^2(\omega)$ of \eqref{P_epsilon_gamma}.
\end{lemma}

The measure corresponding to $\bar\pi_\omega^{\varepsilon, \gamma}$ from Lemma \ref{lem:regsolution} 
is denoted by $\bar\pi^{\varepsilon, \gamma} := \bar\pi_\omega^{\varepsilon, \gamma}\, \omega \in \MM(\Omega)$.

\begin{remark}
    We observe that \eqref{P_epsilon_gamma} also admits a solution, if $\mu(\Omega_1) \neq \nu(\Omega_2)$. 
    Thus, the proposed penalization technique also allows to handle unbalanced transport problems.
\end{remark}

\begin{assumption*}
    For the rest of this work, we tacitly assume that $\varepsilon, \gamma_1, \gamma_2 \in (0,1]$
    to simplify the presentation. 
    Since we will drive these parameters to zero anyway in order to approximate the original unregularized problem \eqref{P}, 
    this is no real restriction.
\end{assumption*}

\section{Convergence Analysis}\label{sec:conv}

\subsection{Construction of a Recovery Sequence}\label{sec:recovery}

This section is devoted to the construction of a sequence $\{\pi^*_\rho\}_{\rho > 0}$, which is feasible for 
the regularized problem \eqref{P_epsilon_gamma}, i.e., absolutely continuous w.r.t.\ $\omega$ 
with $L^2$-density, and at the same time converges in a suitable sense to an optimal solution 
$\pi^*$ of \eqref{P}. Our construction of the recovery sequence is inspired by a technique 
used in \cite{CPT23} for the convergence analysis of the entropic regularization.

To construct such a sequence, let $\rho > 0$ be arbitrary and let
$N^{\Omega_1}_\rho, N^{\Omega_2}_\rho \in \N$ denote the smallest number of Borel sets of diameter 
at most $\rho$, which cover $\Omega_1$ resp.\ $\Omega_2$. 
Note that the family of admissible coverings itself is uncountable 
and some coverings might consist of uncountably many  sets. 
However, since $\Omega_k$, $k=1,2$, is compact, there is a finite covering of open sets 
of diameter at most $\rho$ and hence, 
$N^{\Omega_k}_\rho$ is well defined and satisfies $N^{\Omega_k}_\rho \in [1,\infty)$.
The numbers $N^{\Omega_1}_\rho$ and $N^{\Omega_2}_\rho$ can be estimated in terms of the so-called 
\emph{upper box-counting dimension} of $\Omega_1$ resp. $\Omega_2$ given by
\begin{equation*}
    s_k := \overline{\dim}_B(\Omega_k) := \limsup_{\rho \to 0} \frac{\log N^{\Omega_k}_\rho}{- \log \rho}, \quad k=1,2 ,
\end{equation*}
see, e.g., \cite[Section~3.1]{Fal03}.
By definition of $s_k$, 
for all $\delta > 0$, there exists a $0 < \rho^k_\delta < 1$, $k=1,2$, such that
\begin{align}\label{eq:boxnumberestimate}
    N^{\Omega_k}_\rho \leq 
    \rho^{-(s_k+\delta)} \quad \forall\, \rho \leq \rho_\delta^k,\quad k = 1,2. 
\end{align}
The minimal value of the two upper box-counting dimensions is then denoted by
\begin{equation}\label{eq:minupperboxdim}
    s := \min\{ s_1, s_2\}.
\end{equation}

Now, given $\rho >0$,
consider pairwise disjoint finite coverings of $\Omega_1$ and $\Omega_2$ with Borel sets of diameter at most $\rho$, 
which realize $N^{\Omega_1}_\rho$ and $N^{\Omega_2}_\rho$, i.e., 
\begin{equation*}
\begin{aligned}
    & \Omega_1 = \bigcup_{i=1}^{N^{\Omega_1}_\rho} A_i^\rho, \; A_i^\rho \in \BB(\Omega_1), 
    \; A_i^\rho \cap A_l^\rho = \emptyset \text{ for } i \neq l, \; \diam(A_i^\rho) \leq \rho, \, 
    i=1,\hdots,N^{\Omega_1}_\rho\\
    & \Omega_2 = \bigcup_{j=1}^{N^{\Omega_2}_\rho} B_j^\rho, \; B_j^\rho \in \BB(\Omega_2), 
    \; B_{j}^\rho \cap B_l^\rho = \emptyset \text{ for } j \neq l, \; \diam(B_j^\rho) \leq \rho, \, 
    j=1,\hdots,N^{\Omega_2}_\rho.
\end{aligned}
\end{equation*}

\begin{remark}\label{rem:falconer}
Note that in \cite{Fal03} the upper box dimension is defined by taking $N^{\Omega_k}_\rho$ to be the smallest number of sets of diameter at most $\rho$ covering $\Omega_k$. We restrict these coverings to Borel sets since it does not alter the minimal covering number. Any set in a finite cover may be replaced by its closure, which is a Borel set, while preserving its diameter. The equivalent definitions in \cite[Section~3.1]{Fal03} additionally allow the upper box dimension to be characterized by using specific coverings such as closed balls of radius $\rho$.\\
Furthermore, for smooth or Lipschitz manifolds,
the upper box dimension coincides with the Hausdorff dimension, i.e.
\begin{equation*}
	\overline{\text{dim}_B}(\Omega_k) = \text{dim}_H(\Omega_k),
\end{equation*}
where $\text{dim}_H$ denotes the Hausdorff dimension, see, e.g., \cite[Theorem~9.1]{Fal03}. 
Moreover, if $\lambda^d(\Omega_k) > 0$, then
$\overline{\text{dim}_B}(\Omega_k)  = d$ as a consequence of \cite[Proposition~3.2]{Fal03}.
\end{remark}

Given these coverings and an arbitrary minimizer $\pi^*$ of \eqref{P} (which exists by Lemma~\ref{lem:kantexist}), 
we define the measure $\pi^*_\rho \in \MM(\Omega)$ by 
\begin{equation}\label{eq:pideltastar}
    \pi^*_\rho := \sum_{i=1}^{N^{\Omega_1}_\rho} \sum_{j=1}^{N^{\Omega_2}_\rho} \pi^\rho_{ij} \, (\mu\mres A_i^\rho) \otimes (\nu\mres B_j^\rho)
\end{equation} 
with 
\begin{equation*}
    \pi^\rho_{ij} := 
    \begin{cases}
        \frac{\pi^*(A_i^\rho \times B_j^\rho)}{\mu(A_i^\rho) \, \nu(B_j^\rho)} , & \text{if } \mu(A_i^\rho) \, \nu(B_j^\rho) \neq 0,\\
        0, & \text{else.}
    \end{cases}
\end{equation*}
It holds that $\pi_{ij}^\rho \geq 0$ and hence $\pi_\rho^* \geq 0$. 
Additionally, $\pi^*_\rho$ is absolutely continuous w.r.t. $\omega = \mu \otimes \nu$, with Radon-Nikodym density
\begin{equation}\label{eq:pideltastardensity}
    \pi^\rho_\omega := \frac{\d\pi^*_\rho}{\d\omega} 
    = \sum_{i = 1}^{N^{\Omega_1}_\rho} \sum_{j=1}^{N^{\Omega_2}_\rho} \pi^\rho_{ij} \, \chi_{A_i^\rho \times B_j^\rho} 
    \in L^\infty(\omega).
\end{equation}
Since, in addition, $\pi^\rho_\omega \geq 0$ $\omega$-a.e.\ in $\Omega$ by construction, we therefore 
obtain the first desired property of the recovery sequence:

\begin{lemma}\label{lem:pirhofeasPeps}
    For every $\varepsilon, \gamma_1, \gamma_2 > 0$ and every $\rho > 0$, the density function $\pi^\rho_\omega$ 
    from \eqref{eq:pideltastardensity} is feasible for \eqref{P_epsilon_gamma}.
\end{lemma}

For the remainder of this section, we adopt the following notational convention
$\sum_{i=1}^{N^{\Omega_1}_\rho} \sum_{j=1}^{N^{\Omega_2}_\rho} = \sum_{i,j}$.

\begin{lemma}\label{lem:pirhofeasP}
    For every $\rho > 0$, $\pi^*_\rho$ from \eqref{eq:pideltastar} is feasible for \eqref{P}.
\end{lemma}

\begin{proof}
    Since $\pi^*_\rho \geq 0$ by construction, we only have to check the marginal constraints.
    For the first marginal, the feasibility of $\pi^*$ implies 
    \begin{equation*}
    \begin{aligned}
        P_1 \# \pi^*_\rho 
        &= \sum_{i,j} P_1 \# \left( \frac{\pi^*(A_i^\rho \times B_j^\rho)}{\mu(A_i^\rho) \, \nu(B_j^\rho)} 
        (\mu\mres A_i^\rho) \otimes (\nu\mres B_j^\rho) \right) \\
        &= \sum_{i,j} \frac{\pi^*(A_i^\rho \times B_j^\rho)}{\mu(A_i^\rho)} \, \mu\mres A_i^\rho \\
        &= \sum_{i=1}^{N^{\Omega_1}_\rho} \frac{\pi^*(A_i^\rho \times \Omega_2)}{\mu(A_i^\rho)} \, \mu\mres A_i^\rho 
        = \sum_{i=1}^{N^{\Omega_1}_\rho} \mu\mres A_i^\rho = \mu .
    \end{aligned}
    \end{equation*}
    The second marginal constraint is analogously verified.
\end{proof}

The next lemma shows that $\pi^*_\rho - \pi^*$ converges in bounded Lipschitz norm to zero.

\begin{lemma}\label{lem:convpenplan}
    For every $\phi \in C^{0,1}(\Omega)$ and every $\rho > 0$, there holds
    \begin{equation*}
        \Big| \int_\Omega \phi \, \d\pi^* - \int_\Omega \phi \, \d\pi^*_\rho \Big| \leq \sqrt{2}\, \| \phi \|_{\lip} \, \rho , 
    \end{equation*}
    where $\pi^*_\rho$ is defined as in \eqref{eq:pideltastar}.
\end{lemma}

\begin{proof}
By definition of $\pi^*_\rho$ we obtain
\begin{align*}
    & \Big| \int_\Omega \phi \, \d\pi^* - \int_\Omega \phi \, \d\pi^*_\rho \Big| \\
    &\quad = \Big| \sum_{i,j} \Big( \int_{A_i^\rho \times B_j^\rho} \phi \, \d\pi^* 
    - \int_{A_i^\rho \times B_j^\rho} \, \d\pi^* \underbrace{\frac{1}{\mu(A_i^\rho) \, \nu(B_j^\rho)} 
    \int_{A_i^\rho \times B_j^\rho} \phi \, \d(\mu \otimes \nu)}_{=: \Phi_{ij}} \Big) \Big| \\
    &\quad = \Big| \sum_{i,j} \int_{A_i^\rho \times B_j^\rho} (\phi - \Phi_{ij}) \, \d\pi^* \Big| 
    \leq \sum_{i,j} \int_{A_i^\rho \times B_j^\rho} |\phi - \Phi_{ij}| \, \d\pi^*.
\end{align*}
Let $(i,j) \in \set{1,\hdots,N^{\Omega_1}_\rho} \times \set{1,\hdots,N^{\Omega_2}_\rho}$ and $\xi \in A_i^\rho \times B_j^\rho$ be arbitrary. 
Then, the assumption $\phi \in C^{0,1}(\Omega)$ and $\mu \otimes \nu \geq 0$ lead to
\begin{align*}
    |\phi(\xi) - \Phi_{ij}| 
    &= \Big| \frac{\phi(\xi)}{\mu(A_i^\rho) \, \nu(B_j^\rho)} \int_{A_i^\rho \times B_j^\rho} \, \d(\mu \otimes \nu) 
    - \frac{1}{\mu(A_i^\rho) \, \nu(B_j^\rho)} \int_{A_i^\rho \times B_j^\rho} \phi \, \d(\mu \otimes \nu) \Big|\\
    &\leq \frac{1}{\mu(A_i^\rho) \, \nu(B_j^\rho)} \int_{A_i^\rho \times B_j^\rho} |\phi(\xi) - \phi(\zeta)| \, \d(\mu \otimes \nu)(\zeta)\\
    &\leq \| \phi \|_{\lip} \, \diam(A_i^\rho \times B_j^\rho) 
    \leq \sqrt{2}\,\| \phi \|_{\lip} \, \rho.
\end{align*}
Altogether we obtain
\begin{align*}
    \Big| \int_\Omega \phi \, \d\pi^* - \int_\Omega \phi \, \d\pi^*_\rho \Big| 
    & \leq \sqrt{2} \,\| \phi \|_{\lip} \, \rho \sum_{i,j} \pi^*(A_i^\rho \times B_j^\rho) \\
    & = \sqrt{2}\,\| \phi \|_{\lip} \, \rho \, \pi^*(\Omega) 
    = \sqrt{2}\,\| \phi \|_{\lip} \, \rho, 
\end{align*}
which is the assertion.
\end{proof}

\begin{remark}\label{rem:weakast}
    Using the uniform continuity of continuous functions on the compact set $\Omega$, 
    a similar argument as in the above proof also shows that $\pi^*_\rho$ converges weak-$\ast$ to $\pi^*$.
\end{remark}

\begin{lemma}\label{lem:estforreg}
    Let $\pi^* \in \mathcal{M}(\Omega)$ be a solution of \eqref{P}. 
    Then, for all $\delta > 0$, there exists $\rho_\delta > 0$ such that the inequality
    \begin{equation*}
        \int_\Omega c \, \d\bar\pi^{\varepsilon, \gamma} 
        \leq \int_\Omega c \, \d\pi^* + \sqrt{2}\, \| c \|_{\lip} \, \rho + \frac{\varepsilon}{2} \, \rho^{-(s+\delta)}
    \end{equation*}
    holds for every $\rho \leq \rho_\delta$, where $s$ is the number from \eqref{eq:minupperboxdim}.
\end{lemma}

\begin{proof}
Let $\rho > 0$ be arbitrary and denote by $\pi^{\rho}_\omega$ the density of $\pi^*_{\rho}$ as defined in \eqref{eq:pideltastardensity}. 
By taking \eqref{eq:pideltastar}, \eqref{eq:pideltastardensity}, $\pi_{ij}^\rho \geq 0$ for all $i=1,\hdots,N^{\Omega_1}_\rho$, $j=1,\hdots,N^{\Omega_2}_\rho$, the feasibility of $\pi^*$ and the pairwise disjointness of the coverings into account, we obtain the estimate
\begin{equation}\label{eq:N1est}
\begin{aligned}
    \| \pi_\omega^{\rho} \|_{L^2(\omega)}^2 
    &= \int_{\Omega_1} \int_{\Omega_2} |\pi_\omega^{\rho}(x_1,x_2)|^2 \, \d\nu(x_2) \, \d\mu(x_1) \\
    &= \sum_{i=1}^{N^{\Omega_1}_\rho} \frac{1}{\mu(A_i^\rho)} \sum_{j=1}^{N^{\Omega_2}_\rho} 
    \frac{\pi^*(A_i^\rho \times B_j^\rho)^2}{\nu(B_j^\rho)} \\
    &\leq \sum_{i=1}^{N^{\Omega_1}_\rho} \frac{1}{\mu(A_i^\rho)} 
    \sum_{j=1}^{N^{\Omega_2}_\rho} \frac{\pi^*(A_i^\rho \times B_j^\rho) \, \pi^*(\Omega_1 \times B_j^\rho)}{\nu(B_j^\rho)}\\
    &= \sum_{i, j} \frac{\pi^*(A_i^\rho \times B_j^\rho)}{\mu(A_i^\rho)} 
    = \sum_{i=1}^{N^{\Omega_1}_\rho} \frac{\pi^*(A_i^\rho \times \Omega_2)}{\mu(A_i^\rho)} 
    = \sum_{i=1}^{N^{\Omega_1}_\rho} \frac{\mu(A_i^\rho)}{\mu(A_i^\rho)}
    = N^{\Omega_1}_\rho,
\end{aligned}
\end{equation}
Analogously the estimate
\begin{equation}\label{eq:N2est}
\| \pi_\omega^{\rho} \|_{L^2(\omega)}^2 \leq N^{\Omega_2}_\rho
\end{equation}
is obtained by using that $\pi^*(A_i^\rho \times B_j^\rho) \leq \pi^*(A_i^\rho \times \Omega_2) = \mu(A_i^\rho)$.

Now, let $\delta > 0$ be arbitrary and set $\rho_\delta := \min\{\rho_\delta^1,\rho_\delta^2\}$,
where $\rho_\delta^1$ and $\rho_\delta^2$ denote the numbers from \eqref{eq:boxnumberestimate}. 
By combining \eqref{eq:N1est} and \eqref{eq:N2est} with \eqref{eq:boxnumberestimate}, it follows that
\begin{align}\label{eq:estnormpidelta}
    \| \pi_\omega^\rho \|_{L^2(\omega)}^2 
    \leq \min\big\{\rho^{-(s_1+\delta)}, \rho^{-(s_2+\delta)} \big\} 
    = \rho^{-(s + \delta)}\quad \text{for all } 0 < \rho \leq \rho_\delta,
\end{align}
where $s$ is the number from \eqref{eq:minupperboxdim}.
Next, let $\rho \in (0,\rho_\delta]$ be arbitrary. 
Since $\bar\pi_\omega^{\varepsilon, \gamma}$ is the unique solution of \eqref{P_epsilon_gamma}, 
$\pi_\omega^\rho$ is feasible for the latter, and $\varepsilon, \gamma_1, \gamma_2 > 0$, it follows that
\begin{equation}\label{eq:cpiepsgamest}
\int_\Omega c \, \d\bar\pi^{\varepsilon, \gamma} \leq f_{\varepsilon, \gamma}(\bar\pi_\omega^{\varepsilon, \gamma}) \leq f_{\varepsilon, \gamma}(\pi_\omega^\rho).
\end{equation}
The feasibility of $\pi^*_\rho$ for \eqref{P} by Lemma~\ref{lem:pirhofeasP} then leads to
\begin{equation*}
    f_{\varepsilon, \gamma}(\pi_\omega^\rho) 
    = \int_\Omega c \, \pi_\omega^\rho \, \d\omega + \frac{\varepsilon}{2} \, \| \pi_\omega^\rho \|_{L^2(\omega)}^2 
    = \int_\Omega c \, \d\pi_\rho^* + \frac{\varepsilon}{2} \, \| \pi_\omega^\rho \|_{L^2(\omega)}^2.
\end{equation*}
Inserting this into \eqref{eq:cpiepsgamest} yields 
\begin{equation*}
\begin{aligned}
    \int_\Omega c \, \d\bar\pi^{\varepsilon, \gamma} 
    & \leq \int_\Omega c\, \d \pi^* 
    + \int_\Omega c \, \d(\pi_\rho^* - \pi^*) + \frac{\varepsilon}{2} \, \| \pi_\omega^\rho \|_{L^2(\omega)}^2 \\
    & \leq \int_\Omega c\, \d \pi^*
    +  \sqrt{2}\, \| c \|_\lip \, \rho + \frac{\varepsilon}{2}\, \rho^{-(s+\delta)},
\end{aligned}
\end{equation*}
where we used Lemma~\ref{lem:convpenplan} and \eqref{eq:estnormpidelta} was used for the last estimate.
Since $\rho \in (0,\rho_\delta]$ was arbitrary, this finishes the proof.
\end{proof}

At first glance, the estimate $\pi^*(A_i^\rho \times B_j^\rho) \leq \pi^*(\Omega_1 \times B_j^\rho)$ used in 
\eqref{eq:N1est} seems to be fairly rough so that the estimate in \eqref{eq:N1est} appears to be suboptimal.
However, the following example shows that the bound obtained in \eqref{eq:N1est} is sharp and, in general, cannot be improved. 

\begin{example}
Let $\Omega_1 = \Omega_2 = [0,1]$ and $\mu = \nu = \lambda$. 
For $m \in \mathbb{N}$ and $\rho = \frac{1}{m}$, we introduce the coverings
\begin{equation*}
    A_i^\rho = B_i^\rho := 
    \begin{cases}
        [\frac{i-1}{m},\frac{i}{m}), \quad &i=1,\hdots,m-1, \\
        [\frac{m-1}{m},1], \quad &i=m
    \end{cases}
\end{equation*}
of $\Omega_1$ resp.\ $\Omega_2$. 
The family $\{ A_i^\rho \}_{i=1}^m$ consists of $m$ sets of diameter $\frac{1}{m}$ and therefore 
$N^{\Omega_1}_\rho \leq m$. 
Furthermore, for any other pairwise disjoint covering $\{ C_i^\rho \}_{i=1}^n$, $n \in \mathbb{N}$, of $[0,1]$
with Borel sets $C_i^\rho$ satisfying $\text{diam}(C_i^\rho) \leq \frac{1}{m}$ for all $i = 1,\hdots,n$, we find
\begin{equation}\label{eq:coverest}
    1 = \lambda([0,1]) 
    \leq \lambda\Big( \bigcup_{i=1}^n C_i^\rho \Big) 
    = \sum_{i=1}^n \lambda(C_i^\rho)
    \leq \frac{n}{m} .
\end{equation}
This implies $n \geq m$ and consequently $N^{\Omega_1}_\rho = m$. Analogously, we obtain $N^{\Omega_2}_\rho = m$.

Next, let us consider $\pi^* = (\text{id},\text{id})\# \lambda$, where $(\text{id},\text{id}) : [0,1] \to [0,1]^2, \, x \mapsto (x,x)$.
Then it follows for arbitrary $(i,j) \in \{ 1,\hdots,m \} \times \{ 1,\hdots,m \}$ that
\begin{equation*}
    \pi_{ij}^\rho = \frac{\pi^*(A_i^\rho \times B_j^\rho)}{\mu(A_i^\rho) \, \nu(B_j^\rho)} 
    = \frac{\lambda(A_i^\rho \cap B_j^\rho)}{\frac{1}{m^2}} =
    \begin{cases}
        m, \quad &i = j  \\
        0, \quad &i \neq j
    \end{cases},
\end{equation*}
and hence,
\begin{equation*}
    \pi^\rho_\omega 
    = \sum_{i=1}^m \sum_{j=1}^m \pi_{ij}^* \, \chi_{A_i^\rho \times B_j^\rho} = m \sum_{i=1}^m \chi_{A_i^\rho \times
    B_i^\rho},
\end{equation*}
meaning the mass is concentrated along the diagonal. With this expression at hand, we arrive at
\begin{equation*}
    \| \pi^\rho_\omega \|_{L^2(\omega)}^2 
    = m^2 \sum_{i=1}^m \omega(A_i^\rho \times B_i^\rho) 
    = m^2 \sum_{i=1}^m \mu(A_i^\rho) \nu(B_i^\rho) 
    = \sum_{i=1}^m \frac{m^2}{m^2}
    = m = N^{\Omega_1}_\rho,
\end{equation*}
which shows that \eqref{eq:N1est} indeed holds with equality in this example.
\end{example}

\begin{remark}\label{rem:badrate}
    By taking a covering of $\Omega_1$ by cubes of side length $\rho$, one deduces that there is a constant $C>0$, 
    independent of $\rho$, such that 
    \begin{equation}\label{eq:N1estd}
        N^{\Omega_1}_\rho \leq C \, \rho^{-d}.
    \end{equation}
    Therefore, by following the lines of the proof of Lemma~\ref{lem:estforreg}, one always obtains
    an estimate of the following form, no matter what the upper-box-dimension of $\Omega_1$ resp.\ $\Omega_2$ is: 
    \begin{equation}\label{eq:badrate}
        \int_\Omega c \, \d\bar\pi^{\varepsilon, \gamma} 
        \leq \int_\Omega c \, \d\pi^* + \sqrt{2}\, \| c \|_{\lip} \, \rho + \frac{\varepsilon}{2} \, C\, \rho^{-d}
        \quad \forall\, \rho > 0.
    \end{equation}
    If $\lambda^d(\Omega_1) > 0$ and $\lambda^d(\Omega_2) > 0$, 
    then the estimate in \eqref{eq:N1estd} is even sharp, 
    which follows from $s = d$ in this case, see Remark~\ref{rem:falconer}, but can 
    also be seen directly.
    To this end, let $\{ C_i^\rho \}_{i=1}^n$, $n \in \mathbb{N}$, be 
    an arbitrary pairwise disjoint covering of $\Omega_1$
    with Borel sets $C_i^\rho$ of diameter at most $\rho$. Then we estimate analogously to 
    \eqref{eq:coverest} to obtain 
    \begin{equation*}
        0 < M := \lambda^d(\Omega_1) \leq \lambda^d\Big( \bigcup_{i=1}^n C_i^\rho \Big) 
        = \sum_{i=1}^n \lambda^d(C_i^\rho) \leq n \, \rho^d
        \quad \Longrightarrow \quad 
        n \geq M \, \rho^{-d}.
    \end{equation*}        
    Consequently, if both $\mu$ and $\nu$ are absolutely continuous w.r.t.\ the Lebesgue measure $\lambda^d$
    such that $\lambda^d(\Omega_1) = \lambda^d(\supp(\mu))> 0$ and $\lambda^d(\Omega_2) = \lambda^d(\supp(\nu))> 0$, 
    cf.\ Remark~\ref{rem:support}, then our method of proof based on the construction in \eqref{eq:pideltastar}
    does not deliver an estimate better than \eqref{eq:badrate}.
\end{remark}

\subsection{Weak-$\ast$ Convergence of the Optimal Transport Plans}\label{sec:weakast}

With the previous results at hand, we can now address the weak-$\ast$ convergence of the 
solutions of the regularized problems towards a solution of the original Kantorovich problem.

\begin{lemma}\label{lem:pibound}
    Let $(\varepsilon, \gamma_1, \gamma_2)\in (0,1]^3$ be given.
    Then there exists a constant $C > 0$, independent of $\varepsilon$, $\gamma_1$ and $\gamma_2$, 
    such that $\|\bar\pi^{\varepsilon, \gamma}_\omega\|_{L^1(\omega)} \leq C$.
\end{lemma}

\begin{proof}
    Let us define $\tilde\pi_\omega \in C(\Omega) \subset L^2(\omega)$ via $\tilde\pi_\omega \equiv \mathbf{1}$. 
    Then the penalization terms vanish, 
    i.e., $\| P_1\tilde\pi_\omega - \mathbf{1} \|_{L^2(\mu)} = \| P_2\tilde\pi_\omega - \mathbf{1} \|_{L^2(\nu)} = 0$.
    The optimality of $\bar\pi^{\varepsilon, \gamma}_\omega$ therefore yields
    \begin{align*}
        f_{\varepsilon,\gamma}(\bar\pi^{\varepsilon, \gamma}_\omega) 
        \leq f_{\varepsilon, \gamma}(\tilde\pi_\omega) 
        = \int_\Omega c \, \tilde\pi_\omega \, \d\omega + \frac{\varepsilon}{2} \,\| \tilde\pi_\omega \|_{L^2(\omega)}^2
        \leq \| c \|_\infty + \frac{1}{2} =: C < \infty.
    \end{align*}
    By the non-negativity assumption on $c$, this implies
    \begin{align}\label{eq:penaltyconvergence}
        \| P_1\bar\pi^{\varepsilon, \gamma}_\omega - \mathbf{1} \|_{L^2(\mu)}^2 
        + \| P_2\bar\pi^{\varepsilon, \gamma}_\omega - \mathbf{1} \|_{L^2(\nu)}^2 
        \leq 2 C (\gamma_{1} + \gamma_{2}).
    \end{align}
    Using the definition of $P_1$ in \eqref{eq:defP} along with the non-negativity of $\bar\pi^{\varepsilon, \gamma}_\omega$
	and $\mu(\Omega_1) = 1$ by assumption, we deduce
    \begin{equation}\label{eq:piL1est}
    \begin{aligned}
        \| \bar\pi^{\varepsilon, \gamma}_\omega \|_{L^1(\omega)} 
        = \int_\Omega \bar\pi^{\varepsilon, \gamma}_\omega \, \d\omega 
        & = \int_{\Omega_1} P_1\bar\pi^{\varepsilon, \gamma}_\omega \, \d\mu \\
        & \leq \int_{\Omega_1} |P_1\bar\pi^{\varepsilon, \gamma}_\omega - \mathbf{1}| \d\mu + \mu(\Omega_1)\\
        &\leq \| P_1\bar\pi^{\varepsilon, \gamma}_\omega - \mathbf{1} \|_{L^2(\mu)} +1
        \leq \sqrt{2C (\gamma_{1} + \gamma_{2})} +1,
    \end{aligned}    
    \end{equation}
    which gives the claim.
\end{proof}

\begin{theorem}\label{thm:weakconvnew}
    Let $\{\varepsilon_n\}_{n \in \mathbb{N}}$, $\{\gamma_{1,n}\}_{n \in \mathbb{N}}$ 
    and $\{\gamma_{2,n}\}_{n \in \mathbb{N}}$ be null sequences. 
    Furthermore let $\bar\pi^n_\omega \in L^2(\omega)$ be the solution of \eqref{P_epsilon_gamma} 
    for $\varepsilon = \varepsilon_n$, $\gamma_1 = \gamma_{1,n}$ and $\gamma_2 = \gamma_{2,n}$. 
    Then, the sequence of measures corresponding to the densities $\bar\pi^n_\omega$, 
    denoted by $\{\bar\pi_n\}_{n \in \mathbb{N}} \subset \mathcal{M}(\Omega)$, 
    admits a weak-$*$ convergent subsequence 
    and every weak-$*$ accumulation point of $\{\bar\pi_n\}$ is a minimizer of \eqref{P}.
\end{theorem}

\begin{proof}
W.l.o.g.\ we assume that $\varepsilon_n, \gamma_{1,n}, \gamma_{2,n} \leq 1$ for all $n\in \N$.
Then Lemma~\ref{lem:pibound} implies
\begin{equation*}
    \| \bar\pi_n \|_{\mathcal{M}(\Omega)} 
    = \| \bar\pi^n_\omega \|_{L^1(\omega)} \leq C \quad \forall\, n\in \N.
\end{equation*}
Hence, the sequence of measures $\{\bar\pi_n\}$ is bounded in $\mathcal{M}(\Omega)$. 
By the Radon-Riesz representation theorem, $\mathcal{M}(\Omega)$ is isometrically isomorphic to $C(\Omega)^*$ 
and, as $C(\Omega)$ is separable, there exists a weak-$*$ convergent subsequence as claimed.

Next, let $\bar\pi \in \mathcal{M}(\Omega)$ be any such weak-$*$ accumulation point. 
To ease notation, we assume w.l.o.g. that the whole sequence $\{\bar\pi_n\}$ converges weak-$*$ to $\bar\pi$. 
We first show that $\bar\pi$ is feasible for \eqref{P}. By \eqref{eq:penaltyconvergence}, 
we already know that $P_1 \bar\pi^n_\omega$ converges strongly in $L^2(\mu)$ to $\mathbf{1}$, 
which implies strong convergence in $L^1(\Omega)$ and, in turn, yields
\begin{equation*}
	\abs{\dual{P_1\#\bar\pi_n - \mu}{\varphi}_{C(\Omega)}} 
	= \Big| \int_\Omega P_1(\bar\pi_\omega^n-\mathbf{1}) \, \varphi \, \d\mu \Big|
	\leq \| \varphi \|_{L^\infty(\Omega)} \| P_1(\bar\pi_\omega^n - \mathbf{1}) \|_{L^1(\Omega)}
\end{equation*}
for all $\varphi \in C(\Omega)$.
Therefore, $P_1 \# \bar\pi_n \overset{\ast}{\rightharpoonup} \mu$ holds true. 
Moreover, $\bar\pi_n 
\overset{\ast}{\rightharpoonup} \bar\pi$ leads to
\begin{align*}
    \int_{\Omega_1} \varphi \, \d(P_1 \# \bar\pi_n) = \int_\Omega \varphi \circ P_1 \, \d\bar\pi_n 
    \to \int_\Omega \varphi \circ P_1 \, \d\bar\pi = \int_{\Omega_1} \varphi \, \d(P_1 \# \bar\pi)
\end{align*}
for all $\varphi \in C(\Omega)$. Hence, $P_1\#\bar\pi = \mu$ follows and, by an analogous argumentation, 
one shows $P_2\#\bar\pi = \nu$. 
Finally, since the set $\{ \pi \in \mathcal{M}(\Omega) : \pi \geq 0 \}$ is weak-$*$ closed, 
we obtain $\bar\pi \geq 0$ and so $\bar\pi \in \Pi(\mu,\nu)$ as claimed.

To show its optimality, let $\pi^* \in \Pi(\mu,\nu)$ be an arbitrary minimizer of \eqref{P} and fix $\delta > 0$. 
Since $\varepsilon_n \to 0$, the choice
\begin{equation}\label{eq:rhoepscoupling}
    \rho = \rho_n := \varepsilon^{\frac{1}{1+s+\delta}}_n
\end{equation}
satisfies $\rho_n \to 0$ and thus, $\rho_n \leq \rho_\delta$ for all $n \in \N$ sufficiently large, where 
$\rho_\delta$ is the number from Lemma~\ref{lem:estforreg}. 
Therefore, Lemma~\ref{lem:estforreg} is applicable, which, together with \eqref{eq:rhoepscoupling}, results in 
\begin{equation*}
\begin{aligned}
    \int_\Omega c \, \d\bar\pi_n \leq \int_\Omega c \, \d\pi^* +
    \Big( \sqrt{2}\, \| c \|_\lip + \frac{1}{2} \Big)  \varepsilon^{\frac{1}{1+s+\delta}}_n.
\end{aligned}
\end{equation*}
In combination with the weak-$*$ convergence of $\{\bar\pi_n\}$, we obtain
\begin{equation*}
    \int_\Omega c \, \d\bar\pi \leq \int_\Omega c \, \d\pi^*
\end{equation*}
and as $\pi^*$ was optimal for \eqref{P}, this implies the desired optimality of $\bar\pi$.
\end{proof}

\begin{remark}
    If the Kantorovich problem \eqref{P} admits a unique solution, then a classical argument by contradiction 
    yields the weak-$\ast$ convergence of the whole sequence $\{\bar\pi_n\}$. 
    Under our general assumptions, one can however not guarantee the solution of \eqref{P} to be unique.
    Uniqueness of the optimal transport plan is for instance ensured in the setting of the celebrated 
    Brenier's structure theorem, i.e., when the transportation costs are strictly convex and $\mu$ 
    is absolutely continuous w.r.t.\ the Lebesgue measure, see, e.g., \cite[Section~1.3]{San15}.
\end{remark}

\begin{remark}\label{rem:contcosts}
    If $c: \Omega \to \R$ is just continuous, then one has to replace \eqref{eq:penaltyconvergence} by 
    \begin{equation}\label{eq:penaltyconv2}
    \begin{aligned}
        & \| P_1\bar\pi^{\varepsilon, \gamma}_\omega - \mathbf{1} \|_{L^2(\mu)}^2 
        + \| P_2\bar\pi^{\varepsilon, \gamma}_\omega - \mathbf{1} \|_{L^2(\nu)}^2 \\
        & \qquad \leq 2  (\gamma_{1} + \gamma_{2}) 
        \Big( f_{\varepsilon, \gamma}(\bar\pi_\omega^{\varepsilon, \gamma}) 
        - \int_\Omega c\, \bar\pi_\omega^{\varepsilon, \gamma}\d\omega\Big) \\
        & \qquad \leq 2  (\gamma_{1} + \gamma_{2}) \Big(C + \|c\|_\infty \, \|\bar\pi^{\varepsilon, \gamma}_\omega\|_{L^1(\omega)}\Big).
    \end{aligned}
    \end{equation}
    Together with \eqref{eq:piL1est}, this again gives an $L^1$-estimate for $\bar\pi^{\varepsilon, \gamma}_\omega$, 
    provided that $\gamma_1$ and $\gamma_2$ are sufficiently small, namely 
    $\gamma_1 + \gamma_2 \leq 1/(4\|c\|_\infty)$ so that the $L^1$-norm of $\bar\pi^{\varepsilon, \gamma}_\omega$ 
    on the right hand side in the above estimate can be compensated by the left hand side in \eqref{eq:piL1est}. 
    This again gives the existence of weak-$\ast$ accumulation points as in the proof of Theorem~\ref{thm:weakconvnew}. 
    
    Moreover, if $c$ is just continuous, one can argue as in the proof of Lemma~\ref{lem:estforreg} to obtain 
    \begin{equation*}
        \int_\Omega c \, \d\bar\pi^{\varepsilon, \gamma} 
        \leq \int_\Omega c\, \d \pi^* 
        + \int_\Omega c \, \d(\pi_\rho^* - \pi^*)  + \frac{\varepsilon}{2}\, \rho^{-(s+\delta)}.
    \end{equation*}
    Now, by choosing $\rho$ as in \eqref{eq:rhoepscoupling} and using the weak-$\ast$ convergence of 
    $\pi^*_\rho$ to $\pi^*$, cf.\ Remark~\ref{rem:weakast}, one finds that 
    \begin{equation*}
        \int_\Omega c \, \d\bar\pi \leq \int_\Omega c\,\d\pi^*, 
    \end{equation*}
    which again gives the optimality of a weak-$\ast$ accumulation point $\bar\pi$. 
    Note that the feasibility of $\bar\pi$ follows exactly as in the proof of Theorem~\ref{thm:weakconvnew} 
    by employing \eqref{eq:penaltyconv2} along with the boundedness of $\bar\pi_\omega^{\varepsilon, \gamma}$ 
    in $L^1(\omega)$.
    
    Therefore, the assertion of Theorem~\ref{thm:weakconvnew} also holds for transportation costs 
    that do not satisfy our standing assumptions but are only continuous. 
    The proofs in the following Section~\ref{sec:rate}, however, heavily rely on the standing assumptions on $c$.
    We again emphasize that these assumptions are fulfilled in many practically relevant examples, 
    such as Wasserstein-$p$-distances with $p \in [1, \infty)$.
\end{remark}

\subsection{Convergence Rate for the Optimal Transportation Costs}\label{sec:rate}

As we will see in the following, in contrast to the transport plans, the transport costs 
converge to the optimal value of the Kantorovich problem along the whole sequence. 
Additionally, we are able to show a convergence rate.
In order to establish this result, we first need to prove several auxiliary lemmas.

\begin{lemma}\label{lem:einheitsmassnew}
Let $D \subset \mathbb{R}^d$ be compact and let 
$\rho \in \mathcal{M}(D)$ and $e \in \mathcal{M}(D)$ with $\| e \|_{\mathcal{M}(D)} = 1$ be given. Then it holds that
\begin{align*}
\Big\| \frac{\rho}{\| \rho \|_{\mathcal{M}(D)}} - e \Big\|_{\mathcal{M}(D)} \leq 2 \| \rho - e \|_{\mathcal{M}(D)}.
\end{align*}
\end{lemma}

\begin{proof}
The triangle inequality implies
\begin{align*}
    \left\| \frac{\rho}{\norm{\rho}_{\mathcal{M}(D)}} - e \right\|_{\mathcal{M}(D)} 
    \leq \left\| \frac{\rho}{\norm{\rho}_{\mathcal{M}(D)}} - \rho \right\|_{\mathcal{M}(D)} + \| \rho - e \|_{\mathcal{M}(D)}
\end{align*}
and for the first term on the right hand side, we obtain
    \begin{equation*}
    \begin{aligned}
        \Big\|  \frac{\rho}{\|\rho\|_{\MM(D)}} - \rho \Big\|_{\MM(D)}
        &= \sup_{\|\varphi\|_\infty = 1} \int_D \varphi\,\d\Big( \frac{\rho}{\|\rho\|_{\MM(D)}} - \rho\Big)\\
        &= \Big| \frac{1}{\|\rho\|_{\MM(D)}} - 1\Big| \sup_{\|\varphi\|_\infty = 1} \int_D \varphi\,\d\rho \\
        &= \big| \|\rho\|_{\MM(D)} - 1 \big|\\
        &= \big| \|\rho\|_{\MM(D)} - \|e\|_{\MM(D)} \big| \leq \|\rho - e\|_{\MM(D)},
    \end{aligned}
    \end{equation*}
which gives the claim.
\end{proof}

\begin{lemma}\label{lem:kantcosts}
Let $(\veps,\gamma_1,\gamma_2)\in \R^3_+$ be given and denote the solution of \eqref{P_epsilon_gamma} by $\bar\pi^{\veps,\gamma}_\omega$. Furthermore, let $\pi^* \in \Pi(\mu,\nu)$ be an optimal transport plan for \eqref{P}. Then there is a constant $C > 0$, independent of $\veps$ and $\gamma_{1,2}$, such that
\begin{align}\label{eq:kantcosts}
    \int_\Omega c \, \d\pi^* 
    \leq \int_\Omega c \, \bar\pi^{\veps,\gamma}_\omega \, \d\omega 
    + C \big( \| P_1 \bar\pi^{\veps,\gamma}_\omega - \mathbf{1} \|_{L^1(\mu)} 
    + \| P_2 \bar\pi^{\veps,\gamma}_\omega - \mathbf{1} \|_{L^1(\nu)} \big).
\end{align}
\end{lemma}

\begin{proof}
As before, we denote the non-negative Borel measure associated with $\bar\pi^{\veps,\gamma}_\omega$ by
$\bar\pi^{\varepsilon, \gamma} := \bar\pi_\omega^{\varepsilon, \gamma} \omega$.
Let us first assume that $\bar\pi^{\varepsilon, \gamma} \neq 0$.
In this case, we define
\begin{equation*}
    \hat\mu :
    = \frac{P_1 \# \bar\pi^{\veps,\gamma}}{\| P_1 \# \bar\pi^{\veps,\gamma} \|_{\MM(\Omega_1)}}, \quad 
    \hat\nu := \frac{P_2 \# \bar\pi^{\veps,\gamma}}{\| P_2 \# \bar\pi^{\veps,\gamma} \|_{\MM(\Omega_2)}}, \quad 
    \hat\pi := \frac{\bar\pi^{\veps,\gamma}}{\| \bar\pi^{\veps,\gamma} \|_{\MM(\Omega)}}.
\end{equation*}
Then, $\| \hat\mu \|_{\MM(\Omega_1)} = \| \hat \nu \|_{\MM(\Omega_2)} = 1$ and, due to
\begin{equation*}
\| P_1 \# \bar\pi^{\veps,\gamma} \|_{\MM(\Omega_1)} = (P_1 \# \bar\pi^{\veps,\gamma})(\Omega_1) = \bar\pi^{\veps,\gamma}(\Omega) = \| \bar\pi^{\veps,\gamma}_\omega \|_{L^1(\omega)},
\end{equation*}
there holds that $P_1 \# \hat\pi = \hat\mu$ and $P_2 \# \hat\pi = \hat\nu$, i.e., $\hat\pi \in \Pi(\hat\mu,\hat\nu)$.
Consequently, by \cite[Lemma~3.2]{HMM24}, see also \cite{BP22}, 
    there exists a non-negative coupling $\tilde\pi_{1} \in \Pi(\hat \mu,\nu)$ with 
    \begin{equation*}
        W_1(\tilde\pi_{1}, \hat\pi) \leq W_1(\hat\nu, \nu),
    \end{equation*}
    where $W_1$ denotes the Wasserstein-1-distance of the respective measures. 
    Applying this lemma again, we find another non-negative coupling $\tilde\pi \in \Pi(\mu, \nu)$ with 
    \begin{equation}\label{eq:gluenew}
        W_1(\tilde\pi, \tilde\pi_{1}) \leq W_1(\hat\mu, \mu).
    \end{equation}
    Thus $\tilde\pi$ is feasible for \eqref{P} and the optimality of $\pi^*$ yields
    \begin{equation}\label{eq:masssplitnew}
    \begin{aligned}
        \int_\Omega c\,\d\pi^*
        \leq \int_\Omega c\,\d\tilde\pi 
        \leq \int_\Omega c\,\d(\tilde\pi  - \tilde\pi_{1}) 
        + \int_\Omega c\,\d(\tilde\pi_{1} - \hat\pi )
        + \int_\Omega c\, \d\hat\pi\, .
    \end{aligned}
    \end{equation}        
    We estimate the first two terms on the right hand side by means of the Kantorovich-Rubinstein-duality,
     cf., e.g., \cite[5.16]{Vil09} or \cite[Eq.~(3.1)]{San15}:
    \begin{equation*}
    \begin{aligned}
        \int_\Omega c\,\d(\tilde\pi - \tilde\pi_{1}) 
        &= \|c\|_{\lip}\, \int_\Omega \frac{c}{\|c\|_{\lip}} \,\d(\tilde\pi - \tilde\pi_{1}) \\
        &\leq \|c\|_{\lip}\, \sup\Big( \int_\Omega u \,\d(\tilde\pi - \tilde\pi_{1}) 
        \colon u \in C^{0,1}(\Omega), \|u\|_{\lip} \leq 1 \Big) \\
        &= \|c\|_{\lip}\, W_1(\tilde\pi, \tilde\pi_{1}) \leq \|c\|_{\lip}\, W_1(\hat\mu, \mu),
    \end{aligned}
    \end{equation*}
    where we used \eqref{eq:gluenew} for the last estimate. For the Wasserstein-1-distance of $\hat\mu$ and $\mu$, 
    there holds by \cite[Theorem~6.15]{Vil09} that 
    \begin{equation*}
         W_1(\hat\mu, \mu) \leq \diam(\Omega_1) \,\|\hat\mu - \mu\|_{\MM(\Omega_1)}
         \leq 2 \, \diam(\Omega_1) \, \| P_1 \# \bar\pi^{\veps,\gamma} - \mu\|_{\MM(\Omega_1)},
    \end{equation*}
    where we used Lemma~\ref{lem:einheitsmassnew} and $\|\mu\|_{\MM(\Omega_1)}=1$
    for the last inequality. We thus arrive at 
    \begin{equation*}
        \int_\Omega c\,\d(\tilde\pi - \tilde\pi_{1}) 
        \leq 2\, \|c\|_{\lip}\, \diam(\Omega_1) \, \| P_1 \# \bar\pi^{\veps,\gamma} - \mu\|_{\MM(\Omega_1)},
    \end{equation*}
    and a completely analogous estimate for the second term on the right hand side of \eqref{eq:masssplitnew} gives 
    \begin{equation}\label{eq:pihatineqnew}
    \begin{aligned}
        \int_\Omega c\,\d\pi^*
        & \leq \int_\Omega c\, \d\hat\pi + C 
        \Big(\| P_1 \# \bar\pi^{\veps,\gamma} - \mu\|_{\MM(\Omega_1)}
        + \| P_2 \# \bar\pi^{\veps,\gamma} - \nu\|_{\MM(\Omega_2)}\Big) \\
        & = \int_\Omega c\, \d\hat\pi + 
        C \Big( \|P_1 \bar\pi^{\varepsilon, \gamma}_\omega - \mathbf{1} \|_{L^1(\mu)} 
        +  \|P_2 \bar\pi^{\varepsilon, \gamma}_\omega - \mathbf{1} \|_{L^1(\nu)} \Big) 
    \end{aligned}
    \end{equation}
    with $C := 2\,\|c\|_{\lip} (\diam(\Omega_1) + \diam(\Omega_2))$.
    Using the definition of $\hat\pi$, we find
    \begin{equation*}
    \begin{aligned}
        \int_\Omega c\, \d\hat\pi 
        & = \frac{1}{\|\bar\pi^{\varepsilon, \gamma}_\omega\|_{L^1(\omega)}} 
        \int_\Omega c\, \bar\pi^{\varepsilon, \gamma}_\omega\,\d\omega  \\
        & =  \int_\Omega c\, \bar\pi^{\varepsilon, \gamma}_\omega\,\d\omega  
        + \frac{1 - \|\bar\pi^{\varepsilon, \gamma}_\omega\|_{L^1(\omega)}}{\|\bar\pi^{\varepsilon, \gamma}_\omega
        \|_{L^1(\omega)}}
        \int_\Omega c\, \bar\pi^{\varepsilon, \gamma}_\omega\,\d\omega  \\
        & \leq \int_\Omega c\, \bar\pi^{\varepsilon, \gamma}_\omega\,\d\omega 
        + \frac{\abs{1 - \|\bar\pi^{\varepsilon, \gamma}_\omega\|_{L^1(\omega)}}}
        {\|\bar\pi^{\varepsilon, \gamma}_\omega\|_{L^1(\omega)}} \|c\|_\infty \|\bar\pi^{\veps,\gamma}_\omega\|_{L^1(\omega)} \\
        & =  \int_\Omega c\, \bar\pi^{\varepsilon, \gamma}_\omega\,\d\omega  
        + \|c\|_\infty \, 
        \abs*{\int_{\Omega_1}\int_{\Omega_2} \bar\pi^{\varepsilon, \gamma}_\omega\, \d\nu\, \d\mu -1} \\
        & =  \int_\Omega c\, \bar\pi^{\varepsilon, \gamma}_\omega\,\d\omega  
        + \|c\|_\infty \, 
        \abs*{\int_{\Omega_1} (P_1 \bar\pi^{\varepsilon, \gamma}_\omega - \mathbf{1}) \d\mu } \\
        & \leq \int_\Omega c\, \bar\pi^{\varepsilon, \gamma}_\omega\,\d\omega  
        + \|c\|_\infty \, \|P_1 \bar\pi^{\varepsilon, \gamma}_\omega - \mathbf{1} \|_{L^1(\mu)} .
    \end{aligned}
    \end{equation*}
    Inserting this in \eqref{eq:pihatineqnew} gives the claim.
    
    If $\bar\pi^{\varepsilon, \gamma} = 0$, then we deduce from the optimality of $\bar\pi^*$
    and $\mu(\Omega_1) = \nu(\Omega_2) = 1$ that
    \begin{equation*}
    \begin{aligned}
        \int_\Omega c\, \d\pi^* &\leq \int_\Omega c\, \d(\mu\otimes \nu)  \\
        &\leq \|c\|_{\infty}\, |\mu|(\Omega_1) \, |\nu|(\Omega_2) \\
        &= \frac{\|c\|_{\infty}}{2}\big( \|\mathbf{1}\|_{L^1(\mu)} + \|\mathbf{1}\|_{L^1(\nu)}\big) \\
        &= \int_{\Omega} c\, \bar\pi^{\varepsilon, \gamma}_\omega\, \d\omega 
        + \frac{\|c\|_\infty}{2} \big(\|P_1\bar\pi^{\varepsilon, \gamma}_\omega - \mathbf{1}\|_{L^1(\mu)}
        + \|P_2\bar\pi^{\varepsilon, \gamma}_\omega - \mathbf{1}\|_{L^1(\nu)}\big),
    \end{aligned}
    \end{equation*}
    which gives the result also in this case.
\end{proof}

\begin{remark}
	Alternatively, $\tilde\pi$ in the above proof can be constructed by using the concept of 
	shadows from \cite{EN23}. However, in order to obtain a self-contained argument, we 
	decided to proceed as in the proof above.
\end{remark}

The next step is to provide an estimate for the bracket on the right hand side of \eqref{eq:kantcosts}. 
In view of \eqref{eq:penaltyconvergence} and H\"older's inequality, one immediately 
sees that this bracket is of order $\sqrt{\gamma_1 + \gamma_2}$. However, this estimate can be significantly improved 
as we will see in the following. For this purpose, we have to investigate the dual problem to \eqref{P_epsilon_gamma}, 
which is done next.

Since \eqref{P_epsilon_gamma} is a quadratic problem in the Hilbert space $L^2(\omega)$ 
and the regularization term ensures the coercivity of the objective, we immediately find the following:
\begin{lemma}\label{lem:VI}
    Let $(\varepsilon, \gamma_1, \gamma_2) \in \R^3_+$ be given.
    A function $\bar\pi^{\varepsilon,\gamma}_\omega \in L^2(\omega)$ is a solution of \eqref{P_epsilon_gamma}, 
    if and only if it satisfies the following variational inequality of the first kind:
    \begin{equation}\tag{VI$_{\varepsilon, \gamma}$}\label{eq:VI}
    \begin{aligned}
         & \bar\pi^{\veps,\gamma}_\omega \in L^2(\omega)_+, \\
         & 
         \begin{aligned}
             \big( c + \varepsilon\,\bar\pi^{\veps,\gamma}_\omega 
             & + \gamma_1^{-1} P_1^*(P_1 \bar\pi^{\veps,\gamma}_\omega - \mathbf{1}) \\
             & + \gamma_2^{-1} P_2^*(P_2 \bar\pi^{\veps,\gamma}_\omega - \mathbf{1}) ,
             \pi - \bar\pi^{\veps,\gamma}_\omega \big)_{L^2(\omega)} \geq 0
             \quad \forall\,\pi \in L^2(\omega)_+ ,
         \end{aligned}
    \end{aligned}
    \end{equation}
    with $L^2(\omega)_+ := \{ \pi \in L^2(\omega) \colon \pi \geq 0 \text{ $\omega$-a.e.\ in }\Omega \}$.
\end{lemma}

With this at hand, we are able to introduce optimality conditions for \eqref{P_epsilon_gamma} in dual variables.

\begin{lemma}\label{lem:alphabeta}
    Let $(\varepsilon, \gamma_1, \gamma_2) \in \R^3_+$ be given. Then $\bar\pi^{\veps,\gamma}_\omega$ is a solution of 					\eqref{P_epsilon_gamma}, if and only if there exist dual variables $\alpha \in L^2(\mu)$ and $\beta \in L^2(\nu)$ 
    such that 
    \begin{align}
		& \bar\pi^{\veps,\gamma}_\omega = 
		\varepsilon^{-1} ( \alpha \oplus \beta - c )_+
		& & \text{$\omega$-a.e.\ in }\Omega, \label{eq:pialphabeta}\\
		& \int_{\Omega_2} \veps^{-1} (\alpha\oplus \beta - c )_+ \,\d\nu
		+ \gamma_1 \,\alpha
		= \mathbf{1}& & \text{$\mu$-a.e.\ in }\Omega_1, \label{eq:alphaeqnew}\\ 
		& \int_{\Omega_1} \veps^{-1} (\alpha \oplus \beta - c\big)_+ \,\d\mu
		+ \gamma_2 \,\beta  
		= \mathbf{1} & & \text{$\nu$-a.e.\ in }\Omega_2, \label{eq:betaeqnew}
	\end{align}
	with $(\alpha \oplus \beta - c)_+ := \max\{ 0, \alpha \oplus \beta - c \}$.
\end{lemma}

\begin{proof}
	We define 
    \begin{equation}\label{eq:defalphabetanew}
        \alpha := - \gamma_1^{-1} (P_1 \bar\pi^{\veps,\gamma}_\omega - \mathbf{1}) \in L^2(\mu), \quad
        \beta := - \gamma_2^{-1} (P_2 \bar\pi^{\veps,\gamma}_\omega - \mathbf{1}) \in L^2(\nu).        
    \end{equation}
    According to \cite[Thm.~3.16]{BC17}, \eqref{eq:VI} is equivalent to
    \begin{equation}\label{eq:projnew}
        \bar\pi^{\veps,\gamma}_\omega
        = \proj_{L^2(\omega)_+} \big( \varepsilon^{-1} (P_1^*\alpha + P_2^*\beta - c)\big) ,
    \end{equation}
    where $\proj_{L^2(\omega)_+}$ is the $L^2(\omega)$-projection on $L^2(\omega)_+$, which 
    is simply given by
    \begin{equation*}
        \proj_{L^2(\omega)_+}(g)(x_1, x_2) 
        = (g(x_1, x_2))_+ \quad \text{$\omega$-a.e.\ in }\Omega
    \end{equation*}
    for all $g \in L^2(\omega)$.
    Inserting this in \eqref{eq:projnew} and the resulting equation in \eqref{eq:defalphabetanew} gives the result 
    after rearranging. Note that $\bar\pi^{\veps,\gamma}_\omega$ from \eqref{eq:projnew}
    solves \eqref{P_epsilon_gamma} due to Lemma \ref{lem:VI}.
    Furthermore, note in this context that the adjoint of $P_1$ is simply given by $(P_1^* \alpha)(x_1, x_2) =
    \alpha(x_1)$ for $\omega$-almost all $(x_1, x_2) \in \Omega$ and analogously for $P_2$, which along with the definition 
    of $\oplus$ implies the assertion. 
\end{proof}

In \cite{LMM21}, it has been shown that the dual variables in the setting without penalization 
(i.e., $\varepsilon > 0$ and $\gamma_1 = \gamma_2 = 0$) satisfy the optimality system in
\eqref{eq:pialphabeta}--\eqref{eq:betaeqnew} with $\gamma_1 = \gamma_2 = 0$.
The underlying analysis however is not at all as trivial as in our case 
and the multipliers are not unique without penalization, which is well the case when $\gamma_1, \gamma_2 > 0$  
as we will see next.

\begin{lemma}\label{lem:browderminty}
    Let $(\varepsilon, \gamma_1, \gamma_2) \in \R^3_+$ be given. 
    Then, for every $\mu \in \MM(\Omega_1)$, $\nu \in \MM(\Omega_2)$, $\mu, \nu \geq 0$, 
    and every $c \in L^2(\omega)$ with $\omega = \mu \otimes \nu$,  
    there exists a unique solution $(\alpha, \beta) \in L^2(\mu) \times L^2(\nu)$ of 
    the system of equations in \eqref{eq:alphaeqnew}--\eqref{eq:betaeqnew}.
\end{lemma}

\begin{proof}
    Owing to the monotonicity and Lipschitz continuity of $L^2(\omega) \ni w \mapsto w_+ \in L^2(\omega)$, 
    it is easy to see that the mapping
    \begin{equation*}
        L^2(\mu) \times L^2(\nu) \ni 
        \begin{pmatrix}
            \alpha \\ \beta
        \end{pmatrix}
        \mapsto 
        \begin{pmatrix}
            \int_{\Omega_2}  (\alpha\oplus \beta - c )_+ \,\d\nu + \varepsilon\,\gamma_1 \,\alpha \\
            \int_{\Omega_1}  (\alpha \oplus \beta - c\big)_+ \,\d\mu + \varepsilon\, \gamma_2 \,\beta
        \end{pmatrix}
        \in L^2(\mu) \times L^2(\nu)
    \end{equation*}
    is continuous and strongly monotone. The assertion then follows from the Browder-Minty-theorem.
\end{proof}

\begin{lemma}\label{lem:estsumalphabeta}
	Let $(\varepsilon, \gamma_1, \gamma_2) \in (0,1]^3$ be given. 
	Then there exists a constant $C > 0$, independent of $\veps, \gamma_1$ and $\gamma_2$, such that
    $\| \alpha \oplus \beta \|_{L^1(\omega)} \leq C$, where $(\alpha, \beta)$ is the unique solution of 
    \eqref{eq:alphaeqnew}--\eqref{eq:betaeqnew}.
\end{lemma}

\begin{proof}
	Multipliying both sides of \eqref{eq:alphaeqnew} with $\alpha$, integrating with respect to $\mu$ and subsequently integrating with respect to $		\nu$ leads to
	\begin{equation}\label{eq:alphaeqmult}
		\int_{\Omega_1} \int_{\Omega_2} \varepsilon^{-1} (\alpha \oplus \beta - c)_+ \, \alpha \, \d\nu \, \d\mu
		+ \gamma_1 \| \alpha \|^2_{L^2(\mu)} 
		= \int_{\Omega_2} \int_{\Omega_1} \alpha \, \d\mu \, \d\nu.
	\end{equation}
	Applying the above procedure to \eqref{eq:betaeqnew}, this time multiplying with $\beta$ and interchanging the order of integration, yields
	\begin{equation}\label{eq:betaeqmult}
		\int_{\Omega_2} \int_{\Omega_1} \varepsilon^{-1} (\alpha \oplus \beta - c)_+ \, \beta \, \d\mu \, \d\nu
		+ \gamma_2 \| \beta \|^2_{L^2(\nu)}
		= \int_{\Omega_1} \int_{\Omega_2} \beta \, \d\nu \, \d\mu.
	\end{equation}
	Note that $\mu(\Omega_1) = \nu(\Omega_2) = 1$ was used. 
	Now, adding \eqref{eq:alphaeqmult} and \eqref{eq:betaeqmult} leads to
	\begin{equation*}
		\int_{\Omega} (\alpha \oplus \beta) \, \d\omega
		= \gamma_1 \| \alpha \|^2_{L^2(\mu)} + \gamma_2 \| \beta \|^2_{L^2(\nu)}
		+ \int_{\Omega} \veps^{-1} (\alpha \oplus \beta - c)_+ \, (\alpha \oplus \beta) \, \d\omega,
	\end{equation*}
	which shows the non-negativity of the left hand side, 
	since $\omega \geq 0$ and 
	\begin{equation*}
		(\alpha \oplus \beta - c)_+ \, (\alpha \oplus \beta) = 
		\begin{cases}
			(\alpha \oplus \beta - c)(\alpha \oplus \beta), &\text{ if } (\alpha \oplus \beta) \geq c, \\
			0, &\text{ if } (\alpha \oplus \beta) < c,
		\end{cases}
	\end{equation*}
	which is non-negative as $c \geq 0$ by assumption. Therefore, we obtain
	\begin{equation*}
		0 \leq \int_\Omega (\alpha \oplus \beta) \, \d\omega
		= \int_\Omega \big[ (\alpha \oplus \beta - c)_+ - (\alpha \oplus \beta - c)_- + c \big] \, \d\omega,
	\end{equation*}
	where $(\alpha \oplus \beta - c)_- := - \min \{ 0, \alpha \oplus \beta - c \} \geq 0$. 
	This in turn implies
	\begin{equation}\label{eq:estminpart}
		\int_\Omega (\alpha \oplus \beta - c)_- \, \d\omega
		\leq \int_\Omega \big( (\alpha \oplus \beta - c)_+ + c \big) \, \d\omega.
	\end{equation}
	Together with \eqref{eq:pialphabeta}, we thus arrive at
	\begin{equation*}
	\begin{aligned}
		\| \alpha \oplus \beta \|_{L^1(\omega)}
		& = \int_\Omega | (\alpha \oplus \beta - c)_+ + c - (\alpha \oplus \beta - c)_- | \, \d\omega \\
		& \leq \int_\Omega \big( (\alpha \oplus \beta - c)_+ + c \big) \, \d\omega
		+ \int_\Omega (\alpha \oplus \beta - c)_- \, \d\omega \\
		& \leq 2 \int_\Omega \big( (\alpha \oplus \beta - c)_+ + c \big) \, \d\omega 
		= 2 \, (\|c\|_{L^1(\omega)} + \veps \| \bar\pi^{\veps,\gamma}_\omega \|_{L^1(\omega)}).
	\end{aligned}
	\end{equation*}
	Therefore, Lemma~\ref{lem:pibound} finally gives the claim.
\end{proof}

We are now in the position to state the improved estimate for the bracket on the right hand side of \eqref{eq:kantcosts}.

\begin{lemma}\label{lem:penaltyerrnew}
	Let $\veps,\gamma_1,\gamma_2 \in (0,1]^3$ be given.
	Then there exists a constant $C > 0$, independent of $\gamma_1,\gamma_2$ and $\veps$, such that
	\begin{equation}\label{eq:penaltyerrnew}
    		\| P_1 \bar\pi^{\veps,\gamma}_\omega - \mathbf{1} \|_{L^1(\mu)} 
    		+ \| P_2 \bar\pi^{\veps,\gamma}_\omega - \mathbf{1} \|_{L^1(\nu)} \leq C (\gamma_1 + \gamma_2).
	\end{equation}
\end{lemma}

\begin{proof}
By inserting \eqref{eq:pialphabeta} in \eqref{eq:alphaeqnew}, resolving 
the arising equation for $\gamma_1 \alpha$, taking the absolute value, and integrating with respect to $\mu$, 
it follows from the definition of $P_1$ in \eqref{eq:defP} that
\begin{equation}\label{eq:penalpha}
	\| P_1 \bar\pi^{\veps,\gamma}_\omega - \mathbf{1} \|_{L^1(\mu)}
	= \gamma_1 \| \alpha \|_{L^1(\mu)}.
\end{equation}
Analogous argumentation with \eqref{eq:betaeqnew} instead of \eqref{eq:alphaeqnew} yields
\begin{equation}\label{eq:penbeta}
	\| P_2 \bar\pi^{\veps,\gamma}_\omega - \mathbf{1} \|_{L^1(\nu)}
	= \gamma_2 \| \beta \|_{L^1(\nu)}.
\end{equation}
Thanks to \eqref{eq:penalpha} and \eqref{eq:penbeta}, it is sufficient to bound the $L^1$-norms of 
$\alpha$ and $\beta$ by constants independent of $\varepsilon$, $\gamma_1$, and $\gamma_2$, 
which is done next inspired by arguments from \cite{HM25} .

By using $\mu(\Omega_1) = \nu(\Omega_2) = 1$, the dual representation of the $L^1$-norm implies
\begin{equation*}
\begin{aligned} 
	\| \alpha \oplus \beta \|_{L^1(\omega)}
	& = \sup_{\substack{\phi \in L^\infty(\omega) \\ |\phi| \leq 1 \, \omega \text{-a.e.\ in } \Omega }}
	\int_{\Omega_1} \int_{\Omega_2} \phi(x_1,x_2) \big( \alpha(x_1) + \beta(x_2) \big) \, \d\nu(x_2) \, \d\mu(x_1) \\
	& \geq \sup_{\substack{\phi_1 \in L^\infty(\mu) \\ |\phi_1| \leq 1 \, \mu \text{-a.e.\ in } \Omega_1 }}
	\int_{\Omega_1} \int_{\Omega_2} \phi_1(x_1) \big( \alpha(x_1) + \beta(x_2) \big) \, \d\nu(x_2) \, \d\mu(x_1) \\
	& = \sup_{\substack{\phi_1 \in L^\infty(\mu) \\ |\phi_1| \leq 1 \, \mu \text{-a.e.\ in } \Omega_1 }}
   	\Big[ \int_{\Omega_1} \phi_1(x_1) \, \alpha(x_1) \, \d\mu(x_1) 
        	+ \bar\beta \int_{\Omega_1} \phi_1(x_1) \, \d\mu(x_1) \Big], 
\end{aligned}
\end{equation*}
where $\bar\beta$ is the mean value $\beta$ with respect to $\nu$, i.e., 
$\bar\beta := \int_{\Omega_2} \beta \, \d\nu$.
Now, since $\mu(\Omega_1) = 1$, it holds 
for all $\phi_1 \in L^\infty(\mu)$ with $|\phi_1| \leq 1 \, \mu \text{-a.e.\ in } \Omega_1$ that
\begin{equation*}
\begin{aligned}
	& \bar\beta \int_{\Omega_1} \phi_1(x_1) \, \d\mu(x_1) 
	\geq &
	\begin{cases}
		- \abs{\bar\beta}, &\text{if } \bar\beta \neq 0 \\
		0, &\text{if } \bar\beta = 0 
	\end{cases}.
\end{aligned}
\end{equation*}
Inserting this in the above estimate for $\| \alpha \oplus \beta \|_{L^1(\omega)}$ 
yields
\begin{equation}\label{eq:alphaoplusbeta1}
\begin{aligned}
	\| \alpha \oplus \beta \|_{L^1(\omega)} 
	&\geq 
	\begin{cases}
		\displaystyle{\sup_{\substack{\phi_1 \in L^\infty(\mu) \\ |\phi_1| \leq 1 \, \mu \text{-a.e.\ in } \Omega_1 }}}
		\left[ \int_{\Omega_1} \phi_1 \, \alpha \, \d\mu - \abs{\bar\beta }\right], 
		&\text{if } \bar\beta \neq 0 \\
		\displaystyle{\sup_{\substack{\phi_1 \in L^\infty(\mu) \\ |\phi_1| \leq 1 \, \mu \text{-a.e.\ in } \Omega_1 }}}
		\left[ \int_{\Omega_1} \phi_1 \, \alpha \, \d\mu \right], 
		&\text{if } \bar\beta = 0
	\end{cases} \\
	&= 
	\begin{cases}
		\| \alpha \|_{L^1(\mu)} - \abs{\bar\beta}, 
		&\text{if } \bar\beta \neq 0\\
		\| \alpha \|_{L^1(\mu)},
		&\text{if } \bar\beta = 0
	\end{cases}.
\end{aligned}
\end{equation}
Completely analogously, just by interchanging the roles of $\alpha$ and $\beta$, one obtains
\begin{equation}\label{eq:alphaoplusbeta2}
	\| \alpha \oplus \beta \|_{L^1(\omega)} 
	\geq
	\begin{cases}
		\| \beta \|_{L^1(\nu)} - \abs{\bar\alpha},
		&\text{if } \bar\alpha \neq 0 \\
		\| \beta \|_{L^1(\nu)},
		&\text{if } \bar\alpha = 0 
	\end{cases}.
\end{equation}
where $\bar\alpha$ is the mean value of $\alpha$ w.r.t.\ $\mu$, i.e., $\bar\alpha := \int_{\Omega_1} \alpha \, \d\mu$.
Now, inserting \eqref{eq:defalphabetanew} into the definitions of the mean values $\bar\alpha$ resp.\ $\bar\beta$ yields
\begin{equation*}
\begin{aligned}
	\bar\alpha = \gamma_1^{-1} \left( \mathbf{1} - \int_\Omega \bar\pi^{\varepsilon,\gamma}_\omega \, \d\omega \right), \quad
	\bar\beta = \gamma_2^{-1} \left( \mathbf{1} - \int_\Omega \bar\pi^{\varepsilon,\gamma}_\omega \, \d\omega \right),
\end{aligned}
\end{equation*}
which shows that $\text{sgn}(\bar\alpha) = \text{sgn}(\bar\beta)$ due to $\gamma_1,\gamma_2 > 0$. 
Therefore, adding \eqref{eq:alphaoplusbeta1} and \eqref{eq:alphaoplusbeta2} yields
\begin{equation*}
\begin{aligned}
	2 \, \| \alpha \oplus \beta \|_{L^1(\omega)}
	& \geq 
	\begin{cases}
		\| \alpha \|_{L^1(\mu)} + \| \beta \|_{L^1(\nu)} - (\abs{\bar\alpha} + \abs{\bar\beta}),
		&\text{if } \bar\alpha, \bar\beta \neq 0 \\
		\| \alpha \|_{L^1(\mu)} + \| \beta \|_{L^1(\nu)},
		&\text{if } \bar\alpha, \bar\beta = 0
	\end{cases} \\
	& \geq
	\begin{cases}
		\| \alpha \|_{L^1(\mu)} + \| \beta \|_{L^1(\nu)} - \| \alpha \oplus \beta \|_{L^1(\omega)},
		&\text{if } \bar\alpha, \bar\beta \neq 0 \\
		\| \alpha \|_{L^1(\mu)} + \| \beta \|_{L^1(\nu)},
		&\text{if } \bar\alpha, \bar\beta = 0
	\end{cases},
\end{aligned}
\end{equation*}
where we used that $\mu(\Omega_1) = \nu(\Omega_2) = 1$ implies that
\begin{equation*}
\begin{aligned}
    - (\abs{\bar\alpha} + \abs{\bar\beta})
    &= - \abs{\bar\alpha + \bar\beta}
    = - \left| \int_{\Omega_1} \int_{\Omega_2} \big[ (\alpha(x_1) + \beta(x_2)\big] \d\nu(x_2)\d\mu(x_1) \right| \\
    &\geq - \int_{\Omega_1} \int_{\Omega_2} \big| (\alpha(x_1) + \beta(x_2)\big| \d\nu(x_2)\d\mu(x_1)
    = - \| \alpha \oplus \beta \|_{L^1(\omega)}.
\end{aligned}
\end{equation*}
This, in turn, leads to an upper bound for $\| \alpha \|_{L^1(\mu)}$ and $\| \beta \|_{L^1(\nu)}$, specifically
\begin{equation*}
	\| \alpha \|_{L^1(\mu)} + \| \beta \|_{L^1(\nu)} \leq 3 \| \alpha \oplus \beta \|_{L^1(\omega)}.
\end{equation*}
Therefore, Lemma \ref{lem:estsumalphabeta} ensures the existence of a constant $C > 0$, 
independent of $\gamma_1, \gamma_2$ and $\veps$, such that
\begin{equation*}
	\| \alpha \|_{L^1(\mu)} + \| \beta \|_{L^1(\nu)} \leq C.
\end{equation*}
Finally, inserting this into \eqref{eq:penalpha} and \eqref{eq:penbeta} shows the claim.
\end{proof}

Now, we have everything at hand to show the desired convergence rate for the optimal transportation costs:

\begin{theorem}\label{thm:rate}
	Let $\pi^* \in \Pi(\mu,\nu)$ be an optimal solution of \eqref{P} and let $\gamma_1,\gamma_2 \in (0,1]$ be given. 
	Then there is a constant $C>0$ such that, for all $\delta > 0$, there exists an $\varepsilon_\delta \in (0,1]$ so that
	\begin{equation*}
    		\left| \int_\Omega c \, \d\pi^* - \int_\Omega c \, \bar\pi^{\veps,\gamma}_\omega \, \d\omega \right| 
    		\leq C \big( \varepsilon^{\frac{1}{1+s+\delta}} + \gamma_1 + \gamma_2 \big) 
    		\quad \forall \,\varepsilon \in (0, \varepsilon_\delta] , 
	\end{equation*}
	where $s$ is the upper box-counting dimension from \eqref{eq:minupperboxdim}.
\end{theorem}

\begin{proof}
    The claim follows immediately from combing Lemma~\ref{lem:estforreg} with $\rho = \varepsilon^{\frac{1}{1+s+\delta}}$ 
    with Lemmas~\ref{lem:kantcosts} and \ref{lem:penaltyerrnew}.
    Note that, if $\varepsilon_\delta$ is chosen small enough, then 
    $\rho \leq \varepsilon_\delta^{\frac{1}{1+s+\delta}} \leq \rho_\delta$ such that Lemma~\ref{lem:estforreg} is indeed applicable.
\end{proof}

\begin{remark}\label{rem:litrate}
	Let us compare the approximation result from Theorem~\ref{thm:rate} with existing
	results from the literature. As already mentioned in the introduction, 
	there are no references analyzing quadratic regularization in combination with quadratic penalization, 
	but there are well contributions investigating quadratic regularization alone, 
	i.e., $\gamma_1 = \gamma_2 = 0$.
	To simplify the comparison, we focus on the case of marginals absolutely continuous
	w.r.t.\ the Lebesgue measure. As seen in Remark~\ref{rem:badrate}, 
    if both $\mu$ and $\nu$ are absolutely continuous w.r.t.\ to $\lambda^d$, 
    then our construction of the recovery sequence yields an estimate 
    of the form \eqref{eq:badrate} in place of Lemma~\ref{lem:estforreg}. 
    Arguing as in the proof of Theorem~\ref{thm:rate} then leads to the following estimate:
	\begin{equation}\label{eq:badrate2}
		\left| \int_\Omega c \, \d\pi^* - \int_\Omega c \, \bar\pi^{\veps,\gamma}_\omega \, \d\omega \right| 
    		\leq C \big( \varepsilon^{\frac{1}{1+d}} + \gamma_1 + \gamma_2 \big) 
    		\quad \forall \,(\varepsilon, \gamma_1, \gamma_2) \in (0, 1]^3 . 
	\end{equation}
	\begin{enumerate}
		\item The general case involving Lipschitz transportation costs without 
		any additional assumptions on the marginals is considered in 
		\cite{EN23}. From \cite[Theorem~3.3 and Example~3.4]{EN23}, 
		the following one-sided estimate follows:		
		\begin{equation*}
			\int_\Omega c\, \d \bar\pi^\varepsilon - \int_\Omega c \, \d \pi^*
			\leq C \, \varepsilon^{\frac{1}{2(\beta_\mu + \beta_\nu) + 1}},
		\end{equation*}
		where $\beta_\mu$ is the inverse of the so-called quantization rate of $\mu$, 
		quantifying the approximation of $\mu$ by discrete measures, and 
		$\beta_\nu$ is defined analogously, see \cite[Section~2.2]{EN23}.
		If $\mu$ and $\nu$ are absolutely continuous w.r.t.\ the Lebesgue measure, then 
		$\beta_\mu = \beta_\nu = d$ such that the above results implies a rate of 
		$1/(4d + 1)$, which is worse than our rate of $1/(d+1)$ in \eqref{eq:badrate2}.   
	
		\item Under the assumptions that
	    \begin{itemize}
    		    \item $c(x,y) = |x - y|^2$, 
    	    		\item $\Omega_1$ and $\Omega_2$ are convex and compact,
        		\item $\mu$ and $\nu$ are absolutely continuous w.r.t.\ $\lambda^d$ with 
        		essentially bounded densities, 
    		\end{itemize}     
		the convergence rate is substantially improved in \cite{EN23}. 
		In \cite[Corollary~3.14 and Proposition~4.4]{EN23},  the authors 
		provide a convergence rate of $2/(d + 2)$, which is superior to our rate. 
		Moreover, in \cite{GMGSM24}, it is shown that this rate is sharp. 
		To be more precise, the authors provide an exact asymptotics 
		for the error in the optimal transportation costs for 
		the quadratic regularization only. 
	    Under the additional assumptions that
    		\begin{itemize}
	        \item $c(x,y) = |x - y|^2$, 
    		    \item $\Omega_1$ and $\Omega_2$ have nonempty interiors that satisfy a cone condition,
        		\item $\mu$ and $\nu$ are absolutely continuous w.r.t.\ $\lambda^d$ with H\"older continuous densities 
        		that are uniformly bounded away from zero,
        		\item the Brenier potential inducing the optimal transport map, cf.\ \cite[Section~1.3]{San15}, is twice continuously differentiable 
        		with H\"older continuous Hessian, that is uniformly positively definite, 
    		\end{itemize}     
		they prove that the asymptotic (i.e., for $\varepsilon \searrow 0$) rate of 
		convergence of the optimal transport costs indeed equals $2/(d+2)$. 
		In the recent preprint \cite{CPGSN26}, this result is improved by relaxing the above conditions 
		in the sense that the densities of $\mu$ and $\nu$ as well as the second derivative of 
		the Brenier potential only need to be continuous and not H\"older. Moreover, the authors  
		generalize the regularization technique by considering $L^p$-regularizations of the Kantorovich problem, 
		where $p \in (1, \infty)$ need not be equal to 2 as in our case.

		To summarize, the results complement each other: While our estimate 
		applies without the additional assumptions, the results in \cite{EN23, GMGSM24, CPGSN26} 
		yields the optimal rate that is superior to ours. 
		Note moreover that, in contrast to \cite{EN23, GMGSM24, CPGSN26},
		our result includes the penalization, 
		which is important from an algorithmic point of view, 
		as we will see below in Section~\ref{sec:ssn}.
	\end{enumerate}
\end{remark}

Under a very restrictive assumption on the solution set of \eqref{P}, one can further improve the 
above convergence rate as follows:

\begin{corollary}\label{cor:fullrate}
	If there exists a solution $\pi^*$ of \eqref{P}, which satisfies $\pi^* \ll \omega$ 
	with a density function $\pi^*_\omega \in L^2(\omega)$, then it 
	holds for every triple $(\veps,\gamma_1,\gamma_2) \in (0,1]^3$ that
	\begin{equation*}
		\left| \int_\Omega c \, \d\pi^* - \int_\Omega c \, \bar\pi^{\veps,\gamma}_\omega \, \d\omega \right| 
		\leq C(\veps + \gamma_1 + \gamma_2)
	\end{equation*}
	with a constant $C > 0$ independent of $\veps,\gamma_1$ and $\gamma_2$.
\end{corollary}

\begin{proof}
    The proof follows the lines of the proof of Theorem~\ref{thm:rate} with the only difference 
    that we can simply use $\pi^*$ instead of $\pi^*_\rho$ as recovery sequence, 
    since the latter is feasible for \eqref{P_epsilon_gamma} by assumption. In this way, one obtains
    \begin{equation*}
        \int_\Omega c \, \bar\pi^{\veps,\gamma}_\omega \, \d\omega 
        \leq \int_\Omega c \, \d\pi^* + \frac{\varepsilon}{2}\, \|\pi^*_\omega\|_{L^2(\omega)}^2
    \end{equation*}
    instead of the estimate in Lemma~\ref{lem:estforreg}. 
    Together with Lemmas~\ref{lem:kantcosts} and \ref{lem:penaltyerrnew}, 
    this again gives the assertion.
\end{proof}

\begin{example}\label{ex:finmarg}
    The restrictive assumption in Corollary~\ref{cor:fullrate} is for instance fulfilled 
    in the finite dimensional case, where $\mu$ and $\nu$ are given as finite sum of Diracs, i.e., 
    \begin{equation*}
        \mu = \sum_{i=1}^n \mu_i \delta_{x_i}, \quad 
        \nu = \sum_{j=1}^m \nu_j \delta_{y_j}.
    \end{equation*}
    with $\mu_1, \ldots, \mu_n > 0$, $\sum_{i=1}^n\mu_i = 1$ and $x_1, \ldots, x_n \in \Omega_1$ 
    and analogously for $\nu_1, \ldots, \nu_m$ and $y_1, \ldots, y_m \in \Omega_2$. 
    Since every feasible transport plan $\pi \in \Pi(\mu, \nu)$ satisfies
    \begin{equation*}
        \supp(\pi) \subset \supp(\mu) \times \supp(\nu) = \bigcup_{i=1}^n \bigcup_{j=1}^m (x_i, y_j),
    \end{equation*}
    we observe that every solution of \eqref{P} is a finite sum of Diracs in $(x_i, y_j)$, $i=1, \ldots, n$, 
    $j = 1, \ldots, m$, and therefore, it is absolutely continuous w.r.t.\ $\omega = \mu \otimes \nu$ 
    with a density in $L^\infty(\omega)$.
\end{example}

\section{Sensitivity Analysis and Extrapolation}\label{sec:rabl}

Throughout this section, let $(\varepsilon, \gamma_1, \gamma_2) \in \R^3_+$ be fixed but arbitrary. 
In order to ease notation, we abbreviate $p := (\varepsilon, \gamma_1, \gamma_2)$ for the rest of this section.
By Lemma~\ref{lem:regsolution}, we know that there exists a unique solution 
$\bar\pi_p := \bar\pi_{\omega}^{\varepsilon, \gamma}$
of \eqref{P_epsilon_gamma}, which is also the unique solution of the variational inequality \eqref{eq:VI} by 
Lemma~\ref{lem:VI}.
We denote the associated solution operator mapping 
$p$ to the unique solution of \eqref{P_epsilon_gamma}
and \eqref{eq:VI}, respectively, by 
\begin{equation*}
    S: \R^3_+ \ni p \mapsto \bar\pi_p  \in L^2(\omega).
\end{equation*}
    
\begin{lemma}\label{lem:VILip}
    The mapping $S$ is locally Lipschitz continuous in $p$.
\end{lemma}

\begin{proof}
    The arguments are standard, but, for convenience of the reader, we recall the proof.
    Let $R>0$ be such that $\overline{B(p;R)} \subset \R^3_+$ and let 
    $p_1 = (\varepsilon_1, \gamma_{1,1}, \gamma_{1,2}) \in B(p;R)$ and 
    $p_2 = (\varepsilon_2, \gamma_{2,1}, \gamma_{2,2}) \in B(p;R)$
    be arbitrary.
    Let us denote $\pi_1 := S(p_1)$ and $\pi_2 = S(p_2)$. By testing the variational inequality 
    for $\pi_1$ with $\pi_2$ and vice versa and adding the arising equations one obtains
    \begin{equation}\label{eq:VIdiff}
    \begin{aligned}
        \varepsilon_1 \, \|\pi_1 - \pi_2\|_{L^2(\omega)}^2
        \leq 
        \begin{aligned}[t]
            \Big((\varepsilon_2 - \varepsilon_1) \pi_2
            + (\gamma_{2,1}^{-1} - \gamma_{1,1}^{-1}) P_1^*(P_1 \pi_2 - \mathbf{1}) \; & \\[-1ex]
            + (\gamma_{2,2}^{-1} - \gamma_{1,2}^{-1}) P_2^*(P_2 \pi_2 - \mathbf{1}) , \pi_1 - \pi_2 & \Big)_{L^2(\omega)},
        \end{aligned}
    \end{aligned}
    \end{equation}
    where we dropped $\gamma_{1,1}^{-1} \|P_1(\pi_1-\pi_2)\|_{L^2(\mu)}^2$ and 
    ${\gamma_{1,2}^{-1} \|P_2(\pi_1-\pi_2)\|_{L^2(\nu)}^2}$ on the left hand side since these are nonnegative.
    From testing the variational inequality for $\pi_2$ with $0$, we deduce
    \begin{multline}\label{eq:pi2bound}
        \varepsilon_2 \, \|\pi_2\|_{L^2(\omega)}^2 
        + \gamma_{2,1}^{-1} \|P_1 \pi_2\|_{L^2(\mu)}^2
        + \gamma_{2,2}^{-1} \|P_2 \pi_2\|_{L^2(\nu)}^2 \\
        \leq (\gamma_{2,1}^{-1} P_1^* \mathbf{1} + \gamma_{2,2}^{-1} P_2^* \mathbf{1} - c, \pi_2)_{L^2(\omega)} .
    \end{multline}
    Since $\overline{B(p;R)} \subset \R^3_+$, there exists $\rho > 0$ such that 
    $\min\{\tilde\varepsilon, \tilde\gamma_1, \tilde\gamma_2\} \geq \rho$ 
    for all $\tilde p = (\tilde\varepsilon, \tilde\gamma_1, \tilde\gamma_2) \in B(p;R)$. 
    Thus, we conclude from \eqref{eq:pi2bound} that 
    \begin{equation*}
        \| \pi_2 \|_{L^2(\omega)} \leq \rho^{-1}\Big( \rho^{-1}
        \big( \|P_1^* \mathbf{1}\|_{L^2(\omega)} +  \|P_2^* \mathbf{1}\|_{L^2(\omega)} \big)
        + \|c\|_{L^2(\omega)} \Big) =: C(p,R) < \infty 
    \end{equation*}
    where $C(p,R)$ is a constant depending only on the data and $p$ and $R$. 
    Together with this estimate, \eqref{eq:VIdiff} implies for all $p_1, p_2 \in B(p;R)$ that
    \begin{equation*}
    \begin{aligned}
        \| \pi_1 - \pi_2 \|_{L^2(\omega)} 
        & \leq \rho^{-1} C(p,R)\, |\varepsilon_1 - \varepsilon_2| \\
        & \quad + \rho^{-3} |\gamma_{1,1} - \gamma_{2,1}| \big( \|P_1^* P_1\|_{L(L^2(\omega))} C(p,R) 
        + \|P_1^* \mathbf{1}\|_{L^2(\omega)} \big) \\
        & \quad + \rho^{-3} |\gamma_{1,2} - \gamma_{2,2}| \big( \|P_2^* P_2\|_{L(L^2(\omega))} C(p,R) 
        + \|P_2^* \mathbf{1}\|_{L^2(\omega)} \big) ,
    \end{aligned}
    \end{equation*}
    which is the desired local Lipschitz continuity.
\end{proof}

\begin{lemma}\label{lem:VIhadamard}
    Let $p = (\varepsilon, \gamma_1, \gamma_2) \in \R^3_+$ 
    and $h = (h_\varepsilon, h_{\gamma_1}, h_{\gamma_2}) \in \R^3$ be given.        
    Define $g_p \in L^2(\omega)$ and $c_{p,h} \in L^2(\omega)$ by 
    \begin{align}
        g_p & := c + \varepsilon\,\bar\pi_p
        + \gamma_1^{-1} P_1^*(P_1 \bar\pi_p - \mathbf{1}) 
        + \gamma_2^{-1} P_2^*(P_2 \bar\pi_p - \mathbf{1}) , \label{eq:defgp} \\
        c_{p,h} & := h_\varepsilon\,  \bar\pi_p
        - h_{\gamma_1} \,\gamma_1^{-2} P_1^*(P_1 \bar\pi_p - \mathbf{1}) 
        - h_{\gamma_2}\, \gamma_2^{-2} P_2^*(P_2 \bar\pi_p - \mathbf{1}), \label{eq:defcph}
    \end{align} 
    where $\bar\pi_p := S(p)$.
    The solution operator $S$ is Hadamard-differentiable in $p$ 
    and the directional derivative at $p$ in direction $h$,
    denoted by $\delta := S'(p ; h) \in L^2(\omega)$, is given by the unique solution of 
    the following variational inequality of the first kind:
    \begin{equation}\label{eq:VIderiv}
    \begin{aligned}
         & \delta \in \KK_p, \\
         & 
         \big(c_{p,h} +  \varepsilon\,\delta + \gamma_1^{-1} P_1^*P_1 \delta 
         + \gamma_2^{-1} P_2^*P_2 \delta ,
         \pi - \delta \big)_{L^2(\omega)} \geq 0
         \quad \forall\,\pi \in \KK_p ,
    \end{aligned}
    \end{equation}
    where $\KK_p$ is the critical cone defined by
    \begin{equation*}
        \KK_p := 
        \overline{\cone(L^2(\omega)_+ - \bar\pi_p )}  \cap g_p^\perp. 
    \end{equation*}
\end{lemma}

\begin{proof}
    The assertion follows from \cite[Theorem~4.1]{CW20}, which deals with elliptic variational inequalities of the form 
    \begin{equation}\label{eq:VIcw}
        (A(p,\bar x) , x - \bar x)_H + j(x) - j(\bar x) \geq 0 \quad \forall\, x\in H.
    \end{equation}
    Herein, $H$ is a Hilbert space and $A: P \times H \to H$ is a mapping on a normed vector
    space $P$.
    Moreover, $j: H \to (-\infty, \infty]$ is a proper functional. 
    It is assumed that,  in a ball $B_P(p; R)$ around a given point $p \in P$, the variational inequality 
    in \eqref{eq:VIcw} admits a unique solution so that the associated solution operator 
    $S: B_P(p; R) \to H$ is well defined. The theorem establishes conditions which guarantee that 
    $S$ is Hadamard differentiable in $p$. These conditions read as follows:
    \begin{itemize}
        \item The mapping $A$ is strongly monotone in $x$, i.e., there is a constant $c > 0$ such that 
        \begin{equation}\label{eq:Amono}
            (A(p, x_1) - A(p, x_2), x_1 - x_2)_H \geq c\, \|x_1 - x_2\|_H^2 \quad \forall\, x_1, x_2 \in H.
        \end{equation}
        
        \item $A$ is locally Lipschitz in $p$ in the following sense: There is a constant $L > 0$ such that 
        \begin{equation}\label{eq:Alip}
            \| A(q, x) - A(p, x)\|_H \leq L \, \|q - p\|_P \quad \forall\, x\in H, \; q \in B_P(p; R).
        \end{equation}

        \item $A$ is Fr\'echet-differentiable at $(p, \bar x)$ with $\bar x := S(p)$.
        
        \item The functional $j$ is strongly twice epi-differentiable at $\bar x$ for $- A(p, \bar x)$. 
        For the precise definition of second-order epi-differentiability, we refer to \cite[Definition~2.10]{CW20}.
    \end{itemize}
    Note that, in \cite{CW20}, it is additionally required that $\partial_p A(p, \bar x)$ is surjective, but 
    an inspection of the proof of \cite[Theorem~4.1]{CW20} shows that this assumption is only needed to 
    prove that Hadamard differentiability of $S$ implies second-order epi-differentiability of $j$.
    This direction is however not needed to prove the result of Lemma~\ref{lem:VIhadamard}.
    Instead, we only need the reverse direction, i.e., 
    that second-order epi-differentiability of $j$ implies Hadamard differentiability of $S$, 
    and for this, the surjectivity of $\partial_p A(p, \bar x)$ is not necessary.
    
    To summarize, if the above conditions are fulfilled, then \cite[Theorem~4.1]{CW20}
    implies that  the solution operator $S$ is 
    Hadamard differentiable and its directional derivative at $p$ in direction $h$ is given by the solution of the following 
    variational inequality
    \begin{equation}\label{eq:VIderivabstract}
        \delta \in H, \quad 
        (\partial_p A(p,x)h + \partial_x A(p,x) \delta, z - \delta)_H 
        + Q_j(z) -  Q_j(\delta) \geq 0 \quad \forall\, z\in H,
    \end{equation}
    where $Q_j$ denotes the weak-$\ast$ second subderivative of $j$ at $\bar x$ for $- A(p, \bar x)$, 
    see \cite[Definition~2.5]{CW20} for a precise definition of this differentiation concept.
    
    Let us verify the above conditions for our particular instance.
    In our setting, $H$, $P$, $A$, and $j$ are given by 
    \begin{equation*}
    \begin{gathered}
        H = L^2(\omega), \quad P = \R^3, \quad j(\pi) = I_{L^2(\omega)_+}(\pi), \\
        A(p , \pi) =  c + \varepsilon\, \pi + \gamma_1^{-1} P_1^*(P_1 \pi - \mathbf{1}) 
        + \gamma_2^{-1} P_2^*(P_2 \pi - \mathbf{1}) ,
    \end{gathered}
    \end{equation*}
    where $I_{L^2(\omega)_+}$ denotes the indicator functional of $L^2(\omega)_+$.
    While one immediately sees that \eqref{eq:Amono} is satisfied with $c = \varepsilon$, 
    the condition in \eqref{eq:Alip} is not satisfied in our case. 
    A close inspection of the proof of \cite[Theorem~4.1]{CW20} however shows that, 
    for the direction in question, this condition is only used to prove the local Lipschitz continuity of $S$ at $p$.
    In our case however, this has already been shown in Lemma~\ref{lem:VILip}.
    Furthermore, $A$ is clearly Fr\'echet-differentiable at every point $(p, \pi)  \in \R^3_+ \times L^2(\omega)$.
    It remains to verify the conditions on $j = I_{L^2(\omega)_+}$. 
    According to \cite[Corollary~3.3]{CW20}, an indicator functional is strongly twice epi-differentiable provided 
    that the underlying set is polyhedric, cf.\ also \cite[Example~2.10]{Do92} and \cite[Theorem~2.1]{Lev99}. 
    The set $L^2(\omega)_+$ is indeed polyhedric, as for instance shown in \cite[Example~4.21]{Wac19}. 
    Moreover, according to \cite[Corollary~3.3]{CW20},
    the weak-$\ast$ second subderivative of $j$ at $\bar x$ for $- A(p, \bar x)$ is given by 
    the indicator functional of $\KK_p$ such that the variational inequality in \eqref{eq:VIderivabstract} 
    becomes the one in \eqref{eq:VIderiv}. The latter is uniquely solvable due to the coercivity of the 
    associated quadratic form.
\end{proof}

\begin{remark}\label{rem:cph}
    In view of Lemma~\ref{lem:VI}, the multipliers $\alpha_p$ and $\beta_p$ associated with $\bar\pi_p$ fulfill
    \begin{equation*}
        \gamma_1\, \alpha_p = \boldsymbol{1} - \int_\Omega \bar\pi_p \, \d \nu = \boldsymbol{1} - P_1 \bar\pi_p
        \quad \text{and} \quad 
        \gamma_2\, \beta_p = \boldsymbol{1} - \int_\Omega \bar\pi_p \, \d \mu = \boldsymbol{1} - P_2 \bar\pi_p .
    \end{equation*}     
    Inserted in \eqref{eq:defgp} and \eqref{eq:defcph}, this yields that     
    \begin{equation}
        g_p = c + \varepsilon\, \bar\pi_p - (\alpha_p \oplus \beta_p), \quad
        c_{p, h} = h_\varepsilon\, \bar\pi_p
        + \frac{h_{\gamma_1}}{\gamma_1}\, \alpha_p
        \oplus \frac{h_{\gamma_2}}{\gamma_2}\, \beta_p. 
    \end{equation}
\end{remark}

As an immediate consequence of the chain rule for Haramard differentiable functions, we obtain that the 
regularized transportation cost, i.e., the first part of the objective of \eqref{P_epsilon_gamma}, is 
Hadamard differentiable w.r.t.\ to the regularization parameters as well. 
Since locally Lipschitz continuous and directionally differentiable functions in finite dimensional 
spaces are Bouligand differentiable, see, e.g., \cite[Theorem 3.1.2]{Scho12}, we obtain 
that the regularized objective is even Bouligand differentiable. We collect these findings in the following

\begin{theorem}\label{thm:extrapolation}
    The mapping 
    \begin{equation*}
        K: \R^3_+ \ni p \mapsto \int_\Omega c\, S(p) \,\d\omega  \in \R
    \end{equation*}
    is Bouligand-differentiable in every $p\in \R^3_+$ and, for all $h\in \R^3$ such that $p + h \in \R^3_+$, there holds
    \begin{equation}\label{eq:taylorext}
        K(p + h) = K(p) + K'(p;h) + \mathpzc{o}(|h|)
    \end{equation}
    with $K'(p;h) = \int_\Omega c \,\delta\,\d \omega$, where $\delta$ solves \eqref{eq:VIderiv}.
\end{theorem}

\begin{lemma}\label{lem:critcone}
    Let $p\in \R^3_+$ be given, set $\bar\pi_p = S(p)$, 
    and define $g_p$ as in \eqref{eq:defgp}. Then there holds that 
    \begin{equation}\label{eq:critcone}
    \begin{aligned}
        \KK_p
        = \{ \pi \in L^2(\omega) \colon \;
        & \pi = 0 \;\text{ $\omega$-a.e., where $g_p > 0$},\\
        & \pi \geq 0 \;\text{ $\omega$-a.e., where $g_p = 0$ and $\bar\pi_p = 0$}\}.
    \end{aligned}
    \end{equation}
\end{lemma}

\begin{proof}
    Using the bipolar theorem, one obtains
    \begin{equation}\label{eq:bipolar}
    \begin{aligned}
        \overline{\cone(L^2(\omega)_+ - \bar\pi_p )}
        & = (L^2(\omega)_+ - \bar\pi_p)^{\circ\circ}\\
        & = \{ \pi \in L^2(\omega) \colon \pi \geq 0 \;\text{ $\omega$-a.e., where $\bar\pi_p = 0$}\}.
    \end{aligned}
    \end{equation}
    Thanks to the definition of $g_p$, the variational inequality in \eqref{eq:VI} can be rewritten as
    \begin{equation*}
        \eqref{eq:VI} 
        \quad \Longleftrightarrow \quad 
        \bar\pi_p \in L^2(\omega)_+, \quad (g_p, \pi - \bar\pi_p)_{L^2(\omega)} \geq 0
        \quad \forall\, \pi \in L^2(\omega)_+.
    \end{equation*} 
    By testing this with $\pi + \bar\pi_p \in L^2(\omega)_+$, as well as with $\pi = 0 \in L^2(\omega)_+$ and 
    $\pi = 2\bar\pi_p \in L^2(\omega)_+$, we find
    \begin{equation*}
        (g_p, \bar\pi_p)_{L^2(\omega)} = 0, \quad (g_p, \pi)_{L^2(\omega)} \geq 0 \;\;\forall\, \pi \in L^2(\omega)_+,
    \end{equation*}
    which, thanks to $\bar\pi_p \in L^2(\omega)_+$, in turn implies
    \begin{equation}\label{eq:gpcompl}
        g_p \geq 0 \;\; \text{$\omega$-a.e. in } \Omega
        \quad \text{and} \quad 
        g_p = 0 \;\; \text{$\omega$-a.e., where $\bar\pi_p > 0$.}
    \end{equation}
    Let now $\pi \in \KK_p$ be arbitrary and denote the set on the right hand side of \eqref{eq:critcone} by $M$. 
    To show that $\pi \in M$, first observe that $g_p$ vanishes outside $\{\bar\pi_p = 0 \}$ by \eqref{eq:gpcompl}
    and thus, we obtain
    \begin{equation*}
        0 = (g_p, \pi)_{L^2(\omega)} 
        = \int_{\{\bar\pi_p = 0 \}} g_p\, \pi\, \d\omega
    \end{equation*}
    and thus, since $g_p \geq 0$ and $\pi \geq 0$ $\omega$-a.e.\ in $\{\bar\pi_p = 0 \}$ by 
    \eqref{eq:bipolar}, this implies that $\pi = 0$ $\omega$-a.e., where $g_p > 0$, and consequently $\pi \in M$.
    
    In view of \eqref{eq:bipolar} and \eqref{eq:gpcompl}, the reverse inclusion $M \subset \KK_p$ is obvious.
\end{proof}

\begin{lemma}
    Let $p := (\varepsilon, \gamma_1, \gamma_2) \in \R^3_+$ 
    and $h :=  (h_\varepsilon, h_{\gamma_1}, h_{\gamma_2}) \in \R^3$ be given. 
    Define $g_p$ and $c_{p,h}$ as in \eqref{eq:defgp} and \eqref{eq:defcph}, respectively.
    Then  $\delta = S'(p;h)$, if and only if there exist $\eta \in L^2(\mu)$ and 
    $\zeta \in L^2(\nu)$ such that 
    \begin{align}
        & \delta = 
        \varepsilon^{-1} \chi_{\{g_p = 0\}}  \big( \eta \oplus  \zeta - c_{p,h}
        - \chi_{\{ \bar\pi_p = 0\}} (\eta \oplus  \zeta - c_{p,h})_- \big) 
        \quad \text{$\omega$-a.e.\ in }\Omega, \label{eq:deltaeq}\\
        &
        \begin{aligned}
            \int_{\Omega_2} \chi_{\{g_p = 0\}}  \big( \eta \oplus  \zeta - c_{p,h}
            - \chi_{\{ \bar\pi_p = 0\}} (\eta \oplus  \zeta - c_{p,h})_- \big) \d\nu & \\[-1ex]
            + \, \varepsilon\, \gamma_1 \,\eta  
            & = 0 \quad \text{$\mu$-a.e.\ in }\Omega_1 ,
        \end{aligned} \label{eq:etaeq}\\
        &  
        \begin{aligned}
            \int_{\Omega_1} \chi_{\{g_p = 0\}}  \big( \eta \oplus  \zeta - c_{p,h}
            - \chi_{\{ \bar\pi_p = 0\}} (\eta \oplus  \zeta - c_{p,h})_- \big) \d\mu & \\[-1ex]
            + \, \varepsilon\, \gamma_2 \,\zeta  
            & = 0 \quad \text{$\nu$-a.e.\ in }\Omega_2 .
        \end{aligned}  \label{eq:zetaeq}
    \end{align}
    
    Moreover, for every $\mu\in \MM(\Omega_1)$, $\nu \in \MM(\Omega_2)$, $\mu, \nu \geq 0$, 
    every $c_{p,h} \in L^2(\omega)$, $\omega = \mu \otimes \nu$, and every $g_p \in L^2(\omega)$, 
    there exists a unique solution $(\eta, \zeta) \in L^2(\mu) \times L^2(\nu)$ of the system of equations 
    in \eqref{eq:etaeq}--\eqref{eq:zetaeq}.
\end{lemma}

\begin{proof}
    We argue similarly to the proof of Lemma~\ref{lem:alphabeta} and define    
    \begin{equation}\label{eq:defetazeta}
        \eta = - \gamma_1^{-1} P_1 \delta, \quad 
        \zeta = - \gamma_2^{-1} P_2 \delta
    \end{equation}    
    so that \eqref{eq:VIderiv} is equivalent to 
    \begin{equation*}
        \delta = \proj_{\KK_p} \big(\varepsilon^{-1}(P_1^*\eta +  P_2^*\zeta - c_{p,h})\big),
    \end{equation*}
    where $\proj_{\KK_p}$ is the $L^2(\omega)$-projection onto $\KK_p$.
    In view of Lemma~\ref{lem:critcone}, the latter is given by 
    \begin{equation}\label{eq:projcritcone}
        \proj_{\KK_p}(w)
        =  \chi_{\{g_p = 0\}}  \big( w - \chi_{\{ \bar\pi_p = 0\}} w_- \big) ,
    \end{equation}
    which yields the first claim.

    The second assertion is proven analogously to the proof of Lemma~\ref{lem:browderminty}. 
    Since 
    $\proj_{\KK_p}(w) =  \chi_{\{g_p = 0\}} ( w - \chi_{\{ \bar\pi_p = 0\}} w_- )$ is monotone and Lipschitz continuous, 
    the Browder-Minty-theorem implies that, for every right hand side $(g_1, g_2) \in L^2(\mu) \times  L^2(\nu)$, 
    the equation 
    \begin{equation*}
    \begin{aligned}
        \int_{\Omega_2} \proj_{\KK_p}(\eta \oplus  \zeta - c_{p,h}) \d\nu + \varepsilon\, \gamma_1 \,\eta  
        &= g_1 & & \text{$\mu$-a.e.\ in }\Omega_1 ,\\
        \int_{\Omega_1} \proj_{\KK_p}( \eta \oplus  \zeta - c_{p,h} ) \d\mu + \varepsilon\, \gamma_2 \,\zeta  
        & = g_2 & & \text{$\nu$-a.e.\ in }\Omega_2     
    \end{aligned}
    \end{equation*}
    admits a unique solution in $L^2(\mu) \times L^2(\nu)$, which implies the assertion.
\end{proof}

\section{Algorithms and Numerical Experiments}\label{sec:numerics}

The following numerical experiments will be carried out in a finite-dimensional setting, where the marginals $\mu$ and $\nu$ fulfill the assumptions from Example~\ref{ex:finmarg}. In particular, we identify the discrete measures
\begin{equation}\label{eq:sumofdiracs}
	\mu = \sum_{i=1}^n \mu_i \delta_{x_i}, \quad
    \nu = \sum_{j=1}^m \nu_j \delta_{y_j}
\end{equation}
with their corresponding vectors $\mu = (\mu_i)_{i=1}^n \in \mathbb{R}^n$ and $\nu = (\nu_j)_{j=1}^m \in \mathbb{R}^m$ and use the same symbols for ease of notation. Similarly, we identify the dual variables $\alpha \in L^2(\mu)$ and $\beta \in L^2(\nu)$ from Lemma~\ref{lem:alphabeta} with $\alpha = \big(\alpha(x_i)\big)_{i=1}^n \in \mathbb{R}^n$ and $\beta = (\beta(y_j))_{j=1}^m \in \mathbb{R}^m$. Additionally, the penalization parameters $\gamma_1$ and $\gamma_2$ are set to the same value 
and denoted by $\gamma$ in the following.

\subsection{Semismooth Newton Method}\label{sec:ssn}

Our starting point for the numerical solution of \eqref{P_epsilon_gamma} is the dual system in 
\eqref{eq:alphaeqnew}--\eqref{eq:betaeqnew}, which now reads
\begin{alignat}{3}
    	\veps^{-1} \sum_{j=1}^m \nu_j (\alpha_i + \beta_j - c_{ij})_+ + \gamma \alpha_i &= 1,
	& \quad & i=1,\hdots,n, \label{eq:alphadisc} \\
	\veps^{-1} \sum_{i=1}^n \mu_i (\alpha_i + \beta_j - c_{ij})_+ + \gamma \beta_j &= 1,
	& \quad & j=1,\hdots,m, \label{eq:betadisc}
\end{alignat}
where $c_{ij} := c(x_i, y_j)$, $i = 1, \ldots, n$, $j = 1, \ldots, m$.
The dual approach is favorable compared to a numerical solution of the primal problem \eqref{P_epsilon_gamma}, 
since it is a problem in $\R^n \times \R^m$ instead of $\R^{n\times m}$ and, in this way, avoids the curse of dimensionality. 
We observe that \eqref{eq:alphadisc}--\eqref{eq:betadisc} are the necessary and sufficient optimality conditions 
of the following dual problem:
\begin{equation}\label{eq:DP}
    \left\{\quad
    \begin{aligned}
	    \min_{\substack{\alpha\in \R^n\\ \beta\in \R^m}} \;  \dobj(\alpha,\beta)
	    & := 
	    \frac{1}{2\veps} \sum_{i=1}^n \sum_{j=1}^m \mu_i \nu_j (\alpha_i + \beta_j - c_{ij})_+^2 \\
	    &\qquad  + \frac{\gamma}{2} \Big( \sum_{i=1}^n \mu_i \, \alpha_i^2 + \sum_{j=1}^m \nu_j \, \beta_j^2 \Big) 
	    - \sum_{i=1}^n \mu_i \, \alpha_i - \sum_{j=1}^m \nu_j \, \beta_j.
    \end{aligned}
    \right.
\end{equation}
Indeed, \eqref{eq:DP} is a strongly convex problem and thus 
\begin{equation*}
    \text{\eqref{eq:alphadisc}--\eqref{eq:betadisc}}
    \quad \Longleftrightarrow \quad \nabla \dobj(\alpha, \beta) = 0
\end{equation*}
is a necessary and sufficient optimality condition.
To solve this problem numerically, we apply a globalized semismooth Newton method. For this purpose, 
we need the following result:

\begin{lemma}\label{lem:Hksymmposdef}
	Let $\veps,\gamma > 0$ be given and suppose that $\mu_i, \nu_j > 0$ for all $i=1,\hdots,n$ and $j=1,\hdots,m$.
    Then the mapping $\R^n \times \R^m \ni (\alpha, \beta) \mapsto \nabla \dobj(\alpha, \beta) \in \R^n \times \R^m$ 
    is Newton differentiable. An element of its generalized Jacobian is given by
  	\begin{equation*}  	
  		H(\alpha, \beta) := 
  		\begin{pmatrix}
  			\diag(\mu)(\gamma I_n + \veps^{-1} \diag(\Phi_{\alpha, \beta} \nu)) 
  			& \veps^{-1} \diag(\mu) \Phi_{\alpha, \beta} \diag(\nu)\\
  			\veps^{-1} \diag(\nu) \Phi_{\alpha, \beta}^\top \diag(\mu) 
  			& \diag(\nu)(\gamma I_m + \veps^{-1}\diag(\Phi_{\alpha, \beta}^\top \mu))
  		\end{pmatrix}
  	\end{equation*}
    where $I_n$ and $I_m$ denote the identity matrices of size $n$ and $m$, respectively, and
    \begin{equation}\label{eq:defPhi}
	    (\Phi_{\alpha, \beta})_{ij} =
	    \begin{cases}
		    1, \quad \text{if } \alpha_i + \beta_j - c_{ij} > 0, \\
		    0, \quad \text{else,}
	    \end{cases}
	    \quad i=1,\hdots,n, \quad j=1,\hdots,m.
    \end{equation}
    Moreover, for every $(\alpha, \beta) \in \R^n \times \R^m$, the matrix $H(\alpha, \beta)$
    is symmetric and positive definite with smallest eigenvalue greater or equal 
    \begin{equation}\label{eq:eigenwert}
        \lambda_{\min} := \gamma \min\Big\{ \min_{1 \leq i \leq n} \mu_i, \min_{1 \leq j \leq m} \nu_j\Big\}.
    \end{equation}
\end{lemma}

\begin{proof}
    The Newton differentiability of $\nabla \dobj$ as well as the precise form of the element of the generalized Jacobian
    follow from the Newton differentiability of the 
    $\max$-function along with the chain rule for Newton-differentiable functions, cf., e.g., \cite[Thm 14.4]{CV26}.
    Moreover, the symmetry of $H(\alpha, \beta)$ is immediate to see.
    To show its positive definiteness, let $z := (\xi,\eta)^\top \in \R^{n} \times \R^m$ be arbitrary. Then there holds that
  	\begin{align*}
  		z^\top \, H(\alpha, \beta) \, z 
  		&= \gamma \Big( \sum_{i=1}^n \mu_i \xi_i^2 + \sum_{j=1}^m \nu_j \eta_j^2 \Big)
  		+ \veps^{-1}\sum_{i=1}^n \sum_{j=1}^m \mu_i \nu_j (\Phi_{\alpha, \beta})_{ij} (\xi_i + \eta_j)^2 \\
  		& \geq \lambda_{\min}\, |z|^2 ,
  	\end{align*}
    which completes the proof. 
\end{proof}

\begin{remark}
    The additional assumptions $\mu > 0$ and $\nu > 0$ in Lemma~\ref{lem:Hksymmposdef} are of course not restrictive, because every 
    transport plan that is feasible for \eqref{P} satisfies $\supp(\pi) \subset \supp(\mu) \times \supp(\nu)$ so that 
    one can always restrict the problem to those points, where $\mu_i> 0$ and $\nu_j > 0$ holds true.
\end{remark}

Thanks to Lemma~\ref{lem:Hksymmposdef}, the Newton derivative $H(\alpha, \beta)$ is invertible 
for every $(\alpha, \beta) \in \R^n \times \R^m$ and the norm of its inverse is bounded by 
\begin{equation*}
    \| H(\alpha, \beta)^{-1}\|_{\R^{(n + m) \times (n+m)}} \leq \lambda_{\min}^{-1} 
    \quad \forall\, (\alpha, \beta) \in \R^n \times \R^m.
\end{equation*}
Therefore, the semismooth Newton iteration given by 
\begin{align}
    & H(\alpha^k, \beta^k) d^k = - \nabla \dobj (\alpha^k, \beta^k), \label{eq:newtongl}\\
    & (\alpha^{k+1}, \beta^{k+1})
    = (\alpha^k, \beta^k) + d^k, \quad 
    k = 0, 1, 2, \ldots,
\end{align}
converges locally Q-superlinear to the solution of \eqref{eq:alphadisc}--\eqref{eq:betadisc} 
provided that the initial iterate $(\alpha^0, \beta^0)$ is sufficiently close to the solution, see, e.g., \cite{CNQ00} 
or \cite[Chapter~8]{IK08}.
The method is globalized by means of an Armijo backtracking for the dual objective $\dobj$, i.e., 
we introduce a step size by reducing the initial step size $t_k = 1$ by the factor $1/2$ until the Armijo condition
\begin{equation}\label{eq:armijocond}
	\dobj((\alpha^k,\beta^k)+ t_k \, d^k) \leq 
	\dobj(\alpha^k,\beta^k) + \sigma \, t_k \nabla \dobj(\alpha^k,\beta^k)^\top d^k
\end{equation}
is satisfied with $\sigma = 10^{-4}$. The update then reads 
$(\alpha^{k+1}, \beta^{k+1}) = (\alpha^k, \beta^k) + t_k\, d^k$.
The iteration is terminated once the termination criterion 
\begin{equation}\label{eq:restol}
	\|\nabla \dobj(\alpha^k,\beta^k)\|_\infty < \texttt{tol} := 10^{-7}
\end{equation}
is fulfilled. Note that the $\infty$-norm does not depend on the dimension $(m, n)$ of the problem.

The globalized semismooth Newton method is implemented in Python 3.14.6 on a MacBook Pro (Apple M5 10-Core CPU, 32 GB RAM) running macOS Golden Gate 27.2.1.

\subsection{Numerical Tests}

\subsubsection*{Numerical Verification of the Convergence Rate}

In the setting of Example \ref{ex:finmarg}, in which all numerical experiments are performed, the convergence rate stated
in Corollary~\ref{cor:fullrate} can be confirmed numerically as we will see in the following.
This corollary suggests to choose the same value for $\varepsilon$ and $\gamma$, as both enter the a priori 
estimate with the same order. Therefore, we set $\gamma = \varepsilon$ unless 
stated otherwise. For the rest of the section, we additionally assume $n=m$. 
Both marginals $\mu, \nu \in \mathbb{R}^n$ are generated randomly for three different dimensions $n \in \{50,100,200\}$. 
Due to $\supp(\pi) \subset \supp(\mu) \times \supp(\nu)$ for all feasible transport plans, the 
Kantorovich problem \eqref{P} boils down to a linear program in $\R^{n\times n}$, which can be solved 
by the transport simplex method, if the dimension is not too large.  
For our three values of $n$,
we can therefore compute the optimal transport costs of \eqref{P}, denoted by $K^*$, 
by means of the transport simplex solver provided by the open-source library \texttt{Python Optimal Transport (POT)}. 
For each value of $\veps$, the associated regularized and penalized problem is solved using the semismooth Newton method described in Section~\ref{sec:ssn}. Due to the small problem size, the semismooth Newton equation in \eqref{eq:newtongl} 
can be solved by SciPy’s sparse direct solver \texttt{spsolve}.
Given the final iterate $(\alpha^k, \beta^k)$ satisfying the termination criterion in \eqref{eq:restol},
the associated transport plan is given by
\begin{equation*}
    \pi^k := \sum_{i=1}^n \sum_{j=1}^m \veps^{-1} (\alpha_i^k + \beta_j^k - c_{ij})_+ \, \mu_i\, \nu_j \,\delta_{(x_i, y_j)} ,
\end{equation*}
cf.~\eqref{eq:pialphabeta}, and we compute the associated transportation costs
\begin{equation}\label{eq:Keps}
    K(\varepsilon) := \int_{\Omega} c\,\d\pi^k
    = \sum_{i=1}^n \sum_{j=1}^m c_{ij} \, \veps^{-1} (\alpha_i^k + \beta_j^k - c_{ij})_+ \, \mu_i\, \nu_j 
\end{equation}
as approximation of $K^*$.

In order to verify the convergence rate from Corollary~\ref{cor:fullrate} numerically, we consider a 
sequence of regularization parameters $\{\varepsilon_k\}$ starting from $\veps_0 = 10^{-1}$ 
and generated by $\veps_{k+1} = \frac{\veps_k}{2}$ until a minimum value of $\veps_{\min} = 10^{-8}$ is reached.
We compute the experimental order of convergence $\mathrm{EOC}_k$ by
\begin{equation*}
    \mathrm{EOC}_k := 
	\frac{\log\big(\frac{|K^*- K(\varepsilon_k) |}{|K^* - K(\veps_{k-1})|}\big)}{\log\big(\frac{\veps_k}{\veps_{k-1}}
	\big)} \,.
\end{equation*}
We employ a path-following approach w.r.t.\ the regularization parameter for the computation of $K(\varepsilon)$. 
That is the solution corresponding to $\varepsilon_k$ is used as initial value for the next iteration 
with $\varepsilon_{k+1}$ as regularization parameter. This procedure ultimately allows us to reduce the regularization parameter 
to $\varepsilon_{\min}$.

\begin{figure}[h]
\centering
\begin{minipage}[c]{0.55\textwidth}
	\centering
	\includegraphics[width=\textwidth]{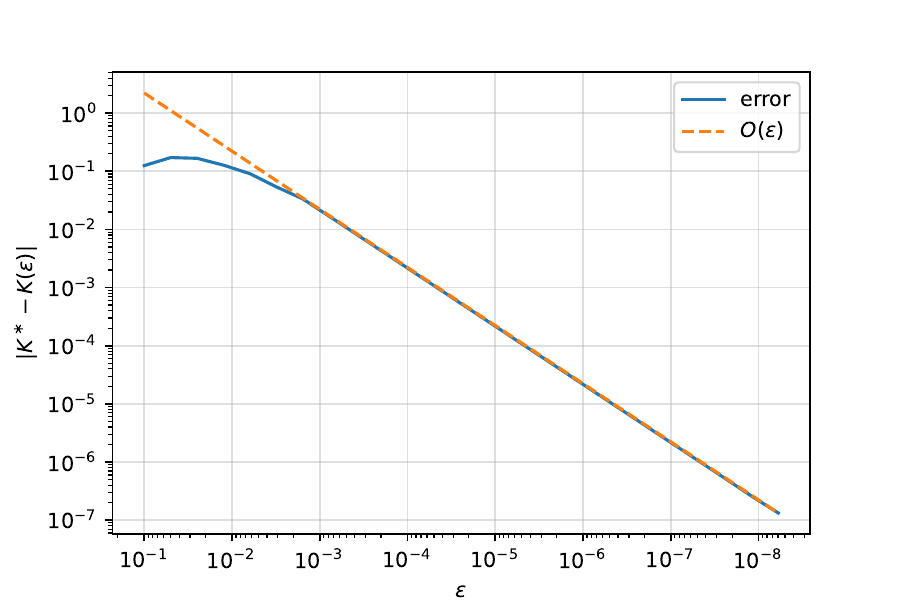}
\end{minipage}
\hfill
\begin{minipage}[c]{0.42\textwidth}
	\centering
	\small
	\begin{tabular}{ccc}
		\toprule
		$\veps$
      	& $|K^\ast - K(\veps)|$
      	& EOC \\
		\midrule
		$1.00\mathrm{e}{-01}$
		& $1.2534\mathrm{e}{-01}$
		& - \\
		
		$6.25\mathrm{e}{-03}$
		& $9.1107\mathrm{e}{-02}$
		& $0.48753$\\
		
		$3.91\mathrm{e}{-04}$
		& $8.4527\mathrm{e}{-03}$
		& $0.99797$\\
		
		$2.44\mathrm{e}{-05}$
		& $5.2828\mathrm{e}{-04}$
		& $1.00006$\\
		
		$1.53\mathrm{e}{-06}$
		& $3.3016\mathrm{e}{-05}$
		& $1.00000$\\
		
		$9.54\mathrm{e}{-08}$
		& $2.0635\mathrm{e}{-06}$
		& $0.99999$\\
		
		$1.19\mathrm{e}{-08}$
		& $2.5798\mathrm{e}{-07}$
		& $0.99847$\\
		\bottomrule
	\end{tabular}
\end{minipage}\\
\begin{minipage}[c]{0.55\textwidth}
	\centering
	\includegraphics[width=\textwidth]{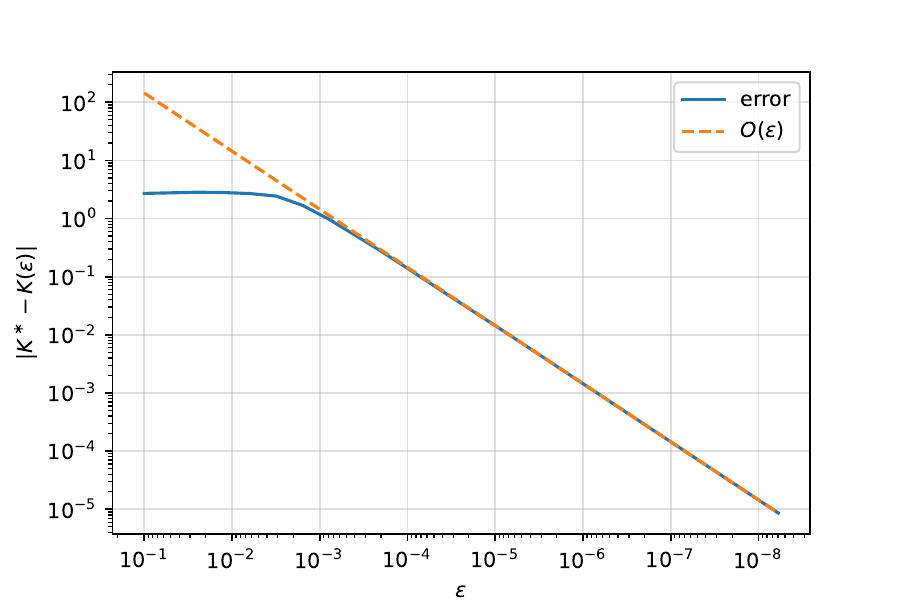}
\end{minipage}
\hfill
\begin{minipage}[c]{0.42\textwidth}
	\centering
	\small
    \begin{tabular}{ccc}
    		\toprule
      	$\veps$
      	& $|K^\ast - K(\veps)|$
      	& EOC \\
      	\midrule
      	$1.00\mathrm{e}{-01}$
      	& $2.7101\mathrm{e}{-00}$
      	& -- \\
      
      	$6.25\mathrm{e}{-03}$
      	& $2.6935\mathrm{e}{-00}$
      	& $0.05842$\\
      
      	$3.91\mathrm{e}{-04}$
      	& $5.1252\mathrm{e}{-01}$
      	& $0.91965$\\
      
      	$2.44\mathrm{e}{-05}$
      	& $3.4530\mathrm{e}{-02}$
      	& $0.98419$\\
      
      	$1.53\mathrm{e}{-06}$
      	& $2.2030\mathrm{e}{-03}$
      	& $1.00000$\\
      
      	$9.54\mathrm{e}{-08}$
      	& $1.3768\mathrm{e}{-04}$
      	& $1.00005$\\
      
      	$1.19\mathrm{e}{-08}$
      	& $1.7220\mathrm{e}{-05}$
      	& $0.99890$\\     
     	\bottomrule
    \end{tabular}
\end{minipage}\\
\begin{minipage}[c]{0.55\textwidth}
	\centering
	\includegraphics[width=\textwidth]{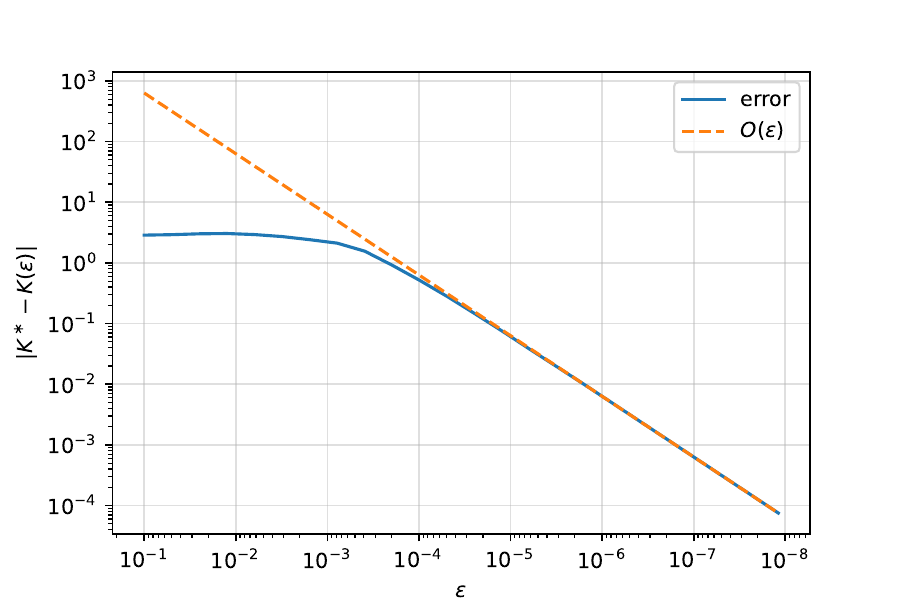}
\end{minipage}
\hfill
\begin{minipage}[c]{0.42\textwidth}
	\centering
	\small
    \begin{tabular}{ccc}
    		\toprule
      	$\veps$
      	& $|K^\ast - K(\veps)|$
      	& EOC \\
      	\midrule
      	$1.00\mathrm{e}{-01}$
		& $2.8712\mathrm{e}{-00}$
		& -- \\
		
		$6.25\mathrm{e}{-03}$
		& $2.9330\mathrm{e}{-00}$
		& $0.05730$\\
		
		$3.91\mathrm{e}{-04}$
		& $1.5607\mathrm{e}{-00}$
		& $0.43999$\\
		
		$2.44\mathrm{e}{-05}$
		& $1.4489\mathrm{e}{-01}$
		& $0.94030$\\
		
		$1.53\mathrm{e}{-06}$
		& $9.6515\mathrm{e}{-03}$
		& $0.97984$\\
		
		$9.54\mathrm{e}{-08}$
		& $6.0323\mathrm{e}{-04}$
		& $1.00000$\\
		
		$1.19\mathrm{e}{-08}$
		& $7.5407\mathrm{e}{-05}$
		& $0.99991$\\
     	\bottomrule
    \end{tabular}
\end{minipage}
\caption{Absolute error $|K^* - K(\veps)|$ for $n=50,100,200$ (top down).}
\label{fig:convrate}
\end{figure}

For readability, the tables in Figure~\ref{fig:convrate} include only every fourth parameter step as well as the last.
As the results in Figure~\ref{fig:convrate} demonstrate, 
the convergence behavior of the error $|K^* - K(\veps)|$ is consistent with the predicted convergence rate from Corollary~\ref{cor:fullrate}. 
In particular the experimental order of convergence approaches $1$ after a few iterations.

Next, we examine the number of Newton iterations required to reach the desired tolerance along the parameter path. 
Recall that, within the path-following procedure, the last solution is used as initial guess for the next iteration.
\begin{figure}[h]
\centering
\begin{minipage}[c]{0.55\textwidth}
	\includegraphics[width=\textwidth]{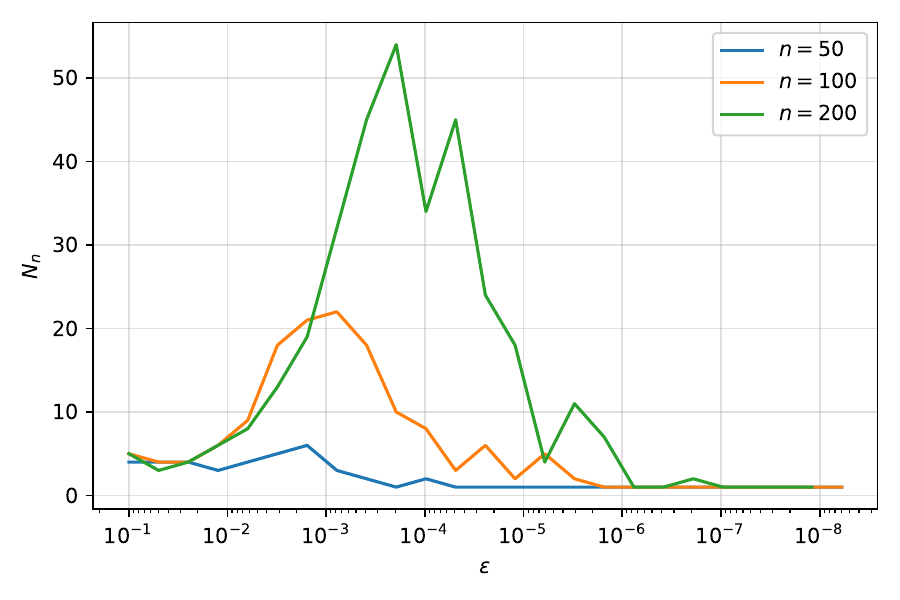}
\end{minipage}
\hfill
\begin{minipage}[c]{0.42\textwidth}
	\centering
	\small
    \begin{tabular}{cccc}
    		\toprule
      	$\veps$
      	& $N_{50}$
      	& $N_{100}$
		& $N_{200}$\\
      	\midrule
      	$1.00\mathrm{e}{-01}$
		& 4
		& 5
		& 5\\
		
		$6.25\mathrm{e}{-03}$
		& 4
		& 9
		& 8\\
		
		$3.91\mathrm{e}{-04}$
		& 2
		& 18
		&45\\
		
		$2.44\mathrm{e}{-05}$
		& 1
		& 6
		& 24\\
		
		$1.53\mathrm{e}{-06}$
		& 1
		& 1
		& 7\\
		
		$9.54\mathrm{e}{-08}$
		& 1
		& 1
		& 1\\
		
		$1.19\mathrm{e}{-08}$
		& 1
		& 1
		& 1\\
     	\bottomrule
    \end{tabular}
\end{minipage}
\caption{Number of Newton iterations $N_n$ for $n \in \{50,100,200\}$ depending on $\veps = \gamma_1 = \gamma_2$.}
\label{fig:newtoniter}
\end{figure}
As the dimensions increase, the number of Newton iterations, displayed in Figure~\ref{fig:newtoniter}, 
increases, especially for intermediate parameter values. This observation 
reflects the lack of Newton-differentiability of  the mapping associated with the infinite dimensional counterpart of 
\eqref{eq:alphadisc}--\eqref{eq:betadisc}, where $\mu$ and $\nu$ are distributed functions instead of 
discrete measures. The Newton-differentiability of the $\max$-function requires a norm gap 
in infinite dimensions and this cannot be expected in our case, see, e.g., \cite[Prop.4.1]{HIK02}.
For smaller $\veps$, however, the required Newton iterations decrease and remain small. 
A possible explanation for this observation is that the active set and inactive sets 
$\{(i,j) : \alpha_i^k + \beta_j^k - c_{ij} \leq 0\}$ and $\{(i,j) : \alpha_i^k + \beta_j^k - c_{ij} > 0\}$ 
do no longer change substantially when passing from $\varepsilon_{k-1}$ to $\varepsilon_k$
if $\varepsilon_{k-1}$ is already sufficiently small. Note in this context that the semismooth Newton iteration 
terminates once these sets are correctly identified.

Figure~\ref{fig:stepsizes} shows the accepted step sizes fulfilling the Armijo condition in \eqref{eq:armijocond}
for a comparatively expensive Newton iteration.
\begin{figure}[h!]
\centering
\begin{minipage}[c]{0.19\textwidth}
	\centering
	\small
	\begin{tabular}{c|c}
		\toprule
		$k$
		& $t_k$\\
		\midrule
		$1$
		& $1.56\mathrm{e}{-02}$\\
	
		$2$
		& $3.13\mathrm{e}{-02}$\\
	
		$3$
		& $1.25\mathrm{e}{-01}$\\
	
		$4$
		& $1.56\mathrm{e}{-02}$\\
	
		$5$
		& $1.56\mathrm{e}{-02}$\\
	
		$6$
		& $3.91\mathrm{e}{-03}$\\
	
		$7$
		& $2.50\mathrm{e}{-01}$\\
	
		$8$
		& $3.13\mathrm{e}{-02}$\\
	
		$9$
		& $7.81\mathrm{e}{-03}$\\
		\bottomrule
	\end{tabular}
\end{minipage}
\hfill
\begin{minipage}[c]{0.19\textwidth}
	\centering
	\small
	\begin{tabular}{c|c}
		\toprule
		$k$
		& $t_k$\\
		\midrule
		$10$
		& $3.91\mathrm{e}{-03}$\\
		
		$11$
		& $5.00\mathrm{e}{-01}$\\
		
		$12$
		& $2.40\mathrm{e}{-04}$\\
		
		$13$
		& $6.25\mathrm{e}{-02}$\\
		
		$14$
		& $1.56\mathrm{e}{-02}$\\
		
		$15$
		& $7.81\mathrm{e}{-03}$\\
		
		$16$
		& $1.95\mathrm{e}{-03}$\\
		
		$17$
		& $3.13\mathrm{e}{-02}$\\
		
		$18$
		& $1.25\mathrm{e}{-01}$\\
		\bottomrule
	\end{tabular}
\end{minipage}
\hfill
\begin{minipage}[c]{0.19\textwidth}
	\centering
	\small
	\begin{tabular}{c|c}
		\toprule
		$k$
		& $t_k$\\
		\midrule
		$19$
		& $6.25\mathrm{e}{-02}$\\
		
		$20$
		& $6.25\mathrm{e}{-02}$\\
		
		$21$
		& $6.25\mathrm{e}{-02}$\\
		
		$22$
		& $1.00\mathrm{e}{+00}$\\
		
		$23$
		& $6.00\mathrm{e}{-05}$\\
		
		$24$
		& $1.95\mathrm{e}{-03}$\\
		
		$25$
		& $6.25\mathrm{e}{-02}$\\
		
		$26$
		& $3.13\mathrm{e}{-02}$\\
		
		$27$
		& $1.56\mathrm{e}{-02}$\\
		\bottomrule
	\end{tabular}
\end{minipage}
\hfill
\begin{minipage}[c]{0.19\textwidth}
	\centering
	\small
	\begin{tabular}{c|c}
		\toprule
		$k$
		& $t_k$\\
		\midrule
		$28$
		& $1.25\mathrm{e}{-01}$\\
		
		$29$
		& $7.81\mathrm{e}{-03}$\\
		
		$30$
		& $4.90\mathrm{e}{-04}$\\
		
		$31$
		& $1.25\mathrm{e}{-01}$\\
		
		$32$
		& $1.56\mathrm{e}{-02}$\\
		
		$33$
		& $1.25\mathrm{e}{-01}$\\
		
		$34$
		& $3.13\mathrm{e}{-02}$\\
		
		$35$
		& $1.56\mathrm{e}{-02}$\\
		
		$36$
		& $1.00\mathrm{e}{+00}$\\
		\bottomrule
	\end{tabular}
\end{minipage}
\hfill
\begin{minipage}[c]{0.19\textwidth}
	\centering
	\small
	\begin{tabular}{c|c}
		\toprule
		$k$
		& $t_k$\\
		\midrule
		$37$
		& $5.00\mathrm{e}{-01}$\\
		
		$38$
		& $2.50\mathrm{e}{-01}$\\
		
		$39$
		& $1.25\mathrm{e}{-01}$\\
		
		$40$
		& $6.25\mathrm{e}{-02}$\\
		
		$41$
		& $1.00\mathrm{e}{+00}$\\
		
		$42$
		& $1.00\mathrm{e}{+00}$\\
		
		$43$
		& $1.00\mathrm{e}{+00}$\\
		
		$44$
		& $1.00\mathrm{e}{+00}$\\
		
		$45$
		& $1.00\mathrm{e}{+00}$\\
		\bottomrule
	\end{tabular}
\end{minipage}
\caption{Accepted step sizes $t_k$ in iteration $k$ for $n=200$ and 
$\veps=\gamma_1 = \gamma_2 = 3.91\mathrm{e}{-04}$.}
\label{fig:stepsizes}
\end{figure}
We observe that the step sizes are small in the early iterations, while, after a globalization phase, full steps are accepted.

\begin{figure}[h!]
\centering
\begin{minipage}[c]{0.49\textwidth}
	\centering
	\includegraphics[width=\textwidth]{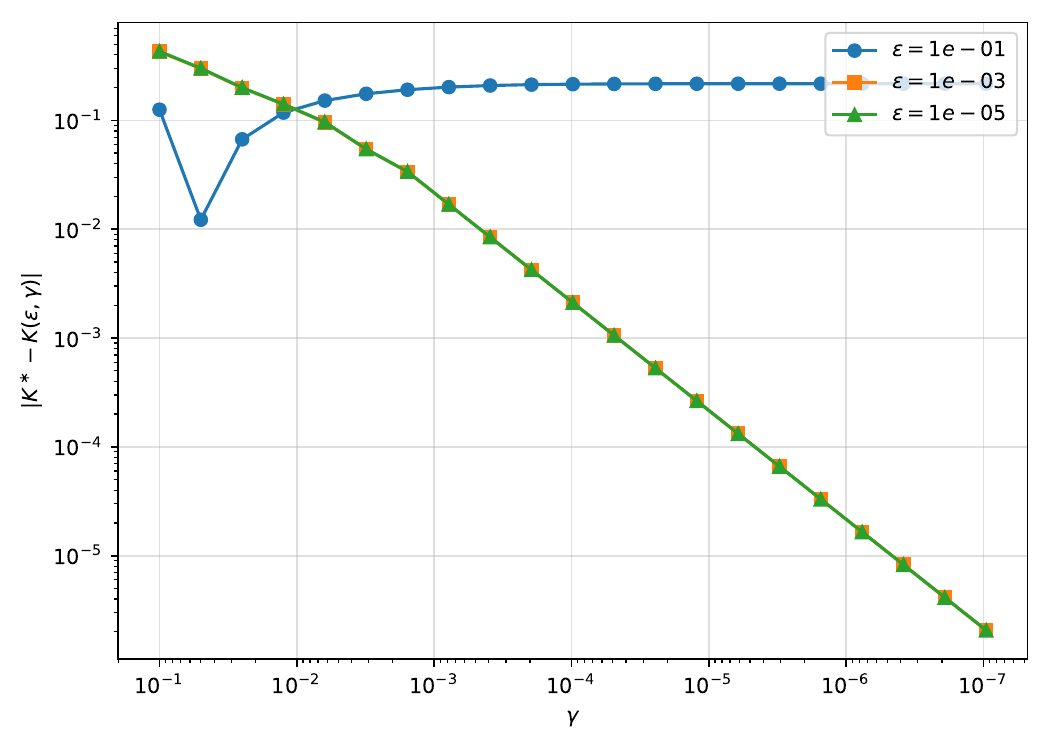}
\end{minipage}
\hfill
\begin{minipage}[c]{0.49\textwidth}
	\centering
	\includegraphics[width=\textwidth]{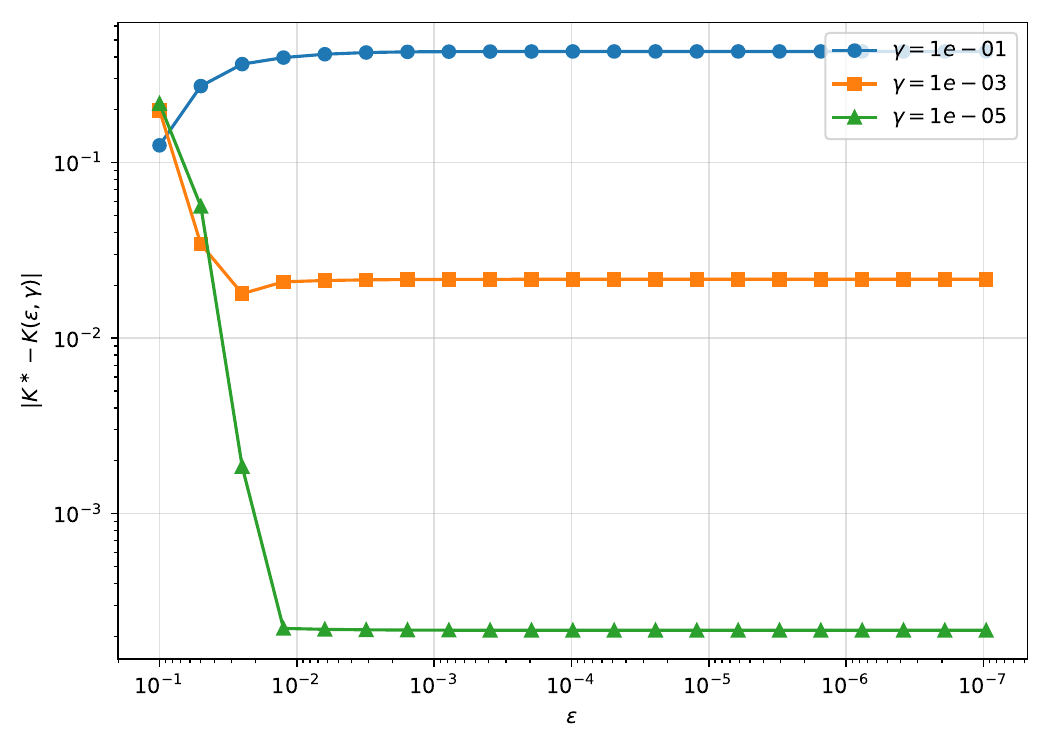}
\end{minipage}\\
\begin{minipage}[c]{0.49\textwidth}
	\centering
	\includegraphics[width=\textwidth]{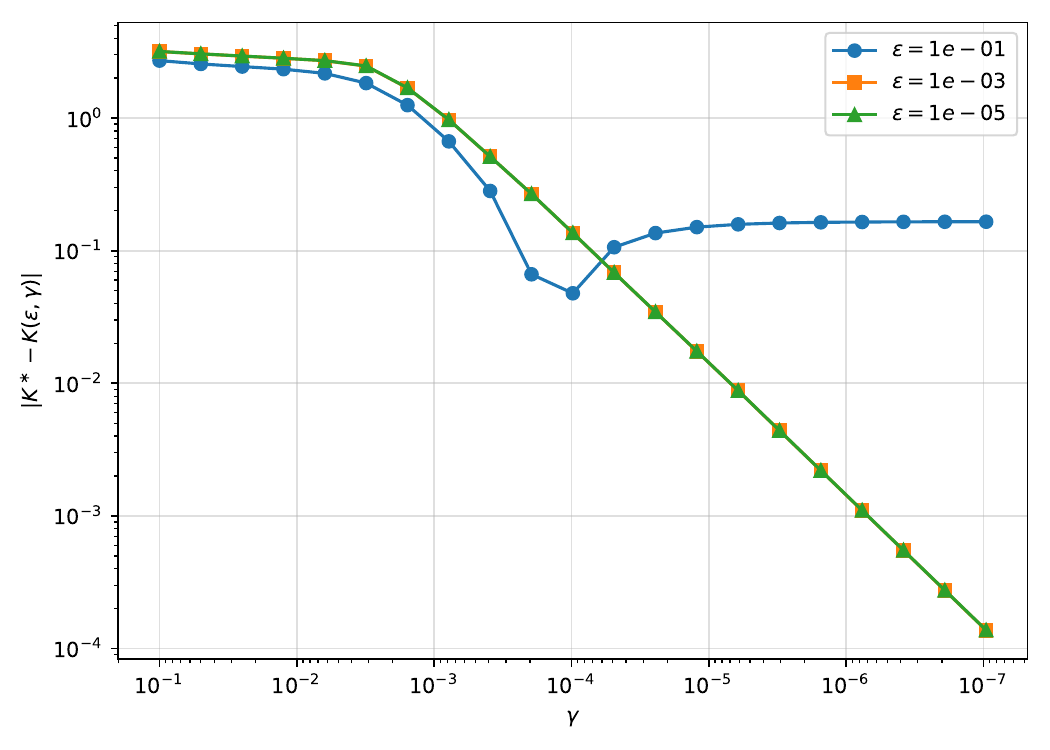}
\end{minipage}
\hfill
\begin{minipage}[c]{0.49\textwidth}
	\centering
	\includegraphics[width=\textwidth]{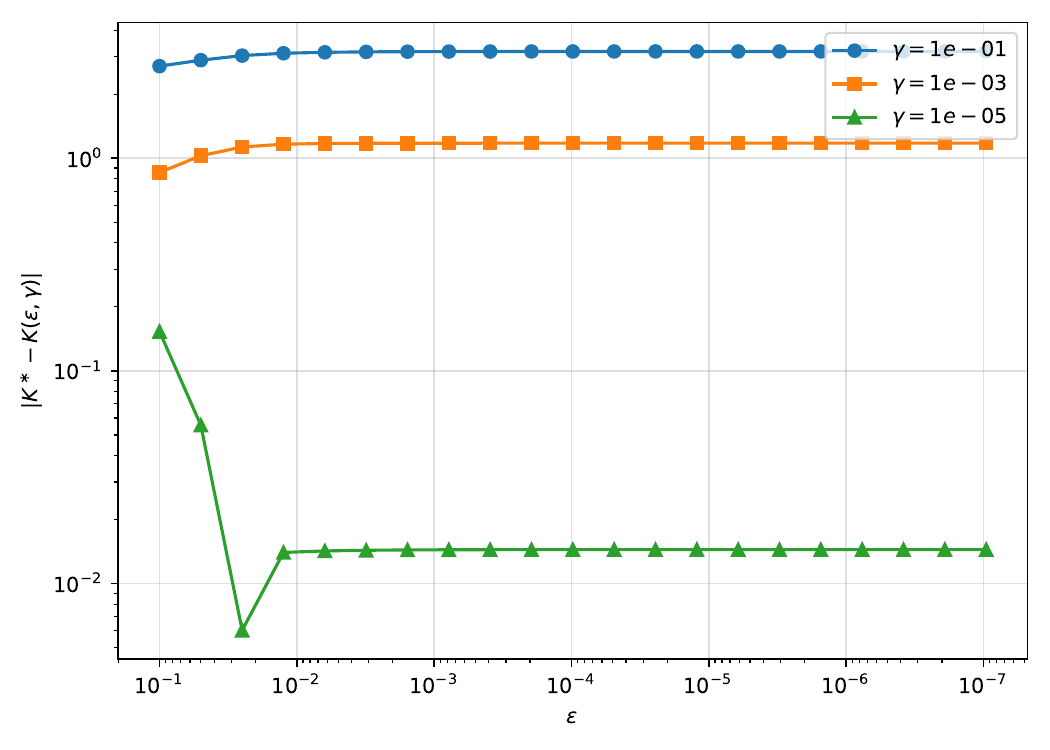}
\end{minipage}\\
\begin{minipage}[c]{0.49\textwidth}
	\centering
	\includegraphics[width=\textwidth]{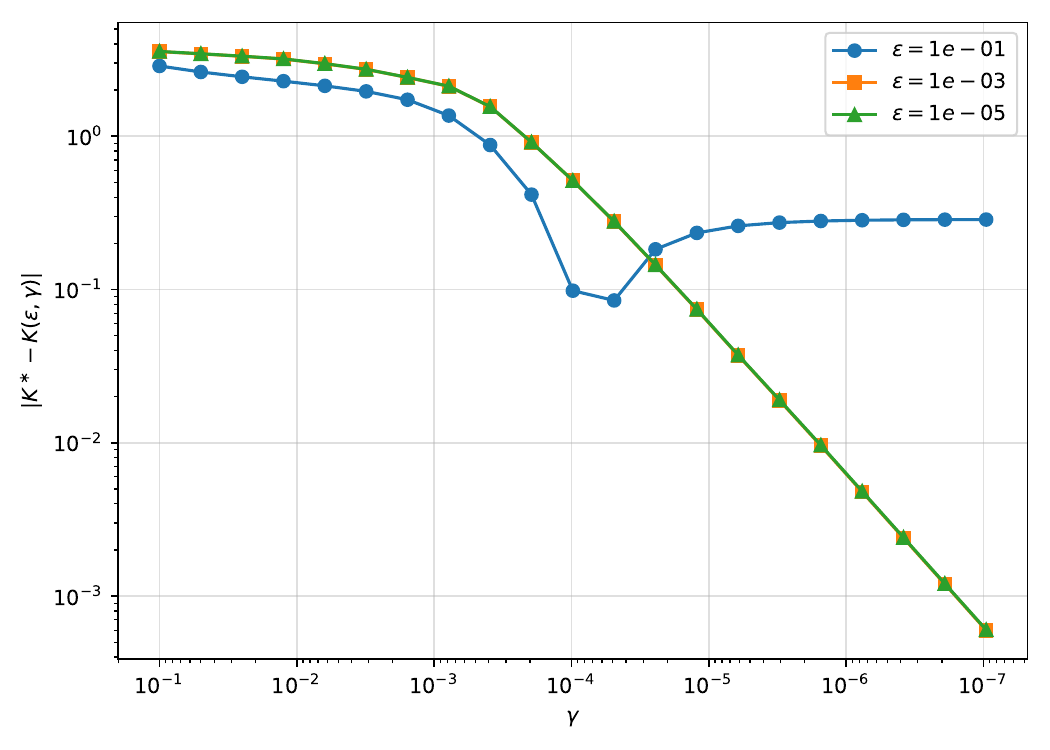}
\end{minipage}
\hfill
\begin{minipage}[c]{0.49\textwidth}
	\centering
	\includegraphics[width=\textwidth]{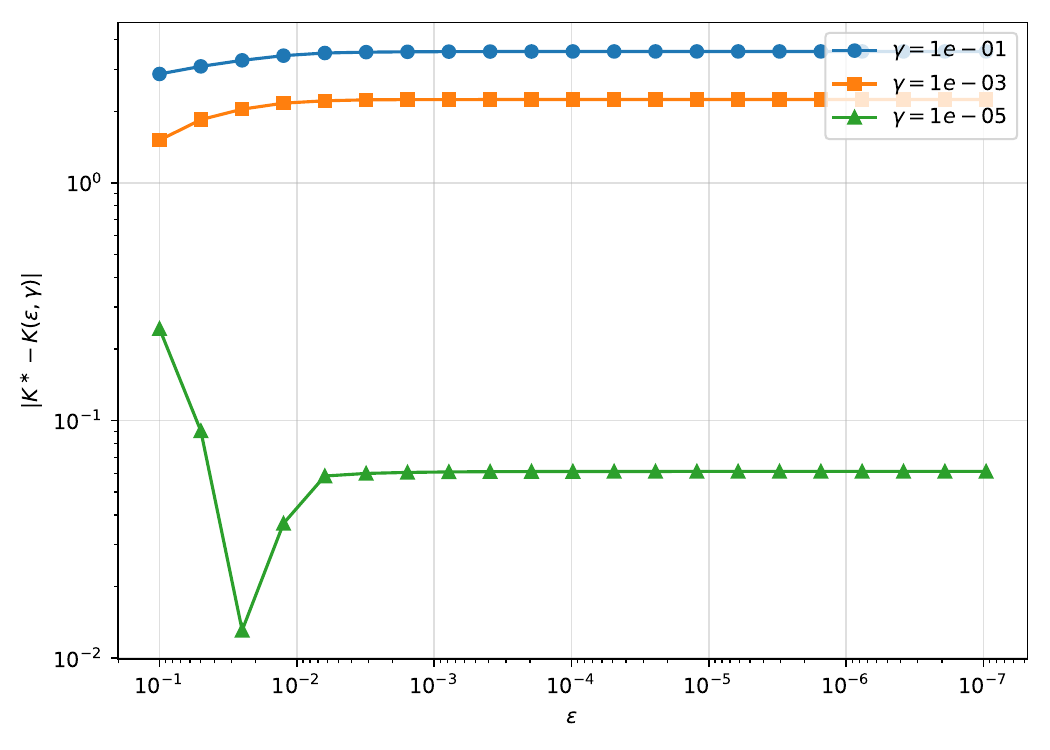}
\end{minipage}
\caption{Absolute error $|K^\ast - K(\veps,\gamma)|$ for fixed ${\veps \in \{10^{-1},10^{-3},10^{-5}\}}$ (left) 
and for fixed $\gamma \in \{10^{-1},10^{-3},10^{-5}\}$ (right) for $n=50,100,200$ (top down).}
\label{fig:comppar}
\end{figure}

Next, we investigate the varying influence of the parameters $\veps$ and $\gamma$, i.e., for the next test, 
$\varepsilon$ and $\gamma$ have no longer the same value. 
Again, for three different dimensions, Figure~\ref{fig:comppar} shows 
the absolute error $|K^\ast - K(\veps,\gamma)|$, where $K(\veps,\gamma)$ is defined analogously to \eqref{eq:Keps}.
Figure~\ref{fig:comppar} illustrates that, for fixed $\gamma$, decreasing $\veps$ quickly leads to error plateaus while fixing $\veps$ 
and decreasing $\gamma$ reduces the error provided that $\veps$ is small enough. 
Hence, the penalization parameter $\gamma$ seems to have more influence on the accuracy of our regularization
and should be driven to zero by path following, while $\varepsilon$ might be chosen rather large. 

\subsubsection*{Higher dimensions}

In the experiments conducted so far, the Newton systems in \eqref{eq:newtongl} were solved by the 
direct solver \texttt{spsolve}. For increasing dimensions, however, 
both the computational cost and memory requirements of a direct solver become increasingly demanding. 
For that reason, we resort to the conjugate gradient (CG) method, which is applicable, since 
the Newton matrix $H(\alpha^k, \beta^k)$ is symmetric and positive definite by Lemma~\ref{lem:Hksymmposdef}.
The CG iteration is terminated, if the relative residual measured in the $\infty$-norm is less than 
$\texttt{tol}_{\textup{CG}} = 10^{-8}$.
To improve the speed of convergence of the CG method, we employ a Jacobi preconditioning 
using $\diag(H(\alpha^k, \beta^k))^{-1}$ as preconditioner.
Note that, since $H(\alpha^k, \beta^k)$ is symmetric and positive definite by Lemma~\ref{lem:Hksymmposdef}, 
the same holds for $\diag(H(\alpha^k, \beta^k))$ so that its inverse is well defined.

Motivated by applications to imaging, we consider special problem sizes corresponding to typical square image resolutions. For instance, an image of size $256 \times 256$ pixels gives rise to a marginal of dimension $n=256^2=65536$ 
and a $512\times512$-pixel-image corresponds to $n=512^2=262144$.
Figure~\ref{fig:newtoncgiter} shows the number of Newton and CG iterations for a moderate choice of $\varepsilon$ and $\gamma$.
\begin{figure}[h!]
\centering
\begin{tabular}{ccccc}
	\toprule
	$n$
	& $N_{\text{Newton}}$
	& $N_{\text{CG}}$
	& $N_{\text{CG}}/N_{\text{Newton}}$
	& $\kappa_{\text{med}}$\\
	\midrule
	$50$
	& $14$
	& $895$
	& $64$
	& $1.387\mathrm{e}{+03}$\\
	
	$100$
	& $11$
	& $1066$
	& $97$
	& $8.612\mathrm{e}{+02}$\\
	
	$200$
	& $8$
	& $1074$
	& $134$
	& $4.867\mathrm{e}{+02}$\\
	
	$500$
	& $7$
	& $779$
	& $111$
	& $2.983\mathrm{e}{+02}$\\
	
	$1000$
	& $7$
	& $603$
	& $86$
	& $1.693\mathrm{e}{+02}$\\
	
	$5000$
	& $8$
	& $460$
	& $58$
	& $6.333\mathrm{e}{+01}$\\
	
	$10000$
	& $6$
	& $276$
	& $46$
	& $4.275\mathrm{e}{+01}$\\
	
	$50000$
	& $5$
	& $151$
	& $30$
	& $1.880\mathrm{e}{+01}$\\
	
	$65536$
	& $5$
	& $133$
	& $27$
	& $1.624\mathrm{e}{+01}$\\
	
	$100000$
	& $6$
	& $158$
	& $26$
	& $1.315\mathrm{e}{+01}$\\
	
	$262144$
	& $5$
	& $95$
	& $19$
	& $8.041\mathrm{e}{+00}$\\
	\bottomrule
\end{tabular}
\caption{Newton iteration numbers $N_{\text{Newton}}$, CG iteration numbers $N_{\text{CG}}$, rounded CG iteration numbers per Newton iteration $N_{\text{CG}}/N_{\text{Newton}}$ and the median condition number $\kappa_{\text{med}}$ of the 
preconditioned Newton matrix for $\veps=\gamma=10^{-2}$ and different dimensions $n$.}
\label{fig:newtoncgiter}
\end{figure}
We observe that the Jacobi preconditioner becomes more effective for larger problem sizes, 
as the median condition number $\kappa_{\text{med}}$ decreases as $n$ increases. Therefore, the number of CG iterations decreases for larger problem sizes. 

\subsubsection*{Extrapolation vs.\ Path-following}
The differentiability result from Theorem~\ref{thm:extrapolation} suggests to employ the following 
extrapolation for the approximation of the optimal value of \eqref{P} :
\begin{equation*}
    K^* = K(0) \approx K_{\textup{ext}}(p) := K(p) + K'(p; -p), 
\end{equation*}
where $p = (\varepsilon, \gamma_1, \gamma_2) \in \R^3_+$ again denotes the parameter set.
Let $\pi^p \in \R^{n\times m}$ denote the optimal regularized transport plan with associated 
multipliers $\alpha^p\in \R^n$ and $\beta^p\in \R^m$, i.e., $(\pi^p, \alpha^p, \beta^p)$ solve 
\eqref{eq:pialphabeta}--\eqref{eq:betaeqnew} for the parameter set $p$.

Then, according to Theorem~\ref{thm:extrapolation}, $K'(p; h)$ is given by 
\begin{equation*}
	K'(p;h) = \int_{\Omega} c \, \delta \, \d(\mu \times \nu)
	= \sum_{i=1}^n \sum_{j=1}^m c_{ij} \, \delta_{ij} \, \mu_i \, \nu_j,
\end{equation*}
where $\delta = S'(p;h)$ solves \eqref{eq:deltaeq}--\eqref{eq:zetaeq}, i.e., 
the point values of $\delta$ are given by
\begin{equation*}
    \delta_{ij} = 
    \begin{cases}
        \varepsilon^{-1} \big( \eta_i + \zeta_j - c^{p,h}_{ij} - \chi^p_{ij} (\eta_i + \zeta_j - c^{p,h}_{ij})_-\big), 
        & (i, j) \in \II_p,\\
        0, & \text{else}
    \end{cases}
\end{equation*}
with 
\begin{equation*}
\begin{aligned}
    g^p_{ij} = c_{ij} + \varepsilon\,\pi^p_{ij} - \alpha^p_i - \beta^p_j, \quad
    c^{p,h}_{ij} = h_\varepsilon\, \pi^p_{ij} 
    + h_{\gamma_1} \gamma_1^{-1} \alpha^p_i
    + h_{\gamma_2} \gamma_2^{-1} \beta^p_j, 
\end{aligned}
\end{equation*}
see Remark~\ref{rem:cph}, and 
\begin{equation*}
    \II_p := \{ (i,j) : g^p_{ij} = 0\}
    \quad \text{and} \quad 
    \chi^p_{ij}
    = \begin{cases}
        1, & \pi^p_{ij} = 0, \\
        0, & \text{else.}
    \end{cases}
\end{equation*}
Moreover, $\eta\in \R^n$ and $\zeta\in \R^m$ solve the following nonsmooth system
\begin{alignat}{3}
    & \begin{aligned}
        \sum_{j: (i, j)\in \II_p} \varepsilon^{-1} \nu_j \Big( \eta_i + \zeta_j - c^{p,h}_{ij} - \chi^p_{ij} (\eta_i + \zeta_j  &- c^{p,h}_{ij})_- \Big) \\[-2ex]
        &+ \gamma_1\, \eta_i = 0
    \end{aligned}
    \quad \Bigg\} & \quad & i= 1, \ldots, n, \label{eq:etadisc}\\[1ex]
    & \begin{aligned}
        \sum_{i : (i,j)\in \II_p} \varepsilon^{-1} \mu_i \Big( \eta_i + \zeta_j - c^{p,h}_{ij} - \chi^p_{ij} (\eta_i + \zeta_j &- c^{p,h}_{ij})_-\Big) \\[-2ex]
        & + \gamma_2\, \zeta_j = 0 
    \end{aligned}
    \quad \Bigg\} & \quad & j= 1, \ldots, m. \label{eq:zetadisc}
\end{alignat} 
The system in \eqref{eq:etadisc}--\eqref{eq:zetadisc} admits exactly the same structure as \eqref{eq:alphadisc}--\eqref{eq:betadisc}.
In particular, the associated nonsmooth map is again Newton differentiable with a generalized Jacobian that is symmetric and
positive definite with smallest eigenvalue larger or equal $\lambda_{\min}$ as defined in \eqref{eq:eigenwert}.
Consequently, we can apply the semismooth Newton method to solve \eqref{eq:etadisc}--\eqref{eq:zetadisc}, too.
A globalization based on an Armijo-type line search was not necessary in this case, since the semismooth Newton method 
always converged in one step, see Figure~\ref{fig:pfvsext} below.

To assess the quality of the extrapolation, we compare $K_{\textup{ext}}(p)$ with the optimal 
value $K^*$ of \eqref{P} computed again with the simplex solver from the Open-Source-Library \texttt{POT}.
For the numerical tests, we choose $p = (\varepsilon, \varepsilon, \varepsilon)$, i.e., regularization and 
penalization parameters are again the same, and we halve the parameter until a threshold of $10^{-6}$ is reached 
starting from $\varepsilon = 10^{-1}$. Figure~\ref{fig:pfvsext} shows the results. 
For reasons of comparison, the error $|K^* - K(p)|$ is shown, too.
\begin{figure}[h!]
\centering
\begin{minipage}[c]{0.44\textwidth}
	\centering
	\includegraphics[width=\textwidth]{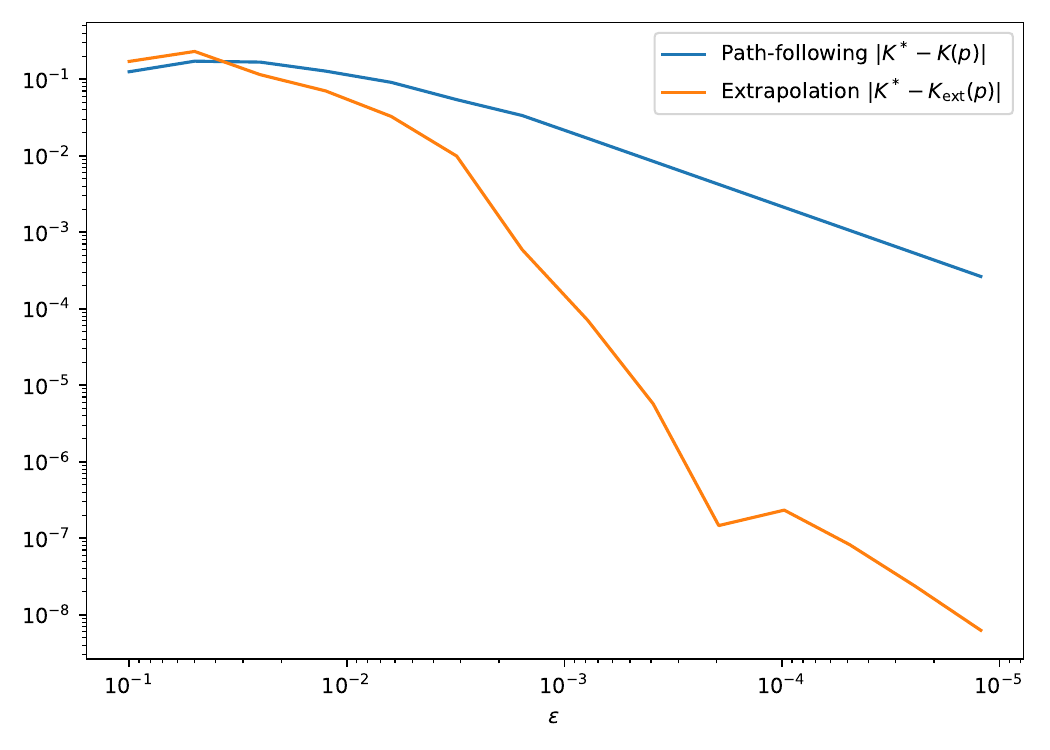}
\end{minipage}
\hfill
\begin{minipage}[c]{0.55\textwidth}
	\centering
	\resizebox{\textwidth}{!}{
    \begin{tabular}{ccccccc}
    		\toprule
      	$\veps$
      	& $|K^*-K(p)|$
      	& $|K^*-K_\text{ext}(p)|$
		& $N_{K(p)}$
		& $N_{K^\prime(p;-p)}$ \\
      	\midrule
      	$1.00\mathrm{e}{-01}$
		& $1.2534\mathrm{e}{-01}$
		& $1.7103\mathrm{e}{-01}$ 
		& $4$
		& $1$\\
				
		$5.00\mathrm{e}{-02}$
		& $1.7238\mathrm{e}{-01}$
		& $2.3100\mathrm{e}{-01}$
		& $4$
		& $1$\\
		
		$2.50\mathrm{e}{-02}$
		& $1.6759\mathrm{e}{-01}$
		& $1.1486\mathrm{e}{-01}$
		& $4$
		& $1$\\
		
		$1.25\mathrm{e}{-02}$
		& $1.2774\mathrm{e}{-01}$
		& $7.0330\mathrm{e}{-02}$
		& $3$
		& $1$\\
		
		$6.25\mathrm{e}{-03}$
		& $9.1107\mathrm{e}{-02}$
		& $3.2676\mathrm{e}{-02}$
		& $4$
		& $1$\\
		
		$3.13\mathrm{e}{-03}$
		& $5.4120\mathrm{e}{-02}$
		& $9.9015\mathrm{e}{-03}$
		& $5$
		& $1$\\
		
		$1.56\mathrm{e}{-03}$
		& $3.3565\mathrm{e}{-02}$
		& $5.9174\mathrm{e}{-04}$
		& $6$
		& $1$\\
		
		$7.81\mathrm{e}{-04}$
		& $1.6882\mathrm{e}{-02}$
		& $7.0636\mathrm{e}{-05}$
		& $3$
		& $1$\\
		
		$3.91\mathrm{e}{-04}$
		& $8.4527\mathrm{e}{-03}$
		& $5.7002\mathrm{e}{-06}$
		& $2$
		& $1$\\
		
		$1.95\mathrm{e}{-04}$
		& $4.2270\mathrm{e}{-03}$
		& $1.4640\mathrm{e}{-07}$
		& $1$
		& $1$\\
		
		$9.77\mathrm{e}{-05}$
		& $2.1133\mathrm{e}{-03}$
		& $2.3307\mathrm{e}{-07}$
		& $2$
		& $1$\\
		
		$4.88\mathrm{e}{-05}$
		& $1.0566\mathrm{e}{-03}$
		& $8.2285\mathrm{e}{-08}$
		& $1$
		& $1$\\
		
		$2.44\mathrm{e}{-05}$
		& $5.2828\mathrm{e}{-04}$
		& $2.3567\mathrm{e}{-08}$
		& $1$
		& $1$\\
		
		$1.22\mathrm{e}{-05}$
		& $2.6413\mathrm{e}{-04}$
		& $6.2581\mathrm{e}{-09}$
		& $1$
		& $1$\\
     	\bottomrule
    \end{tabular}
    }
\end{minipage}
\caption{Absolute errors with and without extrapolation along $\veps$ for $n=50$. The number of 
Newton steps for the computation of $K(p)$ and $K^\prime(p;-p)$ is denoted by $N_{K(p)}$ and $N_{K^\prime(p;-p)}$ where $p=(\veps,\veps,\veps)$.}
\label{fig:pfvsext}
\end{figure}
The data from Figure~\ref{fig:pfvsext} indicate a significant benefit for the accuracy by using the extrapolated objective 
$K_{\textup{ext}}(p)$.
By means of extrapolation, it is possible to achieve the same level of accuracy with substantially larger values of 
the regularization parameter compared to the path-following approach without extrapolation. 
This is a clear advantage of the extrapolation, since, the smaller the regularization parameter becomes, the harder 
the nonsmooth system in \eqref{eq:alphadisc}--\eqref{eq:betadisc} is to solve.
On the other hand, the extrapolation of course leads to an additional effort, since one needs to solve the 
``linearized system'' in \eqref{eq:etadisc}--\eqref{eq:zetadisc}. This system however only is nonsmooth, if the
biactive set defined by 
\begin{equation*}
    \BB_p := 
    \big\{ (i,j) \in \{1, \ldots, n\} \times \{1, \ldots, m\} : 
    \alpha^p_i + \beta^p_j - c_{ij} = 0 \big\}
\end{equation*}
is non-empty. Otherwise it is just a linear system of equations. In the generic case, $\BB_p$ is empty and 
consequently, the number of Newton-iterations for \eqref{eq:etadisc}--\eqref{eq:zetadisc} is always one in 
Figure~\ref{fig:pfvsext}. Therefore, the additional effort for the solution of \eqref{eq:etadisc}--\eqref{eq:zetadisc} 
is generically one additional Newton-step and thus moderate.

\subsection{Wasserstein Barycenters}\label{sec:bary}

\subsubsection*{Regularization of the Barycenter Problem}

We consider the so-called \emph{Wasserstein-barycenter problem} given by 
\begin{equation}\label{eq:bary}
\begin{aligned}
    \min_{\substack{\mu \in \MM(\Omega_1) \\ \mu \geq 0}} \; \sum_{k=1}^K \lambda_k \, W^p_p(\mu, \nu_k),
\end{aligned}
\end{equation}
where $\nu_1, \ldots, \nu_K \in \MM(\Omega_2)$, $\nu_k \geq 0$ for all $k = 1, \ldots, K$, are given Borel measures 
satisfying $\nu_1(\Omega_2) = \nu_2(\Omega_2) = \ldots = \nu_K(\Omega_2) =: M$. 
Moreover, the weights $\lambda_1, \ldots, \lambda_K$ fulfill $\lambda_k > 0$ for all $k = 1, \ldots, K$ 
and $\sum_{k=1}^K \lambda_k = 1$. Finally, $W_p^p(\mu, \nu_k)$ is the optimal value of \eqref{P}
with $c(x, y) = |x - y|^p$. Note that $W^p_p(\mu, \nu_k) = \infty$, if $\mu(\Omega_1) \neq M$ so that one can restrict 
\eqref{eq:bary} to those $\mu$ whose total mass is $M$.

In view of \eqref{P}, one can rewrite \eqref{eq:bary} as 
\begin{equation*}
    \eqref{eq:bary} 
    \quad \Longleftrightarrow \quad 
    \left\{ \quad
    \begin{aligned}
        \min_{\mu, \pi_1, \ldots, \pi_K}  \quad & \sum_{k=1}^K \lambda_k  \int_{\Omega} c\, \d \pi_k \\
        \text{s.t.} \quad & \mu \in \MM(\Omega_1), \quad \mu \geq 0, \\
        & \pi_k \in \Pi(\mu, \nu_k) \quad \forall\, k = 1, \ldots, K.
    \end{aligned}
    \right.
\end{equation*}
In order to apply the quadratic regularization and penalization to this problem, we restrict the set of feasible 
marginals $\mu$ to $L^2(\theta)$, where $\theta \in \MM(\Omega_1)$ is a given non-negative regular Borel measure. 
The regularized and penalized problem then reads as follows
\begin{equation}\label{eq:baryeps}
    \left\{ \quad
    \begin{aligned}
        \min_{\mu, \pi_1, \ldots, \pi_K}  \quad & 
        \begin{aligned}[t]
            \sum_{k=1}^K  \lambda_k \Big( & \int_{\Omega} c\, \pi_k \, \d \omega_k
            + \frac{\varepsilon}{2}\, \|\pi_k\|_{L^2(\omega_k)}^2 \\[-1ex]
            & + \frac{1}{2\gamma_1} \, \| P_1^k\pi_k - \mu\|_{L^2(\theta)}^2 
            + \frac{1}{2\gamma_2} \, \| P_2^k\pi_k - \mathbf{1}\|_{L^2(\nu_k)}^2 \Big)
        \end{aligned} \\
        \text{s.t.} \quad & \mu \in L^2(\theta)_+, \quad 
        \pi_k \in L^2(\omega_k)_+ \quad \forall\, k = 1, \ldots, K,
    \end{aligned}
    \right.
\end{equation}
where $\omega_k := \theta \otimes \nu_k$ and 
\begin{equation*}
\begin{aligned}
    & P_1^k : L^2(\omega_k) \to L^2(\theta), \quad P_2^k : L^2(\omega_k) \to L^2(\nu_k),\\
    & P_1^k \pi_k := 
    \int_{\Omega_2} \pi_k(\cdot , x_2) \,\d\nu_k(x_2), 
    \quad P_2^k \pi_k := \int_{\Omega_1} \pi_k(x_1, \cdot) \,\d\theta(x_1)
\end{aligned}
\end{equation*}
for $k = 1, \ldots, K$, cf.~\eqref{eq:defP}.

\begin{remark}
    If one does not restrict the set of feasible marginals to $L^2(\theta)$, but allows for arbitrary non-negative measures
    in $\MM(\Omega_1)$, then the space for $\pi_k$ becomes $L^2(\mu \otimes \nu_k)$ and thus depends on the 
    unknown optimization variable $\mu$. We thus end up with an optimization problem in a space, that depends on one 
    of the optimization variables. This issue is subject to future research.
\end{remark}

For the minimization problem in \eqref{eq:baryeps}, one can show similar results as for the regularized 
Kantorovich problem \eqref{P_epsilon_gamma} in Section~\ref{sec:rabl}. 
Since the underlying arguments are basically the same as for \eqref{P_epsilon_gamma}, 
just slightly more technical, we postpone the proof of the following lemma to Section~\ref{sec:baryproofs}
in the appendix.

\begin{lemma}\label{lem:bary}
    Let $(\varepsilon, \gamma_1, \gamma_2) \in \R^3_+$ be given.
    Then the following assertions hold true:
    \begin{enumerate}
        \item\label{it:exist} There exists a unique solution of \eqref{eq:baryeps}.
        
        \item\label{it:dual} 
            The $(K+1)$-tuple $(\bar\mu, \bar\pi_1, \ldots, \bar\pi_K) \in L^2(\theta) \times L^2(\omega_1) 
            \times \ldots \times L^2(\omega_K)$ 
    is the solution of \eqref{eq:baryeps}, if and only if there exist dual variables 
    $\alpha_1, \ldots, \alpha_K \in L^2(\theta)$ and $\beta_1 \in L^2(\nu_1), \ldots, \beta_K \in L^2(\nu_K)$ 
    such that, for all $k = 1, \ldots , K$, there holds that 
    \begin{align}
		& \left.
		\begin{aligned}
            \int_{\Omega_2} \veps^{-1} (\alpha_k \oplus \beta_k & - c )_+ \,\d\nu_k
		    + \gamma_1 \,\alpha_k \\[-1ex]
		    & = \sum_{i=1}^K \lambda_i 
		    \int_{\Omega_2} \veps^{-1} 
		    (\alpha_i \oplus \beta_i - c )_+ \d\nu_i  
		\end{aligned}
		\quad\right\}		
		& & \text{$\theta$-a.e.\ in }\Omega_1, \label{eq:alphakeq}\\ 
		& \int_{\Omega_1} \veps^{-1} 
		(\alpha_k \oplus \beta_k - c\big)_+ \,\d\theta
		+ \gamma_2 \, \beta_k  
		= \mathbf{1} & & \text{$\nu_k$-a.e.\ in }\Omega_2, \label{eq:betakeq}
	\end{align}
    as well as
    \begin{align}
        \bar\mu &=  \sum_{i=1}^K \lambda_i
        \int_{\Omega_2} \varepsilon^{-1}
        (\alpha_i\oplus \beta_i - c )_+ \d\nu_i
        & & \text{$\theta$-a.e.\ in }\Omega_1, \label{eq:barmu} \\
		\bar\pi_k &= 
		\varepsilon^{-1} 
		(\alpha_k\oplus \beta_k - c )_+	
		& & \text{$\omega_k$-a.e.\ in }\Omega, 
		\; k = 1, \ldots, K.  \label{eq:barpik}
    \end{align}
    \item\label{it:unique}
    There exists a unique solution $(\alpha_1, \ldots, \alpha_K) \in L^2(\theta)^K$ and
    $(\beta_1, \ldots, \beta_K) \in L^2(\nu_1) \times \ldots \times L^2(\nu_K)$ of the 
    system \eqref{eq:alphakeq}--\eqref{eq:betakeq}.
    \end{enumerate}        
\end{lemma}

\subsubsection*{Numerical Experiments for Wasserstein Barycenters}

The numerical experiments for the barycenter problem are performed in a setting similar to above by using 
marginals, which are finite sums of Diracs, i.e., 
\begin{equation*}
    \theta = \sum_{i=1}^n \theta_i\, \delta_{x_i}, \quad 
    \nu_k = \sum_{j=1}^m \nu_j^k\, \delta_{y_j^k}, \quad k = 1, \ldots, K,
\end{equation*}
where $x_i \in \Omega_1$ and $\theta_i > 0$, $i=1, \ldots, n$, and
$y_j^k \in \Omega_2$ and $\nu_j^k > 0$, $j=1, \ldots, m$, $k=1, \ldots, K$, are given such that 
\begin{equation*}
    \sum_{i=1}^n \theta_i = \sum_{j=1}^m \nu_j^1 = \sum_{j=1}^m \nu_j^2 = \ldots = \sum_{j=1}^m \nu_j^K = 1.
\end{equation*}
For reasons of simplicity, we assume that the number of Diracs is the same for all $\nu_1, \ldots, \nu_K$. 
The necessary changes for varying numbers of Diracs are obvious and only lead to notational overhead.
With a slight abuse of notation, we denote the vectors $(\theta_i)_{i=1}^n$ and $(\nu_j^k)_{j=1}^m$ 
as before by $\theta \in \R^n$ and $\nu_k \in \R^m$.
Moreover, we again identify the dual variables $\alpha_k$ and $\beta_k$ again with the vectors of their point values 
in $x_1, \ldots, x_n$ and $y^k_1, \ldots, y^k_m$, $k=1, \ldots, K$, respectively.
The dual system in \eqref{eq:alphakeq}--\eqref{eq:betakeq} then reads
\begin{align}
    \varepsilon^{-1} (\alpha_k 1_m^\top + 1_n \beta_k^\top - c)_+ \nu_k + \gamma_1\, \alpha_k
    &= \sum_{i=1}^K \lambda_i \, \varepsilon^{-1} (\alpha_i 1_m^\top + 1_n \beta_i^\top - c)_+  \nu_i ,\label{eq:alphakdisc}\\
    \varepsilon^{-1} (\alpha_k 1_m^\top + 1_n \beta_k^\top - c)_+^\top \theta + \gamma_2\,\beta_k &= 1_m, \label{eq:betakdisc}
\end{align}
where $1_m$ is the $m$-dimensional vector of ones, $\alpha_k, \theta \in \R^n$ and $\beta_k, \nu_k \in \R^m$ for all $k=1,\ldots,K$.
Moreover, the subscript $+$ refers to the componentwise $\max$-operator.

As in Section~\ref{sec:ssn}, we aim to solve \eqref{eq:alphakdisc}--\eqref{eq:betakdisc} by means of a semismooth Newton method.
Unfortunately, in its present form, the system is not well-suited for this purpose, as its generalized Jacobian is not symmetric. 
In order to obtain a symmetric Jacobian, we first multiply \eqref{eq:alphakdisc} with $\lambda_k$. 
Then summing the arising equations up and using that 
$\sum_{k=1}^K \lambda_k =1$ implies
\begin{equation*}
    \sum_{k=1}^K \lambda_k\,\alpha_k = 0.
\end{equation*}
Using this information, we rewrite \eqref{eq:alphakdisc}--\eqref{eq:betakdisc} as 
\begin{align}
    \begin{aligned}
        \lambda_k\, \varepsilon^{-1} \Big(\big(\alpha_k & - \sum_{j=1}^K \lambda_j \alpha_j\big) 1_m^\top 
        + 1_n \beta_k^\top - c\Big)_+ \nu_k + \lambda_k \,\gamma_1\, \alpha_k \\[-2ex]
        &- \lambda_k\sum_{i=1}^K \lambda_i \, \varepsilon^{-1} \Big(\big(\alpha_i - \sum_{j=1}^K \lambda_j \alpha_j\big) 1_m^\top 
        + 1_n \beta_i^\top - c\Big)_+ \nu_i =0
    \end{aligned} & \label{eq:alphakdisc2}\\
    \lambda_k\,\varepsilon^{-1} \Big(\big(\alpha_k - \sum_{j=1}^K \lambda_j \alpha_j\big) 1_m^\top 
    + 1_n \beta_k^\top - c\Big)_+^\top \theta + \lambda_k\,\gamma_2\,\beta_k - \lambda_k\,1_m = 0 & \label{eq:betakdisc2}
\end{align}
for $k = 1, \ldots, K$.
Let us denote the left hand side of 
\eqref{eq:alphakdisc2}--\eqref{eq:betakdisc2} by $F: \R^{Kn} \times \R^{Km} \to \R^{K(n+m)}$ 
and let us refer to the component function of $F$ associated with \eqref{eq:alphakdisc2} by 
$F_1^k: \R^{Kn} \times \R^{Km} \to \R^n$, while 
the one associated with \eqref{eq:betakdisc2} is called $F_2^k: \R^{Kn} \times \R^{Km} \to \R^m$.
Then the generalized Jacobian $J$ of $F$ is given by
\begin{equation}\label{eq:jacobJan}
	J =
	\begin{pmatrix}
		J_{11} & J_{12} \\
		J_{21} & J_{22}
	\end{pmatrix}
\end{equation}
with
\begin{align}
	(J_{11})_{kl} &:= \frac{\partial F_1^k}{\partial \alpha_l}
    = 	\lambda_k \gamma_1 \delta_{kl} I_n
	+ \veps^{-1} \sum_{i=1}^K \lambda_i (\delta_{ik}-\lambda_k)(\delta_{il}-\lambda_l) \diag (\Phi_i \nu_i), \label{eq:J11} \\
    (J_{12})_{kl} &:= \frac{\partial F_1^k}{\partial \beta_l}
    = \veps^{-1} \lambda_k(\delta_{kl}-\lambda_l) \Phi_l \, \diag (\nu_l), \label{eq:J12} \\
    (J_{21})_{kl} &:= \frac{\partial F_2^k}{\partial \alpha_l}
    = \veps^{-1} \lambda_k(\delta_{kl}-\lambda_l)\Phi_k^\top \, \diag (\theta) \label{eq:J21}\\    
    (J_{22})_{kl} &:= \frac{\partial F_2^k}{\partial \beta_l}
    = \delta_{kl} \lambda_k(\gamma_2 I_m + \veps^{-1} \diag (\Phi_k^\top \theta)) \label{eq:J22}
\end{align}
for $k = 1,\ldots, K,$ $l=1, \ldots, K$.
Herein, $\delta_{kl}$ denotes the Kronecker delta and $\Phi_k$ is defined similarly to \eqref{eq:defPhi} by
\begin{equation}\label{eq:Phidef}
     (\Phi_k)_{ij} =
	 \begin{cases}
        1, \quad \text{if } \alpha^k_i - \sum_{\ell=1}^K \lambda_\ell \,\alpha^\ell_i + \beta^k_j - c_{ij} > 0, \\
		0, \quad \text{else,}
    \end{cases}
\end{equation}
for $i=1,\hdots,n$ and $j=1,\hdots,m$.
An inspection of $J_{12}$ and $J_{21}$ immediately shows that $J$ is still non-symmetric, 
but also gives a hint how to symmetrize the system.
For this purpose, define the block diagonal matrix
\begin{equation*}
	D := \diag \big( \diag(\theta), \ldots, \diag(\theta), \diag(\nu_1), \ldots, \diag(\nu_K) \big) 
	\in \R^{K(n+m) \times K(n+m)}.
\end{equation*} 
Then the following holds true:

\begin{lemma}\label{lem:Hsymposdef}
	Let $\veps, \gamma > 0$ and let $\theta, \nu_k > 0$ for all $k=1,\ldots,K$ be given. 
	Then the matrix $H := D^{1/2} J D^{-1/2}$ is symmetric and positive definite with smallest eigenvalue 
	greater or equal $\lambda_{\min} := \min_{1\leq k\leq K}\{\gamma_1 \lambda_k, \gamma_2\lambda_k \}$.
\end{lemma}

The proof of this result is in principle the same as for Lemma~\ref{lem:Hksymmposdef}, albeit much more technical 
and therefore postponed to Appendix~\ref{sec:baryproofs}.

Let us denote the generalized Jacobian from \eqref{eq:jacobJan} in the $k$-th Newton iteration by $J_k$. 
Then the Newton equation reads
\begin{equation*}
	J_k d_k = -F(x^k),
\end{equation*} 
where $x^k := (\alpha_1^k,\ldots,\alpha_K^k,\beta_1^k,\ldots,\beta_K^k) \in \R^{Kn} \times \R^{Km}$ is the current iterate. 
In order to obtain a symmetric and positive definite matrix, we instead solve the system
\begin{equation}\label{eq:newtonmod}
	H_k \tilde d_k = - D^{1/2} F(x^k)
\end{equation}
with $H_k := D^{1/2} J_k D^{-1/2}$ and define the next iterate by 
\begin{equation}\label{eq:newtonit}
    x^{k+1} = x^k + D^{-1/2} \tilde d_k.
\end{equation}
Note that $H_k$ is symmetric and positive definite by Lemma~\ref{lem:Hsymposdef}.
Clearly, the above update is equivalent to $x^{k+1} = x^k + d_k$ and the generalized Jacobian satisfies 
\begin{equation*}
    \|J_k^{-1}\| 
    \leq \|D^{-1/2}\| \,\|H_k^{-1}\| \, \|D^{1/2}\|
    \leq \lambda_{\min}^{-1} \, \|D^{-1/2}\| \, \|D^{1/2}\|
\end{equation*}
with $\lambda_{\min}$ from Lemma~\ref{lem:Hsymposdef} and is therefore invertible with uniformly 
bounded inverse. Thus, the classical semismooth Newton convergence analysis applies and 
gives that the iteration from \eqref{eq:newtonit} converges locally Q-superlinearly to 
the solution of \eqref{eq:alphakdisc}--\eqref{eq:betakdisc}.
The advantage of \eqref{eq:newtonmod} is that we can again use the CG method for its solution, this time 
preconditioned by equilibration. Moreover, we again use an Armijo-type backtracking procedure for 
globalization of the method similar to the one described in Section~\ref{sec:ssn}.

To test our regularization approach for the barycenter problem, we consider two examples. 
The first one is a one-dimensional problem of small size, while the second one is a comparatively large
imaging problem. In both problems, the number of given marginals is set to $K = 2$.
For the first problem, set $N=100$ and consider an equidistant grid $\{x_1,\hdots,x_N\}$ of 
$\Omega_1 = \Omega_2 = [0,1]$. We then set  $\sigma = 0.05$ and define 
\begin{equation*}
	(\nu_1)_i 
	:= \frac{\exp\big(-\frac{(x_i - 0.25)^2}{2 \, \sigma^2}\big)}{\sum_{j=1}^N 
	\exp\big(-\frac{(x_j - 0.25)^2}{2\,\sigma^2}\big)}, \quad
	(\nu_2)_i
	:= \frac{\exp\big(-\frac{(x_i - 0.75)^2}{2 \, \sigma^2}\big)}{\sum_{j=1}^N 
	\exp\big(-\frac{(x_j - 0.75)^2}{2\,\sigma^2}\big)}, 
\end{equation*}
for $i = 1, \ldots, N$.
The coefficients $\lambda_1$ and $\lambda_2$ are set to 
$\lambda_1 = 1-t$ and $\lambda_2 = t$ with $t \in \{0.00, 0.25, 0.5, 0.75, 1.00\}$ 
to show the transition between $\nu_1 \in \mathbb{R}^N$ at $t=0$ and $\nu_2 \in \mathbb{R}^N$ at $t=1$. 
Moreover, we choose
$\theta \in \mathbb{R}^N$ with $\theta_i = \frac{1}{N}, \, i=1,\hdots,N$. Since $\theta_i > 0$ for all $i=1,\hdots,N$, 
the discrete input measures $\nu_1$ and $\nu_2$ are absolutely continuous w.r.t.\ $\theta$. 
As a reference, we therefore plot their densities for $t=0$ resp. $t=1$.  
To compute $\bar\mu$, we again employ a path-following w.r.t.\ to the regularization parameter, 
where we again set $\gamma_1$ and $\gamma_2$ equal to $\varepsilon$. 
 
\begin{figure}[h!]
\begin{minipage}[c]{\textwidth}
	\centering
	\includegraphics[width=\textwidth]{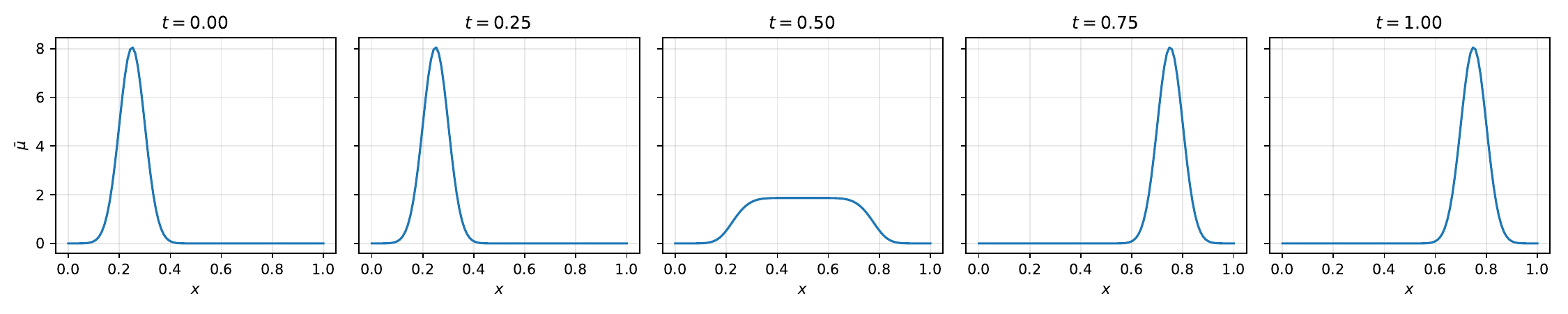}
\end{minipage}\\
\begin{minipage}[c]{\textwidth}
	\centering
	\includegraphics[width=\textwidth]{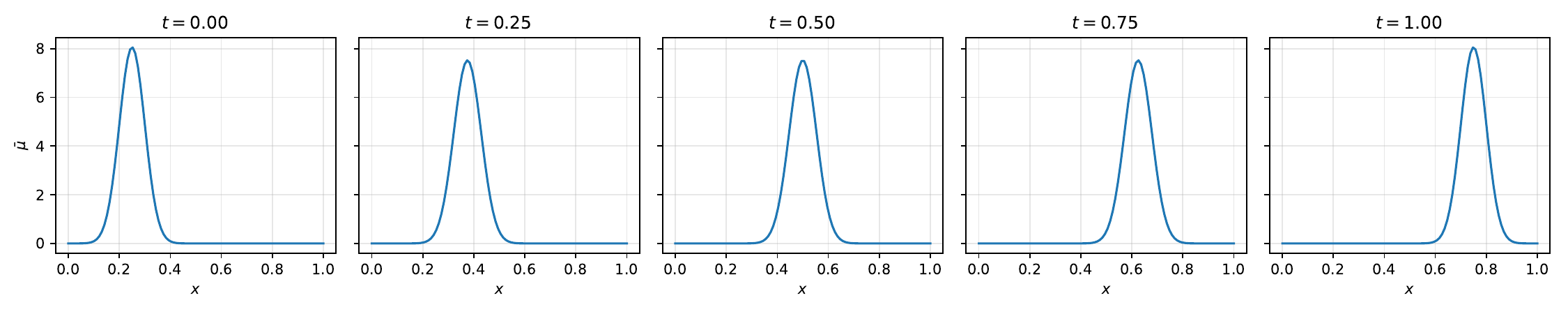}
\end{minipage}\\
\begin{minipage}[c]{\textwidth}
	\centering
	\includegraphics[width=\textwidth]{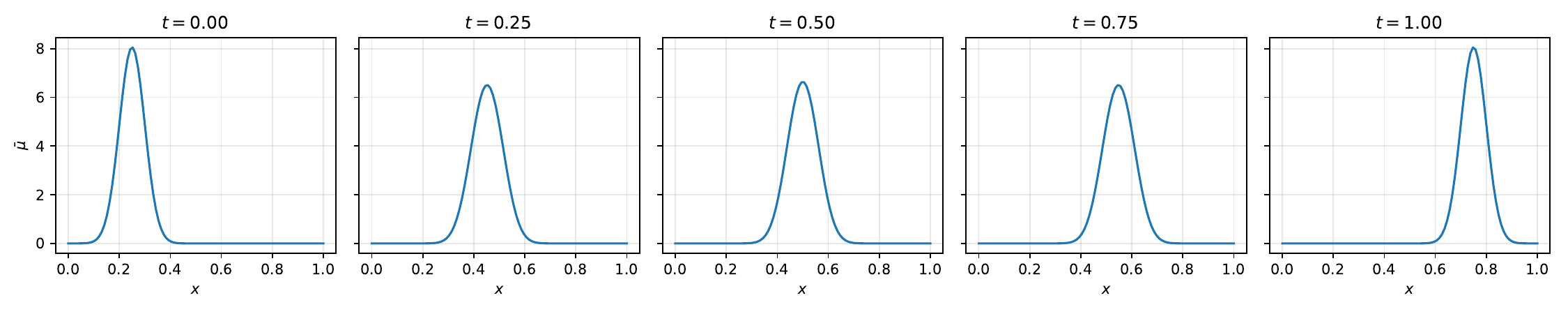}
	\caption{Wasserstein-barycenter density $\bar\mu$ for the costs $c(x_i,x_j)=|x_i-x_j|$,
	$c(x_i,x_j)=\frac{1}{2}|x_i-x_j|^2$,  and $c(x_i,x_j)=\frac{1}{4}|x_i-x_j|^4$ 
	(top down),
	$N=100$ and weights $\lambda_1=1-t$, $\lambda_2=t$ with $t = 0.25,0.50,0.75$.
	For $t=0.00$ and $t=1.00$, the associated densities of $\nu_1$ resp.\ $\nu_2$ w.r.t.\ $\theta$ are displayed as a reference.}
	\label{fig:barydev}
\end{minipage}
\end{figure}

Figure~\ref{fig:barydev} illustrates the influence of the transportation cost on the computed barycenter. 
For metric costs $c(x_i,x_j) = |x_i - x_j|$, the barycenters for $t=0.00$ and $t=0.25$ 
as well as the barycenters for $t=0.75$ and $t=1.00$ nearly coincide. 
This reflects the behavior of the solution of the unregularized problem \eqref{eq:bary}, 
for which the triangle equality yields $\bar\mu = \nu_1$ if $t < 1/2$ and $\bar\mu = \nu_2$ if $t > 1/2$.  
For quadratic and biquadratic costs, the barycenter moves continuously between the two input measures $\nu_1$ and $\nu_2$.

\begin{figure}[h!]
\centering
	\includegraphics[width=0.7\textwidth]{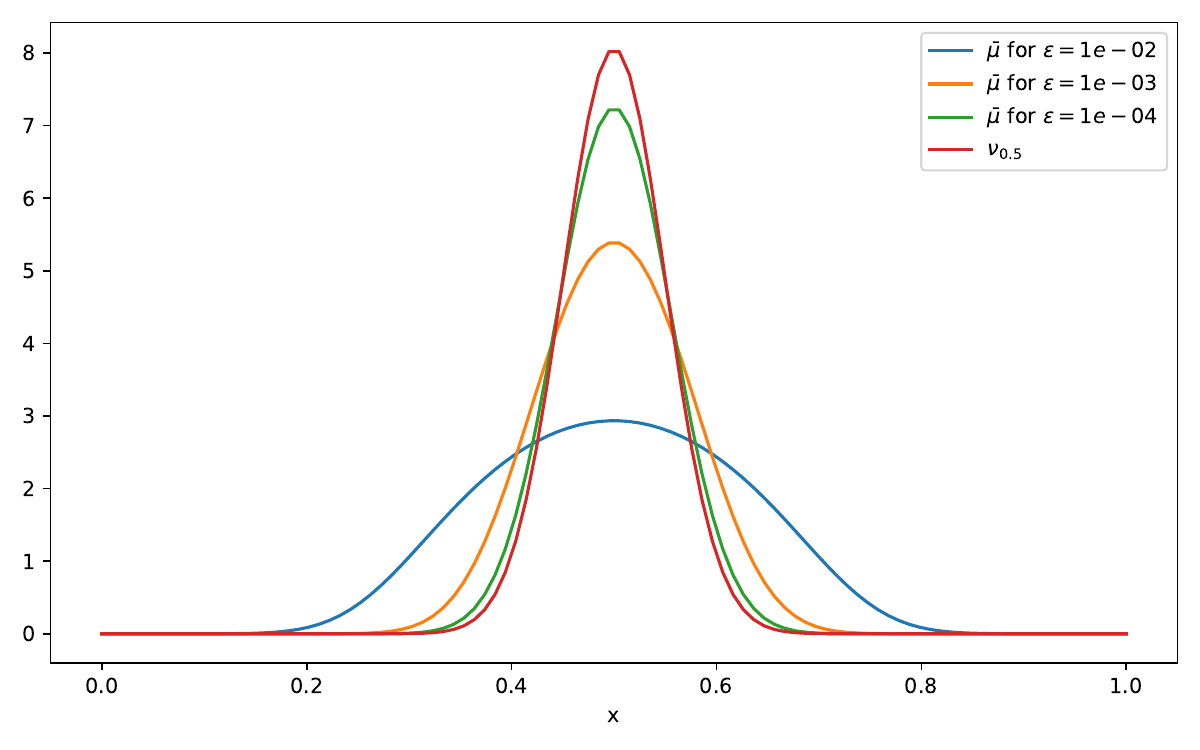}
	\caption{Wasserstein-barycenter densities $\bar\mu$ for different regularization 
	parameters ${\veps \in \{10^{-2}, 10^{-3}, 10^{-4}\}}$ with quadratic costs
	$c(x_i,x_j)=\frac{1}{2}|x_i-x_j|^2$, $N = 100$ and weights $\lambda_1=\lambda_2=0.5$. As a reference,
	the normal distribution density function w.r.t. $\theta$ with mean $0.5$, denoted by $\nu_{0.5}$, is
	displayed.}    
	\label{fig:reginfluence}
\end{figure}

In Figure~\ref{fig:reginfluence}, the influence of the regularization parameter on the solution of the regularized 
barycenter problem is investigated.
We observe a blurring effect for increasing regularization parameter in the sense that 
the larger the regularization parameter is chosen, the more the shape of 
the input marginals $\nu_1$ and $\nu_2$ is smeared out.

The second example is a high dimensional problem,
where the marginals $\nu_1$ and $\nu_2$ are 
two gray scaled images of size $256 \times 256$ pixels of cats (\textit{Emmy} and \textit{Frieda}).
The problem size is thus $n = 65.536$ so that each transport plan in the barycenter problem has more than 
4 billion entries and the problem can no longer be solved by a transport simplex algorithm.
As in the one-dimensional example, the regularized and penalized problems are solved via path-following with 
$\varepsilon = \gamma_1 = \gamma _2$ starting from $\varepsilon = 10^{-2}$ until $\varepsilon = 5\cdot 10^{-7}$ is reached.
\begin{figure}[h!]
	\centering
	\hspace*{-30ex}
	\includegraphics[width=1.7\textwidth]{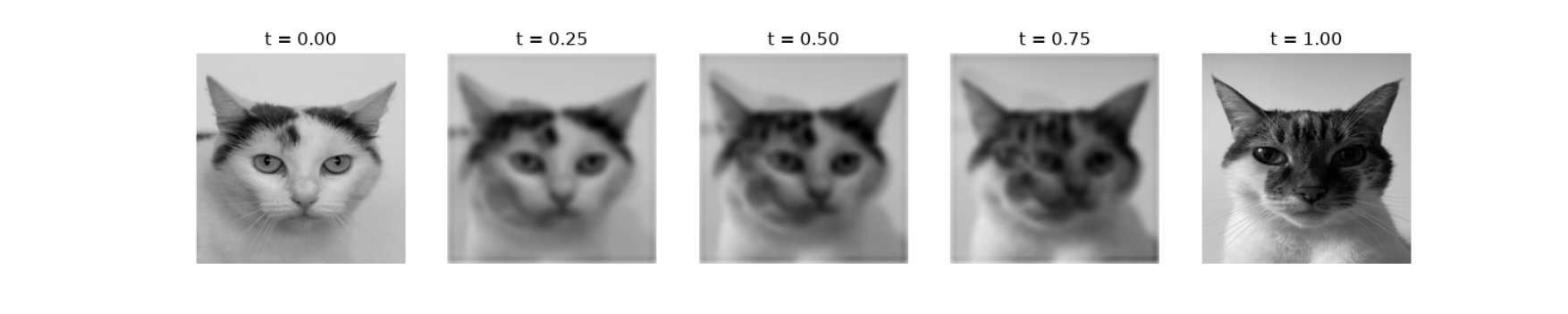}
	\caption{Turning \textit{Emmy} to \textit{Frieda}: Computed Wasserstein barycenters for 
	$\veps = 5 \cdot 10^{-7}$ 
	between two grayscale images for $\lambda_1 = 1-t$ and $\lambda_2 = t$ with 
	$t \in \{0.25, 0.50, 0.75\}$ and quadratic costs.  
	For $t=0.00$ and $t=1.00$ the original downscaled image is shown as a reference.
	All images are $256 \times 256$ pixels.}
\end{figure}
We again observe a significant blurring effect caused by the regularization and penalization as in the one-dimensional example. 
A similar blurring effect has also been observed in \cite{Tsu22} for the quadratic regularization alone.
An in-depth investigation of the influence of the various regularization and penalization parameters 
on this blurring effect is subject to future research. 

\section*{Acknowledgment}

The authors are very grateful to \textit{Emmy} and \textit{Frieda} for their valuable contribution to Section~\ref{sec:bary}.
We also thank Frieda and Martha Winning (both TU Dortmund) for providing the first draft of the semismooth Newton code.

\begin{appendix}

\section{Technical Proofs for the Barycenter-Problem}\label{sec:baryproofs}

Throughout this section, we set $\HH := L^2(\theta) \times L^2(\omega_1) \times \ldots \times L^2(\omega_K)$
and denote the objective of \eqref{eq:baryeps} by $F_{\varepsilon, \gamma}$.
We moreover abbreviate the tuple $(\mu, \pi_1, \ldots, \pi_K)$ by $\xi$.

\begin{lemma}\label{lem:barystrongconv}
    The objective of \eqref{eq:baryeps} is strongly convex. 
\end{lemma}

\begin{proof}
Young's inequality implies for every $\kappa > 0$ that
\begin{equation*}
\begin{aligned}
    & ( F'_{\varepsilon, \gamma}(\xi_1) - F'_{\varepsilon, \gamma}(\xi_2), \xi_1 - \xi_2)_\HH \\
    & \; = \sum_{k=1}^K \lambda_k 
    \begin{aligned}[t]
        \Big( & \varepsilon \, \|\pi_k^1 - \pi_k^2\|_{L^2(\omega_k)}^2 
        + \gamma_2^{-1} \|P_2^k(\pi_k^1 - \pi_k^2)\|_{L^2(\nu_k)}^2 + \gamma_1^{-1} \|P_1^k(\pi_k^1 - \pi_k^2)\|_{L^2(\theta)}^2 \\
        &- 2 \gamma_1^{-1} \big(\mu_1 - \mu_2, P_1^k(\pi_k^1 - \pi_k^2)\big)_{L^2(\theta)} 
        + \gamma_1^{-1}\|\mu_1 - \mu_2\|_{L^2(\theta)}^2 \Big)
    \end{aligned}\\
    & \; \geq \sum_{k=1}^K \lambda_k 
    \begin{aligned}[t]
        \Big( \varepsilon \, \|\pi_k^1 - \pi_k^2\|_{L^2(\omega_k)}^2  
        & + \gamma_1^{-1} (1 - \kappa^{-1}) \|P_1^k(\pi_k^1 - \pi_k^2)\|_{L^2(\theta)}^2 \\
        & + \gamma_1^{-1}(1 - \kappa) \|\mu_1 - \mu_2\|_{L^2(\theta)}^2 \Big)
    \end{aligned}\\    
    & \; \geq \sum_{k=1}^K \lambda_k \Big( \big( \varepsilon 
    - \gamma_1^{-1} (\kappa^{-1} - 1)\|P_1^k\|^2\big) \|\pi_k^1 - \pi_k^2\|_{L^2(\omega_k)}^2  
    + \gamma_1^{-1}(1 - \kappa) \|\mu_1 - \mu_2\|_{L^2(\theta)}^2 \Big) .
\end{aligned}
\end{equation*}
Therefore, by choosing $\kappa \in (0,1)$ sufficiently close to one, we obtain that 
\begin{equation*}
    ( F'_{\varepsilon, \gamma}(\xi_1) - F'_{\varepsilon, \gamma}(\xi_2), \xi_1 - \xi_2)_\HH
    \geq C_{\varepsilon, \gamma} \|\xi_1 - \xi_2\|_\HH^2
\end{equation*}
with a constant $C_{\varepsilon, \gamma} > 0$ depending on $\varepsilon$, $\gamma_1$, $\gamma_2$,
and $\lambda_1$, \ldots, $\lambda_K$.
\end{proof}

By Lemma~\ref{lem:barystrongconv}, \eqref{eq:baryeps} is a quadratic and coercive problem in the Hilbert space 
$\HH$. This immediately implies Lemma~\ref{lem:bary}\ref{it:exist}.

\begin{proof}[Proof of Lemma~\ref{lem:bary}\ref{it:dual}]	
	The necessary and sufficient optimality condition for \eqref{eq:baryeps} read
	\begin{equation}\label{eq:baryVI}
		( F'_{\varepsilon, \gamma}(\bar\xi), \xi - \bar\xi )_\HH \geq 0 
        \quad \forall \,\xi \in \HH, \; \xi \geq 0.
    \end{equation}
    Choosing $\xi = (\mu,\bar\pi_1,\hdots,\bar\pi_K)$ with $\mu \in L^2(\theta)_+$ arbitrary in \eqref{eq:baryVI} leads to
    the following variational inequality
    \begin{equation*}
        \bar\mu \in L^2(\theta)_+, \quad 
        \Big( \bar\mu - \sum_{k=1}^K \lambda_k \,P_1^k\bar\pi_k , \mu - \bar\mu \Big)_{L^2(\theta)} 
        \geq 0 \quad \forall \,\mu \in L^2(\theta)_+,
    \end{equation*}
    which is equivalent to
    \begin{equation}\label{eq:barmuwithbarpi}
        \bar\mu 
        = \proj_{L^2(\theta)_+}\Big( \sum_{k=1}^K \lambda_k\,P_1^k\bar\pi_k \Big)
        = \sum_{k=1}^K \lambda_k \,P_1^k\bar\pi_k , 
    \end{equation}
    where we used that $\bar\pi_k \geq 0$ $\omega_k$-a.e.\ in $\Omega$ and $\nu_k \geq 0$, which implies that
    $P_1^k \bar\pi_k \geq 0$ $\theta$-a.e.\ in $\Omega_1$. 
    Hence, we can reduce the optimization problem in \eqref{eq:baryeps} to an equivalent problem in 
    the transport plans only, which reads 
	\begin{equation}\label{eq:baryepsreduced}
	\left\{ \quad
	\begin{aligned}
		\min_{\pi_1, \ldots, \pi_K} & G_1(\pi_1,\ldots,\pi_K) + G_2(A(\pi_1,\ldots,\pi_K)) \\
		\text{s.t.} \quad & \pi_k \in L^2(\omega_k)_+ \quad \forall\, k=1,\ldots, K,
	\end{aligned}
	\right.
	\end{equation}
	where
	\begin{align*}
        	& \begin{aligned} 
            & G_1: \prod_{k=1}^K L^2(\omega_k) \to \overline\R, \\
		    & G_1(\pi_1, \ldots, \pi_K) := 
            \sum_{k=1}^K \Big[ \lambda_k  \Big(\int_\Omega c \, \pi_k \, \d\omega_k 
		    + \frac{\veps}{2} \| \pi_k \|^2_{L^2(\omega_k)}\Big) 
		    + I_{L^2(\omega_k)_+}(\pi_k) \Big],
        \end{aligned} \\
        & \begin{aligned}
            & G_2: L^2(\theta)^K \times \prod_{k=1}^K L^2(\nu_k) \to \R, \\
    		    & G_2(a_1, \ldots a_K, b_1, \ldots, b_K) :=  
    		    \sum_{k=1}^K \lambda_k \Big(\frac{1}{2 \gamma_1} \| a_k \|_{L^2(\theta)}^2 
    		    + \frac{1}{2\gamma_2} \| b_k - 1 \|^2_{L^2(\nu_k)} \Big),
        \end{aligned}\\     
        \intertext{and}
		& \begin{aligned}
			& A: \prod_{k=1}^K L^2(\omega_k) \to L^2(\theta)^K \times \prod_{k=1}^K L^2(\nu_k), \\
    			& A(\pi_1, \ldots, \pi_K) := \Big( \big(P_1^k \pi_k - \sum_{j=1}^K \lambda_j P_1^j \pi_j \big)_{k=1}^K,
    			\big( P_2^k \pi_k \big)_{k=1}^K\Big)
		\end{aligned}
	\end{align*}
    and $I_{L^2(\omega)_+}$ again denotes the indicator functional of $L^2(\omega)_+$.
	Since $G_1$ and $G_2$ are proper, convex and lower semicontinuous, $A$ is linear and bounded and
	$\mathbf{0} \in \text{dom}(G_2 \circ A) \cap \text{dom}(G_1)$ with $A(\mathbf{0}) \in \text{int}(\text{dom}(G_2))$,
	we can apply the Fenchel-Rockafellar duality theorem, which implies that $(\bar\pi_1,\ldots,\bar\pi_K)$ 
	is a solution of \eqref{eq:baryepsreduced}, if and only if there exist $(a_1,\ldots,a_K,b_1,\hdots,b_K)$ 
    such that 
	\begin{align}
		(a_1,\ldots,a_K,b_1,\ldots,b_K) &\in \partial G_2(A(\bar\pi_1,\ldots,\bar\pi_K)), \label{eq:fenchela}\\
		-A^\ast(a_1,\ldots,a_K,b_1,\ldots,b_K) &\in \partial G_1(\bar\pi_1,\ldots,\bar\pi_K). \label{eq:fenchelb}
	\end{align}
	Using the substitutions $\alpha_k := - \lambda_k^{-1} \, a_k \in L^2(\theta)$ and 
	$\beta_k := - \lambda_k^{-1} \, b_k \in L^2(\nu_k)$, \eqref{eq:fenchela} is equivalent to 
	\begin{equation}\label{eq:fenchelc}
		-\lambda_k \, \alpha_k 
		= \frac{\lambda_k}{\gamma_1}\big( P_1^k \bar\pi_k 
		- \sum_{i=1}^K \lambda_i \, P_1^i \bar\pi_i \big), \quad 
		-\lambda_k \, \beta_k
		= \frac{\lambda_k}{\gamma_2}(P_2^k \bar\pi_k
		- \mathbf{1})
	\end{equation}
    for all $k=1,\hdots,K$. Due to $\sum_{k=1}^K \lambda_k = 1$, summing the first equation in \eqref{eq:fenchelc} 
    for $k = 1, \ldots, K$ gives that 
    \begin{equation}\label{eq:sumalpha}
        \sum_{k=1}^K \lambda_k \, \alpha_k = 0.
    \end{equation}
    Moreover, with the above substitutions of $a_k$ and $b_k$, \eqref{eq:fenchelb} is equivalent to
	\begin{equation}\label{eq:fencheld}
	    \left\{\;
        	\begin{aligned}
	        & \bar \pi_k \in L^2(\omega_k)_+, \\
	        & \begin{aligned}
    	            \int_\Omega \Big( (P_2^k)^* \beta_k + (P_1^k)^* \big( \alpha_k - \sum_{j=1}^K \lambda_j \alpha_j \big) 
	            - c - \varepsilon \,\bar \pi_k \Big) (\pi - \bar\pi_k)\,\d\omega_k \leq 0 \quad & \\[-1ex]
	            \forall\, \pi \in L^2(\omega_k)_+ &
	        \end{aligned}
	    \end{aligned}
        \right.	
	\end{equation}
	for all $k=1, \ldots, K$. Thanks to \eqref{eq:sumalpha}, this is exactly \eqref{eq:barpik}. 
	Inserting this in \eqref{eq:fenchelc} shows \eqref{eq:alphakeq}--\eqref{eq:betakeq}. 
	Finally, inserting \eqref{eq:barpik} in \eqref{eq:barmuwithbarpi} gives \eqref{eq:barmu} such that 
	\eqref{eq:alphakeq}--\eqref{eq:barpik} is indeed necessary for optimality of $(\bar\mu, \bar\pi_1, \ldots, \bar\pi_K)$.
	
	On the other hand, \eqref{eq:alphakeq}--\eqref{eq:barpik} is also sufficient for optimality. 
	To see this, we multiply \eqref{eq:alphakeq} with $\lambda_k$ and sum the arising equations up
	to obtain \eqref{eq:sumalpha} by using $\sum_{k=1}^K \lambda_k = 1$. 
	Together with \eqref{eq:barpik}, this implies the variational inequality in \eqref{eq:fencheld}.
    Along with the re-substitution $a_k := -\lambda_k \alpha_k$ and $b_k := - \lambda_k \beta_k$, the latter implies \eqref{eq:fenchelb}.
	Eventually, inserting \eqref{eq:barpik} in \eqref{eq:alphakeq} and \eqref{eq:betakeq} yields \eqref{eq:fenchelc}, which 
	is equivalent to \eqref{eq:fenchela} by using the re-substitution again. Therefore, \eqref{eq:alphakeq}, \eqref{eq:betakeq}, 
	and \eqref{eq:barpik} imply \eqref{eq:fenchela}--\eqref{eq:fenchelb}, which is sufficient for 
	$(\bar\pi_1, \ldots, \bar\pi_K)$ being a solution of \eqref{eq:baryepsreduced} and thus, together with $\bar\mu$ as defined in 
	\eqref{eq:barmuwithbarpi} or equivalently \eqref{eq:barmu}, it also solves \eqref{eq:baryeps} as claimed.
\end{proof}

\begin{proof}[Proof of Lemma~\ref{lem:bary}\ref{it:unique}]\label{lem:posdefH}
    By Lemma~\ref{lem:bary}\ref{it:dual}, we already know that \eqref{eq:alphakeq}--\eqref{eq:betakeq} admits a solution.
    To show uniqueness, first observe that, if $(\alpha_1, \ldots, \alpha_K)$ and 
    $(\beta_1, \ldots, \beta_K)$ is a solution of \eqref{eq:alphakeq}--\eqref{eq:betakeq}, then, by
    \ref{it:dual}, $\bar\mu$ and $\bar\pi_k$ defined by \eqref{eq:barmu}--\eqref{eq:barpik} are solutions of
    \eqref{eq:baryeps}. 
    Since the latters are unique by Lemma~\ref{lem:bary}\ref{it:exist}, so are $\alpha_k$ and $\beta_k$, because 
    \eqref{eq:alphakeq}--\eqref{eq:betakeq} imply  $\alpha_k = \gamma_1^{-1}(\bar\mu - P_1^k\bar\pi_k)$
    and $\beta_k = \gamma_2^{-1}(\mathbf{1} - P_2^k\bar\pi_k)$ for all $k=1,\hdots,K$. 
\end{proof}

\begin{proof}[Proof of Lemma~\ref{lem:Hsymposdef}]
    The symmetry of $H$ follows immediately from its construction.
	Let $z=(\xi, \eta)^\top \neq 0$ with $\xi = (\xi_1,\ldots,\xi_K)$, $\xi_k \in \R^n$, and 
	$\eta = (\eta_1,\ldots,\eta_K)$, $\eta_k \in \R^m$, be arbitrary. 
    The symmetry of $H$ then implies
	\begin{equation}\label{eq:Hsplit}
		z^\top H z 
		= \xi^\top H_{11} \xi + 2 \xi^\top H_{12} \eta + \eta^\top H_{22} \eta .
	\end{equation}
    Let us investigate the three terms on the right hand side separately. 
    Inserting the block representation of $J_{11}$ from \eqref{eq:J11} in the first term leads to
	\begin{equation*}
	\begin{aligned}
		\xi^\top H_{11} \xi 
		& = \gamma_1 \sum_{k=1}^K \lambda_k \|\xi_k\|_2^2 \\[-1ex]
		& \quad + \veps^{-1} \sum_{i=1}^K \lambda_i \big[ \big( \sum_{k=1}^K \lambda_k
		(\xi_i-\xi_k) \big)^\top \diag(\Phi_i \nu_i) \big( \sum_{l=1}^K \lambda_l(\xi_i - \xi_l) \big) 
		\big]
	\end{aligned}			
	\end{equation*}
	with $\Phi_i$ as defined in \eqref{eq:Phidef}.
    Using the definition of $J_{12}$ from \eqref{eq:J12}, the second term can be transformed into
	\begin{equation*}
	\begin{aligned}
		\xi^\top H_{12} \eta 
		= \veps^{-1} \sum_{l=1}^K \lambda_l \big(\sum_{k=1}^K \lambda_k
		(\xi_l - \xi_k) \big)^\top \big( \diag(\theta)^{\frac{1}{2}} \Phi_l
		\diag(\nu_l)^{\frac{1}{2}} \eta_l \big).
	\end{aligned}
	\end{equation*}	
	For the third term, the definition of $J_{22}$ in \eqref{eq:J22} implies
	\begin{equation*}
	\begin{aligned}
		\eta^\top H_{22} \eta
		= \gamma_2 \sum_{k=1}^K \lambda_k \|\eta_k\|_2^2 
		+ \veps^{-1} \sum_{k=1}^K \lambda_k \eta_k^\top \diag(\Phi_k^\top \theta) \eta_k.
	\end{aligned}
	\end{equation*}
    By inserting the above identities in \eqref{eq:Hsplit} and defining 
    $\tilde\xi_i := \sum_{k=1}^K \lambda_k(\xi_i - \xi_k)$, we arrive at
	\begin{equation}\label{eq:insertposdef}
	\begin{aligned}
		z^\top H z 
		&= \gamma_1 \sum_{k=1}^K \lambda_k \| \xi_k \|_2^2 
		+ \gamma_2 \sum_{k=1}^K \lambda_k \| \eta_k \|_2^2 \\[-1ex]
		& \quad + \veps^{-1} \sum_{i=1}^K \lambda_i 
        \begin{aligned}[t]
        		\big( & \tilde\xi_i^\top \diag(\Phi_i \nu_i)  \tilde\xi_i \\
		    & + 2\, \tilde\xi_i^\top \diag(\theta)^{\frac{1}{2}} \Phi_i \diag(\nu_i)^{\frac{1}{2}} \eta_i
		    + \eta_i^\top \diag(\Phi_i^\top \theta) \eta_i \big).
        \end{aligned}        		
	\end{aligned}
	\end{equation}
    Next we analyze the three terms in the bracket of the right hand side of \eqref{eq:insertposdef}.
    For the first term, we obtain
	\begin{equation}\label{eq:firstposdef}
	\begin{aligned}
		 \tilde\xi_i^\top \diag(\Phi_i \nu_i)  \tilde\xi_i 
		&= \text{tr}(\diag(\tilde\xi_i)\diag(\Phi_i \nu_i)\diag(\tilde\xi_i)) \\
		&= \text{tr}(\diag(\tilde\xi_i)\diag(\Phi_i \diag(\nu_i) \Phi_i^\top)
		\diag(\tilde\xi_i)) \\
		&= \text{tr}(\big( \diag(\tilde\xi_i) \Phi_i \diag(\nu_i)^{\frac{1}{2}} \big)
		\big( \diag(\tilde\xi_i) \Phi_i \diag(\nu_i)^{\frac{1}{2}} \big)^\top) \\
		&= \| \diag(\tilde\xi_i) \Phi_i \diag(\nu_i)^{\frac{1}{2}} \|_{\textup{F}}^2
	\end{aligned}
	\end{equation}
	for all $i=1,\hdots,K$, where we used that 
    \begin{equation}\label{eq:matprod}
        	\diag(\Phi_i \nu_i) = \diag(\Phi_i \diag(\nu_i) \Phi_i^\top),
    \end{equation}    		
	because the entries of $\Phi_i$ are either zero or one. 
    Herein, $\| \cdot \|_{\textup{F}}$ denotes the Frobenius norm with 
    associated scalar product $\dual{\cdot}{\cdot}_{\textup{F}}$.	
	Analogously one finds for the third term
	\begin{equation}\label{eq:thirdposdef}
	\begin{aligned}
		\eta_i^\top \diag(\Phi_i^\top \theta) \eta_i
		= \| \diag(\theta)^{\frac{1}{2}} \Phi_i \diag(\eta_i) \|_{\text{F}}^2
	\end{aligned}
	\end{equation}
	for all $i=1,\hdots,K$. Moreover, applying \eqref{eq:matprod} again with 
    $\diag(\diag(\nu_i)^{\frac12}\eta_i)$ instead of $\nu_i$ and using 
    the invariance of the trace under circular shifts yield for the second term that
	\begin{equation}\label{eq:scndposdef}
	\begin{aligned}
        	\tilde\xi_i^\top \diag(\theta)^{\frac{1}{2}} \Phi_i \diag(\nu_i)^{\frac{1}{2}}
		\eta_i
		& = \text{tr}(\diag(\tilde\xi_i) \diag(\theta)^{\frac{1}{2}} 
		\diag(\Phi_i \diag(\nu_i)^{\frac{1}{2}} \eta_i)) \\
		& = \text{tr}(\diag(\tilde\xi_i) \diag(\theta)^{\frac{1}{2}} \Phi_i
		\diag(\eta_i) \diag(\nu_i)^{\frac{1}{2}} \Phi_i^\top) \\
	    & = \text{tr}(\diag(\nu_i)^{\frac{1}{2}} \Phi_i^\top \diag(\tilde\xi_i)
		\diag(\theta)^{\frac{1}{2}} \Phi_i \diag(\eta_i))\\
		& = \langle \diag(\tilde\xi_i)\Phi_i\diag(\nu_i)^{\frac{1}{2}},
		\diag(\theta)^{\frac{1}{2}} \Phi_i \diag(\eta_i) \rangle_{\textup{F}} 	.
	\end{aligned}
	\end{equation}
	Finally, we insert 
	\eqref{eq:firstposdef}-\eqref{eq:scndposdef} in \eqref{eq:insertposdef} and 
	use the binomial formula to arrive at 
	\begin{equation*}
	\begin{aligned}
		z^\top H z &=
		\begin{aligned}[t]
			\gamma_1 \sum_{k=1}^K &\lambda_k \|\xi_k\|_2^2 
			+ \gamma_2 \sum_{k=1}^K \lambda_k \|\eta_k\|_2^2 \\[-1ex]
			&+ \veps^{-1} \sum_{i=1}^K \lambda_i \| \diag(\tilde\xi_i) \Phi_i 
			\diag(\nu_i)^{\frac{1}{2}} 
			+ \diag(\theta)^{\frac{1}{2}} \Phi_i \diag(\eta_i) \|_{\text{F}}^2
			\end{aligned} \\
		&\geq \gamma_1 \sum_{k=1}^K \lambda_k \|\xi_k\|_2^2
		+ \gamma_2 \sum_{k=1}^K \lambda_k \|\eta_k\|_2^2,
	\end{aligned}
	\end{equation*}
    which gives the positive definiteness with the bound $\lambda_{\min}$ for the minimal eigenvalue 
    as claimed in Lemma~\ref{lem:Hsymposdef}.
\end{proof}

\end{appendix}


\bibliographystyle{plain}
\bibliography{refs_03dez}

\end{document}